\documentclass[reqno]{amsart}

\usepackage[a4paper,margin=1in]{geometry}
\usepackage{amsmath,amssymb,amsthm,mathtools,mathrsfs}
\usepackage{cite}
\usepackage{array,booktabs}
\usepackage[colorlinks=true,linkcolor=blue,citecolor=blue,urlcolor=blue]{hyperref}
\numberwithin{equation}{section}
\renewcommand{\MRhref}[2]{\href{https://mathscinet.ams.org/mathscinet-getitem?mr=#1}{#2}}
\renewcommand{\MR}[1]{\MRhref{#1}{MR #1}}
\newcommand{\JFMhref}[2]{\href{https://zbmath.org/?q=an:#1}{#2}}
\newcommand{\JFM}[1]{\JFMhref{#1}{JFM #1}}
\newtheorem{theorem}{Theorem}[section]
\newtheorem{lemma}[theorem]{Lemma}
\newtheorem{proposition}[theorem]{Proposition}

\theoremstyle{definition}

\theoremstyle{remark}
\newtheorem{remark}[theorem]{Remark}

\newcommand{\R}{\mathbb{R}}
\newcommand{\C}{\mathbb{C}}
\newcommand{\Z}{\mathbb{Z}}

\newcommand{\sumstar}{\sideset{}{^*}\sum}

\renewcommand{\Re}{\operatorname{Re}}

\begin{document}

\title{Subconvexity for \(\mathrm{GL}(3)\times\mathrm{GL}(2)\) \(L\)-functions in the \(\mathrm{GL}(2)\) spectral aspect}

\author{Aolin Han}

\address{Aolin Han, Mathematical Research Center, Shandong University, Jinan, Shandong 250100, China}

\email{alhan@mail.sdu.edu.cn}

\date{\today}

\subjclass[2020]{Primary 11F66; Secondary 11F67}

\keywords{Rankin--Selberg \(L\)-function, Maass form, subconvexity,  spectral aspect, delta method}

\begin{abstract}
  In this paper, we prove a new subconvexity bound for \(\mathrm{GL}(3)\times\mathrm{GL}(2)\) \(L\)-functions in the \(\mathrm{GL}(2)\) spectral aspect. More precisely, let \(\pi\) be a fixed Hecke--Maass cusp form for \(\mathrm{SL}(3,\mathbb{Z})\) and let \(f\) be a Hecke--Maass cusp form for \(\mathrm{SL}(2,\mathbb{Z})\) with Laplacian eigenvalue \(1/4 + k^2\). Then for any \(\varepsilon > 0\), we have
\begin{equation*}
  L(1/2, \pi \otimes f) \ll_{\pi,\varepsilon} k^{9/7+\varepsilon},
\end{equation*}
improving upon the exponent \(27/20\) obtained by Huang.
The main new ingredients are a scale-invariant variant of the Heath-Brown delta method and a bilinear form estimate for the nonzero frequencies after Poisson summation, established via an \(\mathrm{SL}(2,\mathbb{Z})\) parametrization and an estimate for two-dimensional oscillatory integrals. The same approach also applies to holomorphic forms and extends uniformly to the \(\mathrm{GL}(2)\) spectral and \(t\)-aspects.

\end{abstract}

\maketitle

\section{Introduction}
A fundamental problem in analytic number theory is to understand the growth of automorphic \(L\)-functions along the critical line \(\Re(s) = 1/2\).
For a general automorphic \(L\)-function \(L(s, F)\) associated with an automorphic form \(F\), the functional equation combined with the Phragm\'en--Lindel\"of convexity principle yields the bound \(L(1/2 + it, F) \ll_{\varepsilon} C(F, t)^{1/4+\varepsilon}\) for any \(\varepsilon > 0\), where \(C(F, t)\) denotes the analytic conductor (see, e.g.\ \cite{IwaniecKowalski2004}). 
The resulting bound is usually referred to as the \emph{convexity bound}.
While the Generalized Lindel\"of Hypothesis predicts the sharp bound \(L(1/2 + it, F) \ll_{\varepsilon} C(F, t)^{\varepsilon}\),
obtaining any power-saving improvement over the convexity bound, known as the \emph{subconvexity problem}, remains a deep challenge with important applications, for instance to equidistribution and quantum unique ergodicity (see, e.g.\ \cite{Sarnak2001, Michel2004}).

For degree one \(L\)-functions, namely the Riemann zeta function \(\zeta(s)\) and Dirichlet \(L\)-functions \(L(s, \chi)\), subconvexity bounds date back to the classic works of Weyl \cite{Weyl1921} in the \(t\)-aspect and Burgess \cite{Burgess1963} in the conductor aspect.
Over the past several decades, the subconvexity problem for \(\mathrm{GL}(2)\) \(L\)-functions has been extensively investigated: foundational bounds were established by Good \cite{Good1982} in the \(t\)-aspect, Duke--Friedlander--Iwaniec \cite{DFI1993} in the level aspect, Iwaniec \cite{Iwaniec1992} in the spectral aspect, and Jutila--Motohashi \cite{JutilaMotohashi2005} uniformly in both the spectral and \(t\) aspects. Significant progress has also been achieved for degree four \(\mathrm{GL}(2) \times \mathrm{GL}(2)\) Rankin--Selberg \(L\)-functions, including works in the level aspect \cite{KowalskiMichelVanderKam2002, Michel2004, HarcosMichel2006}, in the weight aspect by Sarnak \cite{Sarnak2001}, in the spectral aspect by Liu--Ye \cite{LiuYe2002}, and in both the weight and spectral aspects by Lau--Liu--Ye \cite{LauLiuYe2006}, who achieved a Weyl-type bound; see also 
Bernstein--Reznikov \cite{BernsteinReznikov2010} for triple product \(L\)-functions.
For \(\mathrm{GL}(3)\) \(L\)-functions, X.~Li \cite{Li2011} established the first \(t\)-aspect subconvexity bound for self-dual forms, and Munshi \cite{Munshi2015JAMS, Munshi2015Annal} introduced a novel delta method to treat general \(\mathrm{GL}(3)\) forms in the \(t\) and twist aspects (see also Blomer \cite{Blomer2012} for twisted self-dual forms and Blomer--Buttcane \cite{BlomerButtcane2020} in the \(\mathrm{GL}(3)\) spectral aspect).
More recently, Nelson \cite{Nelson2023} obtained subconvexity bounds in the spectral aspect for higher-rank unitary groups.

In this paper, we investigate the subconvexity problem for \(\mathrm{GL}(3) \times \mathrm{GL}(2)\) Rankin--Selberg \(L\)-functions on the critical line in the \(\mathrm{GL}(2)\) spectral aspect. Let \(\pi\) be a fixed Hecke--Maass cusp form of type \((\nu_1, \nu_2)\) for \(\mathrm{SL}(3, \Z)\) with normalized Fourier coefficients \(\lambda_\pi(r, n)\) \cite{Goldfeld2006}, and let \(f\) be a Hecke--Maass cusp form for \(\mathrm{SL}(2, \Z)\) with Laplacian eigenvalue \(1/4 + k^2\) and normalized Fourier coefficients \(\lambda_f(n)\).
The associated \(\mathrm{GL}(3) \times \mathrm{GL}(2)\) Rankin--Selberg \(L\)-function is defined by
\begin{equation*}
  L(s, \pi \otimes f) = \sum_{r=1}^{\infty} \sum_{n=1}^{\infty} \frac{\lambda_\pi(r, n)\lambda_f(n)}{(r^2 n)^s}, \qquad \Re(s) > 1.
\end{equation*}
It admits an analytic continuation to the whole complex plane \(\C\) and satisfies a functional equation relating \(L(s, \pi \otimes f)\) to \(L(1-s, \tilde{\pi} \otimes f)\). At the central point \(s = 1/2\), the analytic conductor of \(L(s, \pi \otimes f)\) in the \(k\)-aspect is of size \(\asymp k^6\), so the Phragm\'en--Lindel\"of principle implies the convexity bound
\begin{equation*}
  L(1/2, \pi \otimes f) \ll_{\pi, \varepsilon} k^{3/2+\varepsilon}
\end{equation*}
for any \(\varepsilon > 0\), whereas the Generalized Lindel\"of Hypothesis predicts \(L(1/2, \pi \otimes f) \ll_{\pi, \varepsilon} k^{\varepsilon}\).

In a pioneering work, X.~Li \cite{Li2011} established the first subconvexity bound \(L(1/2, \pi \otimes f) \ll_{\pi, \varepsilon} k^{11/8+\varepsilon}\) in the \(\mathrm{GL}(2)\) spectral aspect when \(\pi\) is self-dual, by adapting Conrey--Iwaniec's moment method \cite{ConreyIwaniec2000}. Subsequent refinements of this moment approach for self-dual \(\pi\) improved the exponent to \(4/3\) by McKee--Sun--Ye \cite{McKeeSunYe2018}, to \(5/4\) by Nunes \cite{Nunes2017} and to \(6/5\) by Lin--Nunes--Qi \cite{LinNunesQi2023}.
In all of these works, however, bounding an individual \(L\)-value via a first moment over the \(\mathrm{GL}(2)\) spectrum relies crucially on the nonnegativity \(L(1/2, \pi \otimes f) \ge 0\), which is why the self-duality assumption on \(\pi\) is essential.

To treat general \(\mathrm{GL}(3)\) cusp forms \(\pi\), Munshi \cite{Munshi2022} developed a delta method for \(\mathrm{GL}(3) \times \mathrm{GL}(2)\) convolutions and obtained, for fixed \(\pi\) and \(f\), the first \(t\)-aspect subconvexity bound
\(
  L(1/2 + it, \pi \otimes f) \ll_{\varepsilon} (1 + |t|)^{3/2 - 1/51 + \varepsilon},
\)
which was subsequently improved to \((1 + |t|)^{27/20+\varepsilon}\) by Lin--Sun \cite{LinSun2021}.
Building on Munshi's framework, Kumar \cite{Kumar2025} applied the Duke--Friedlander--Iwaniec (DFI) delta method together with Munshi's ``conductor lowering trick'' to prove the first \(\mathrm{GL}(2)\) spectral-aspect subconvexity bound for general \(\pi\), obtaining
\(
  L(1/2, \pi \otimes f) \ll_{\pi, \varepsilon} k^{3/2 - 1/51 + \varepsilon}.
\)
Recently, Huang \cite{Huang2024} established uniform bounds in both the \(\mathrm{GL}(2)\) spectral aspect and the \(t\)-aspect, showing \(L(1/2 + it, \pi \otimes f) \ll_{\pi, \varepsilon} (k + |t|)^{27/20+\varepsilon}\); in particular, at \(t = 0\), this improved Kumar's bound to
\begin{equation*}
  L(1/2, \pi \otimes f) \ll_{\pi, \varepsilon} k^{27/20+\varepsilon}.
\end{equation*}

In \cite{Huang2024} and \cite{LinSun2021}, the exponent \(27/20 = 3/2 - 3/20\) is obtained by bounding the nonzero frequencies after Cauchy's inequality and Poisson summation without exploiting cancellation among the dual \(\mathrm{GL}(2)\) coefficients. In this paper, we improve this exponent by introducing a scale-invariant variant of the Heath-Brown delta method \cite{HeathBrown1996} (Lemma~\ref{lem:delta}) together with a bilinear form estimate for the nonzero frequencies, established via an \(\mathrm{SL}(2, \Z)\) parametrization and an estimate for two-dimensional oscillatory integrals. Our main result is as follows.

\begin{theorem}\label{thm:main-theorem}
  Let \(\pi\) be a fixed Hecke--Maass cusp form for \(\mathrm{SL}(3,\mathbb{Z})\) and let \(f\) be a Hecke--Maass cusp form for \(\mathrm{SL}(2,\mathbb{Z})\) with Laplacian eigenvalue \(1/4 + k^2\). Then for any \(\varepsilon > 0\), we have
  \begin{equation*}
    L(1/2, \pi \otimes f) \ll_{\pi, \varepsilon} k^{9/7 + \varepsilon}.
  \end{equation*}
\end{theorem}

\begin{remark}
  Our approach in this paper should work for both holomorphic and Maass forms. For clarity of exposition, we only focus on the Maass cusp form case. Moreover, the same techniques also apply simultaneously to the \(\mathrm{GL}(2)\) spectral aspect and the \(t\)-aspect. More precisely, for \(\pi\) and \(f\) as in Theorem~\ref{thm:main-theorem}, \(t \in \mathbb{R}\), and any \(\varepsilon > 0\), our method should yield the uniform bound
  \begin{equation*}
    L(1/2 + it, \pi \otimes f) \ll_{\pi, \varepsilon} (k + |t|)^{9/7 + \varepsilon},
  \end{equation*}
  improving upon the exponent \(27/20\) obtained by Lin--Sun \cite{LinSun2021} (for fixed \(f\)) and Huang \cite{Huang2024}. 
\end{remark}

\subsection{Sketch of the proof}
By the approximate functional equation (Lemma~\ref{lem:the-approximate-functional-equation}), proving Theorem~\ref{thm:main-theorem} reduces to showing that
\begin{equation*}
  S(N) = \sum_{r, n \ge 1} \lambda_\pi(r, n)\lambda_f(n) V\!\left(\frac{r^2 n}{N}\right) \ll \sqrt{N}\,k^{9/7+\varepsilon}
\end{equation*}
for \(N \le k^{3+\varepsilon}\), where \(V\) is a smooth function supported in \([1, 2]\). By Cauchy's inequality and Rankin--Selberg bounds, we have the trivial estimate \(S(N) \ll k^{\varepsilon} N\), so the desired bound already holds for \(N \le k^{18/7}\). In this sketch, we focus on the generic  case \(N \asymp k^3\), where we need to save \(k^{3/14}\) beyond the convexity bound \(S(N)/\sqrt{N} \ll k^{3/2+\varepsilon}\).

To separate the oscillations of \(\lambda_\pi(r, m)\) and \(\lambda_f(n)\), in contrast to \cite{Kumar2025, Huang2024}, we let the delta-method parameter vary with the \(\mathrm{GL}(3)\) variable \(r\) as \(Q/r\), matching the length \(N/r^2\) of the inner sum so that the product \(cr\) ranges uniformly up to \(Q\). For this purpose, we formulate a scale-invariant variant of the Heath-Brown delta method (Lemma~\ref{lem:delta}):
\begin{equation*}
  \eta(Q)\delta(n) = \frac{1}{Q}\sum_{1 \le c \le Q} \frac{1}{c} \sumstar_{a \bmod c} e\!\left(\frac{na}{c}\right) \int_{\R} g(c, x; Q)\,e\!\left(\frac{nx}{cQ}\right)\mathrm{d}x,
\end{equation*}
where \(\eta(Q)\) is a smooth weight approximately equal to \(1\) and \(g(c, x; Q/r) = g(cr, x; Q)\). Taking \(Q = \sqrt{N}\,k^{-5/14}\) (\(\asymp k^{8/7}\) for \(N \asymp k^3\)), we insert \(\eta(Q/r)\) into \(S(N)\) at an acceptable cost \(O(k^{\varepsilon} N/Q)\) (Lemma~\ref{lem:remove-eta}) and expand \(\eta(Q/r)\delta(n - m)\) with scale \(Q/r\), obtaining
\begin{align*}
  S_\eta(N) &= \frac{1}{Q} \sum_{r \ge 1} \sum_{c \le Q/r} \frac{r}{c} \sumstar_{a \bmod c} \int_{\R} g(cr, x; Q)
  \sum_{m \ge 1} \lambda_\pi(r, m) e\!\left(-\frac{ma}{c} - \frac{mrx}{cQ}\right) V\!\left(\frac{r^2 m}{N}\right) \\
  &\qquad\qquad\qquad\qquad\qquad\qquad\times
  \sum_{n \ge 1} \lambda_f(n) e\!\left(\frac{na}{c} + \frac{nrx}{cQ}\right) W\!\left(\frac{r^2 n}{N}\right) \mathrm{d}x,
\end{align*}
where \(W \in C_c^\infty((1/2, 5/2))\) satisfies \(W = 1\) on \([1, 2]\).

Next, we apply the \(\mathrm{GL}(3)\) Voronoi summation formula to the \(m\)-sum and the \(\mathrm{GL}(2)\) Voronoi summation formula to the \(n\)-sum. A key feature is that the resulting Voronoi kernels \(\Psi^{\pm_1}(n_1^2 n_2 / (cr)^3)\) and \(G^{\pm_2}(m / (cr)^2)\), as well as the weight \(g(cr, x; Q)\), depend only on the product \(q \coloneqq cr \le Q\). Grouping terms by \(q = cr\), the sum over \(r \mid q\) and primitive classes \(a \bmod (q/r)\) recombines via \(b \equiv r\bar{a} \pmod{q}\) into a complete sum modulo \(q\):
\begin{equation*}
  \sum_{r \mid q}\,\, \sumstar_{a \bmod q/r} S\!\left(-r\bar{a}, \pm_1 n_2; \frac{q}{n_1}\right) e\!\left(\mp_2 \frac{r\bar{a} m}{q}\right)
  = \sum_{b \bmod q} S\!\left(-b, \pm_1 n_2; \frac{q}{n_1}\right) e\!\left(\mp_2 \frac{bm}{q}\right).
\end{equation*}
By orthogonality modulo \(q\), this character sum vanishes unless \(n_1 = (m, q)\), in which case it simplifies to the single additive character \(q\,e\bigl((\pm_1)(\mp_2) n_2 \overline{(m/n_1)} / (q/n_1)\bigr)\) (Proposition~\ref{prop:S-eta-completion}), avoiding the residual divisor sums (cf. \cite[(4.14)]{Huang2024}) that arise when \(r\) is held fixed.

Consider now the generic dyadic block \(q \sim Q\), \(x \asymp 1\), and \(n_1 = 1\), where the delta-method oscillation \(nrx/(cQ)\) has scale
\(
  D \coloneqq N/Q^2 = k^{5/7} = o(k).
\)
Evaluating the \(\mathrm{GL}(3)\) Voronoi kernel \(\Psi^{\pm_1}(n_2/q^3)\), the \(x\)-integral, and the \(\mathrm{GL}(2)\) Voronoi kernel \(G^{\pm_2}(m/q^2)\) successively by stationary phase (Lemmas~\ref{lem:GL2-Kernel-Asymp} and \ref{lem:GL3-Kernel} and Proposition~\ref{prop:integral-transforms}) selects \((\pm_1, \pm_2) = (+, -)\), restricts the dual variables to
\(
  n_2 \asymp L \coloneqq N^2/Q^3
\) and
\(
  m \asymp M \coloneqq Q^2 k^2/N,
\)
and yields the phase
\begin{equation*}
  \mathcal H(n_2; m, q) = \frac{k}{2\pi}\mathfrak f\!\left(\frac{\Lambda(n_2; m, q)}{k}\right),
  \qquad
  \Lambda(n_2; m, q) = \left(\frac{2\pi k^2 n_2}{mq}\right)^{1/3},
\end{equation*}
where \(\mathfrak f(w) = z(w) + 2\operatorname{artanh} z(w)\) and \(z(w) \in (0, 1)\) is the unique root of \(z^3 = w^3(1 - z^2)\). Putting these together, in the generic case we essentially arrive at
\begin{equation}\label{eq:sketch-generic-afterVoronoi-reducedform}
  \frac{S_\eta(N)}{\sqrt{N}} \approx \frac{N}{Q^2} \sum_{n_2 \asymp L} \frac{\lambda_\pi(n_2, 1)}{n_2}
  \sum_{q \sim Q} \sum_{\substack{m \asymp M \\ (m, q) = 1}}
  \frac{\lambda_f(m)}{\sqrt{m}}\,
  e\!\left(\frac{n_2 \bar{m}}{q} + \mathcal H(n_2; m, q)\right).
\end{equation}
On estimating the above sum trivially using the Rankin--Selberg bounds, we get
\begin{equation*}
  \frac{S_\eta(N)}{\sqrt{N}} \ll k^\varepsilon\frac{N}{Q^2} \cdot 1 \cdot Q \cdot M^{1/2} = \sqrt{N}\,k^{1+\varepsilon} \asymp k^{5/2+\varepsilon},
\end{equation*}
so we still need to save \(k^{17/14}\) to reach \(k^{9/7+\varepsilon}\).

To eliminate the \(\mathrm{GL}(3)\) coefficients \(\lambda_\pi(n_2, 1)\), we apply Cauchy's inequality over \(n_2 \asymp L\) in \eqref{eq:sketch-generic-afterVoronoi-reducedform}, obtaining
\begin{equation}\label{eq:sketch-cauchy}
  \frac{S_\eta(N)}{\sqrt{N}} \ll \frac{\sqrt{L}}{N\sqrt{M}}\,\Omega^{1/2},
  \quad
  \Omega = \sum_{n_2} W_0\!\left(\frac{n_2}{L}\right)
  \left|\,\sum_{q \sim Q} q \sum_{\substack{m \asymp M \\ (m, q) = 1}} \lambda_f(m)\,
  e\!\left(\frac{n_2 \bar{m}}{q} + \mathcal H(n_2; m, q)\right)\right|^2.
\end{equation}
Opening the square and applying Poisson summation to \(n_2\) modulo \(qq'\), we have
\begin{equation*}
  \Omega = \sum_{q, q' \sim Q} qq' \sum_{\substack{m, m' \asymp M \\ (m, q) = (m', q') = 1}}
  \lambda_f(m)\overline{\lambda_f(m')}
  \sum_{\substack{h \in \Z \\ h + q'\bar{m} - q\overline{m'} \equiv 0 \pmod{qq'}}}
  \mathcal I(h; m, m', q, q'),
\end{equation*}
where
\begin{equation*}
  \mathcal I(h; m, m', q, q') = L \int_0^\infty \mathcal A(\xi)\,
  e\!\left(\mathcal H(L\xi; m, q) - \mathcal H(L\xi; m', q') - \frac{hL\xi}{qq'}\right)\mathrm{d}\xi,
\end{equation*}
with \(\mathcal A(\xi)\) a smooth function supported in \([1, 2]\).
Since \(\partial_\xi \mathcal H(L\xi; m, q) \asymp D\), we may truncate the dual sum to \(|h| \ll \mathcal U \coloneqq DQ^2/L = Q^3/N\) by repeated integration by parts.

For the zero frequency (\(h = 0\)), the congruence forces \(q = q'\) and \(m \equiv m' \pmod{q}\). Whenever \(m \ne m'\), we have \(|m - m'| \ge q \asymp Q\), so the phase derivative has size \(\asymp D|m - m'|/M \gg DQ/M = N^2/(Q^3 k^2) \asymp k^{4/7}\), rendering all off-diagonal terms \(m \ne m'\) negligible. Only the diagonal \(q = q'\), \(m = m'\) survives, giving \(\Omega^0 \ll k^{\varepsilon} Q^3 LM\) and hence a zero-frequency contribution to \eqref{eq:sketch-cauchy} of
\begin{equation}\label{eq:sketch-zero}
  k^{\varepsilon}\frac{\sqrt{L}}{N\sqrt{M}}\bigl(Q^3 LM\bigr)^{1/2}
  =
  k^{\varepsilon}\frac{N}{Q^{3/2}}.
\end{equation}

The main new saving arises in the nonzero frequencies (\(1 \le |h| \ll \mathcal U\)). Fix a dyadic scale \(|h| \asymp U \le \mathcal U\) and set \(H \coloneqq M/Q = Qk^2/N\) (\(\asymp k^{1/7}\) for \(N \asymp k^3\)). In Lemma~\ref{lem:h-reciprocal-condition-parametrization}, we show that the congruence \(h + q'\bar{m} - q\overline{m'} \equiv 0 \pmod{qq'}\) with \((m, q) = (m', q') = 1\) is bijectively equivalent to the matrix relation
\begin{equation*}
  \begin{pmatrix} m' \\ q' \end{pmatrix}
  = \begin{pmatrix} -b & c \\ -h & a \end{pmatrix}
  \begin{pmatrix} m \\ q \end{pmatrix},
  \qquad hc - ab = 1,
\end{equation*}
with \(|a|, |b| \asymp HU\), \(|c| \asymp H^2 U\), and \(O(H^2 U^2)\) admissible triples \((h, a, b)\). For each fixed \((h, a, b)\), the moduli \(q = (bm + m')/c\) and \(q' = (am' - m)/c\) are linear forms in \((m, m')\), subject to the congruence \(m' \equiv -bm \pmod{|c|}\), which pairs the residue classes modulo \(|c|\) bijectively.

Next, changing variables \(\xi = (qq'/Q^2)y\) in \(\mathcal I(h; m, m', q, q')\) and setting \(e^w = m'/m\), we deduce from the linear expressions for \(q\) and \(q'\) that
\begin{equation*}
  \frac{\xi}{mq} = \frac{ae^w - 1}{c}\frac{y}{Q^2},
  \qquad
  \frac{\xi}{m'q'} = \frac{be^{-w} + 1}{c}\frac{y}{Q^2}.
\end{equation*}
Because \(\mathcal H(L\xi; m, q)\) depends on \((\xi, m, q)\) only through \(\xi/(mq)\), the transformed phase \(\Psi(y, w)\) depends only on \((y, w)\) and is independent of \(m/M\). Separating \(m/M\) from the smooth amplitude via Mellin inversion (with variable \(s \in i\R\)), we reduce the inner \((m, m')\)-sum to a multiplicative convolution with kernel \(K_s(m'/m) = \int \Phi_s(y, w)\,e(\Psi(y, w))\,\mathrm{d}y\). Its Mellin transform
\begin{equation*}
  \widetilde K_s(it) = \iint_{\R^2} \Phi_s(y, w)\,e\!\left(\Psi(y, w) + \frac{t}{2\pi}w\right)\mathrm{d}y\,\mathrm{d}w
\end{equation*}
is a two-dimensional oscillatory integral whose Hessian satisfies \(|\det\operatorname{Hess}(\Psi)| \asymp D^2\) uniformly on the support. Applying Lemma~\ref{lem:2d-oscillatory} for \(|t| \ll D\) and integrating by parts in \(w\) for \(|t| \gg D\), we obtain \(\widetilde K_s(it) \ll_s D^{-1}\bigl(1 + (t/D)^2\bigr)^{-1}\), saving a factor of \(D\).

By Mellin inversion of \(\widetilde K_s(it)\), we then separate \(m^{it}\) and \((m')^{-it}\) along each paired residue class \(m \equiv r_0 \pmod{|c|}\), \(m' \equiv -br_0 \pmod{|c|}\), obtaining the bilinear form bound (Lemma~\ref{lem:bilinear-bound})
\begin{equation*}
  \sumstar_{\substack{m, m' \asymp M \\ m' \equiv -bm \bmod |c|}} qq'\lambda_f(m)\overline{\lambda_f(m')}\,\mathcal I(h; m, m', q, q')
  \ll k^{\varepsilon} Q^2 L\left(1 + \frac{M}{|c|D}\right)\sum_{m \asymp M} |\lambda_f(m)|^2,
\end{equation*}
where the star restricts summation to \((m, q) = (m', q') = 1\). Multiplying by the \(O(H^2 U^2)\) triples \((h, a, b)\) and summing over dyadic \(1 \le U \ll \mathcal U\) (with \(|c| \asymp H^2 U\)), we obtain \(\Omega^{\ne 0} \ll k^{\varepsilon} Q^2 LM\bigl(H^2 \mathcal U^2 + M\mathcal U/D\bigr)\). In the generic case, \(M/(H^2 \mathcal U D) = Q^2/(k^2 \mathcal U) \asymp k^{-1/7} = o(1)\), so the first term dominates and gives \(\Omega^{\ne 0} \ll k^{\varepsilon} Q^2 LM H^2 \mathcal U^2\). Substituting this into \eqref{eq:sketch-cauchy} yields a nonzero-frequency contribution of
\begin{equation}\label{eq:sketch-nonzero}
  k^{\varepsilon}\frac{QL}{N}H\mathcal U = k^{\varepsilon}\frac{k^2 Q^2}{N}.
\end{equation}
Combining \eqref{eq:sketch-zero} and \eqref{eq:sketch-nonzero} with \(Q = \sqrt{N}\,k^{-5/14}\) for \(k^{18/7} < N \le k^{3+\varepsilon}\), we conclude that
\begin{equation*}
  \frac{S_\eta(N)}{\sqrt{N}}
  \ll k^{\varepsilon}\left(\frac{N}{Q^{3/2}} + \frac{k^2 Q^2}{N}\right)
  = k^{\varepsilon}\left(N^{1/4} k^{15/28} + k^{9/7}\right)
  \ll k^{9/7+\varepsilon},
\end{equation*}
which yields the bound of Theorem~\ref{thm:main-theorem} in the generic case.

\subsection{Organization of the paper}
The rest of the paper is organized as follows. In Section~\ref{sec:Preliminaries}, we review basic properties of \(\mathrm{GL}(3)\) and \(\mathrm{GL}(2)\) automorphic forms, the approximate functional equation, and oscillatory integral estimates, and prove our scale-invariant delta-method identity in Lemma~\ref{lem:delta}. In Section~\ref{sec:reduction}, we reduce Theorem~\ref{thm:main-theorem} to the range \(k^{18/7} < N \le k^{3+\varepsilon}\) and apply the delta symbol with parameter \(Q/r\). In Section~\ref{sec:Voronoi}, we apply the \(\mathrm{GL}(3)\) and \(\mathrm{GL}(2)\) Voronoi summation formulas and evaluate the resulting complete character sum.
In Section~\ref{sec:transforms}, we analyze the Voronoi and delta-method integral transforms in the main parameter range.
In Section~\ref{sec:Cauchy-Poisson}, we apply Cauchy's inequality and Poisson summation in the dual \(\mathrm{GL}(3)\) variable \(n_2\). In Section~\ref{sec:main-range}, we establish the parametrization of the congruence condition, prove the bilinear form estimate, and bound the zero and nonzero frequencies in the main range.
The complementary parameter ranges are treated in Section~\ref{sec:complementary-ranges},
and the proof of Theorem~\ref{thm:main-theorem} is completed in Section~\ref{sec:ProofofmainThm}.

\medskip
\noindent\textbf{Notation.} Throughout the paper, \(\varepsilon > 0\) denotes an arbitrarily small constant and \(A > 0\) an arbitrarily large constant, both of which may be different at each occurrence. We use the standard Vinogradov notation \(f \ll g\) (equivalently, \(f = O(g)\)) to mean \(|f| \le Cg\) for some constant \(C > 0\), write \(f \asymp g\) to mean \(f \ll g \ll f\), and write \(\ll_*\) or \(O_*\) to indicate dependence on a parameter \(*\). Unless otherwise indicated, all implied constants are allowed to depend on the fixed form \(\pi\) and on \(\varepsilon\), and we suppress this dependence from the notation. By ``negligible'' we mean \(O_A(k^{-A})\) for any \(A > 0\). We also write \(e(x) = e^{2\pi i x}\), \(q \sim P\) for \(P \le q < 2P\), and \(\ell \mid n^\infty\) if every prime factor of \(\ell\) divides \(n\).

\section{Preliminaries}\label{sec:Preliminaries}
In this section, we recall the standard analytic tools needed for our proof and establish a scale-invariant variant of the Heath-Brown delta method.

\subsection{Automorphic forms and \(L\)-functions}
Let \(f\) be a Hecke--Maass cusp form for \(\mathrm{SL}(2,\mathbb{Z})\) with Laplacian eigenvalue \(1/4 + k^2\) (\(k > 0\)),
and let \(\lambda_f(n) \in \mathbb{R}\) denote the normalized Fourier coefficients.
The Fourier expansion of \(f\) is given by
\begin{equation*}
  f(z) = \sqrt{y} \sum_{n\ne0} \lambda_f(n) K_{ik}(2 \pi |n| y) e(nx).
\end{equation*}
Rankin--Selberg theory gives (see Iwaniec \cite[Lemma~1]{Iwaniec1992})
\begin{equation}\label{eq:RankinSelbergGL2}
  \sum_{n \leq x} |\lambda_f(n)|^2 \ll k^\varepsilon x.
\end{equation}
By Cauchy's inequality and dyadic decomposition, it follows that
\begin{equation}\label{eq:sum-GL2-div}
  \sum_{n \le Y} \frac{|\lambda_f(n)|}{n} \ll k^\varepsilon \log(2Y).
\end{equation}
The \(L\)-function associated to \(f\) is defined by
\begin{equation*}
  L(s, f) = \sum_{n=1}^{\infty} \frac{\lambda_f(n)}{n^s}.
\end{equation*}

Let \(\pi\) be a Hecke--Maass cusp form for \(\mathrm{SL}(3, \mathbb{Z})\) of type \(\nu = (\nu_1, \nu_2)\)
with the normalized Fourier coefficients \(\lambda_\pi(m_1, m_2)\). The Fourier--Whittaker expansion of \(\pi\) is given by (see Goldfeld \cite[Chapter~6]{Goldfeld2006})
\begin{equation*}
  \pi(z) = \!\!\!\!\sum_{\gamma\in U_2(\mathbb Z)\backslash \mathrm{SL}(2,\mathbb Z)}
        \sum_{m_1=1}^{\infty} \sum_{m_2\ne0}
        \frac{\lambda_{\pi}(m_1,m_2)}{|m_1m_2|}
        W_{\mathrm{Jacquet}} \! \left(
        \begin{pmatrix}
          |m_1 m_2|&&\\
          & m_1 &\\
          & & 1
        \end{pmatrix}
        \begin{pmatrix}
          \gamma & \\
          & 1
        \end{pmatrix}
        z, \nu, \psi_{1, \frac{m_2}{|m_2|}}
        \right).
\end{equation*}
The dual form \(\tilde{\pi}\) of \(\pi\) has Fourier coefficients satisfying \(\lambda_{\tilde{\pi}}(m_1, m_2) = \lambda_\pi(m_2, m_1)\). Moreover, \(\overline{\lambda_\pi(m_1, m_2)} = \lambda_\pi(m_2, m_1)\).
The Rankin--Selberg theory gives
\begin{equation}\label{eq:RankinSelbergGL3}
  \sum_{r^2n \leq x} |\lambda_\pi (r, n)|^2 \ll_\pi x.
\end{equation}
By M\"obius inversion and the multiplicativity of the Fourier coefficients \cite[Theorem~6.4.11]{Goldfeld2006}, we have the Hecke relation
\begin{equation}\label{eq:GL3-coefficient-Mobius}
  \lambda_\pi(r, n) = \sum_{d \mid (r, n)} \mu(d)\,\lambda_\pi(r/d, 1)\,\lambda_\pi(1, n/d).
\end{equation}
Hence, we have the individual bounds
\begin{equation}\label{eq:RankinSelbergGL3-individual}
  \lambda_\pi (r, n) \ll_\pi (rn)^{\theta_3 + \varepsilon},
\end{equation}
where \(\theta_3 \leq 5/14\) is the bound towards the Ramanujan conjecture for \(\mathrm{GL}(3)\) \cite{Kim2003}.
Using \eqref{eq:GL3-coefficient-Mobius}, we have
\begin{align}\label{eq:sum-GL3-div}
  \sum_{r \le Y} \frac{|\lambda_\pi(r, n)|}{r}
  &\le \sum_{\substack{d\mid n \\ d\le Y}}
  \frac{|\lambda_\pi(1, n/d)|}{d}
  \sum_{\ell \le Y/d}\frac{|\lambda_\pi(\ell,1)|}{\ell} \notag \\
  &\ll_\pi n^{1/2}\log(2Y)\sum_{d\mid n}d^{-3/2}
  \ll_\pi n^{1/2}\log(2Y).
\end{align}
The \(L\)-function associated to \(\pi\) is defined by
\begin{equation*}
  L(s, \pi) = \sum_{n=1}^{\infty} \frac{\lambda_{\pi}(1, n)}{n^s}.
\end{equation*}

The \(\mathrm{GL}(3) \times \mathrm{GL}(2)\) Rankin--Selberg \(L\)-function associated to \(\pi\) and \(f\) is defined in the half-plane \(\Re(s) > 1\) by
\begin{equation}\label{eq:The-expansion-of-L}
  L(s, \pi \otimes f) = \sum_{r=1}^{\infty} \sum_{n=1}^{\infty} \frac{\lambda_{\pi}(r, n) \lambda_f(n)}{(r^2 n)^s}.
\end{equation}
It admits an analytic continuation to an entire function on \(\mathbb{C}\) and satisfies the functional equation
\begin{equation}\label{eq:functionalequation}
  \Lambda(s, \pi \otimes f) = \epsilon_{\pi \otimes f} \Lambda(1-s, \tilde{\pi} \otimes f),
\end{equation}
where \(\epsilon_{\pi \otimes f}\) is the root number with modulus 1,
\begin{equation*}
  \Lambda(s, \pi \otimes f) = L_\infty(s, \pi \otimes f) L(s, \pi \otimes f),
\end{equation*}
and
\begin{align*}
  L_\infty(s, \pi \otimes f) &= \prod_{j=1}^{3} \prod_{\pm} \Gamma_\mathbb{R}\left(s+\kappa_f-\alpha_j\pm ik\right),
\end{align*}
with \(\Gamma_\mathbb{R}(s) \coloneqq \pi^{-s/2} \Gamma(s/2)\).
Here \(\kappa_f=0\) if \(f\) is even and \(\kappa_f=1\) if \(f\) is odd, and  \(\alpha_1, \alpha_2, \alpha_3\) are the Langlands parameters of \(\pi\), given by
\begin{equation*}
  \alpha_1 = -\nu_1 - 2\nu_2 + 1, \qquad
  \alpha_2 = -\nu_1 + \nu_2, \qquad
  \alpha_3 = 2\nu_1 + \nu_2 - 1.
\end{equation*}
Moreover, we have \(L(s, \tilde{\pi} \otimes f) = \overline{L(\bar{s}, \pi \otimes f)}\).

\subsection{The approximate functional equation}
We have the following approximate functional equation for \(L(1/2, \pi \otimes f)\).
\begin{lemma}\label{lem:the-approximate-functional-equation}
For any \(\varepsilon > 0\), we have
\begin{equation}\label{eq:approximate-functional-equation}
 |L(1/2,\pi\otimes f)|
 \ll_{\pi,\varepsilon}
 k^\varepsilon\max_{N\le k^{3+\varepsilon}}
 \frac{|S(N)|}{\sqrt N}+k^{-2026},
\end{equation}
where the maximum runs over \(N=2^{\alpha/2}\) with \(\alpha\in\mathbb Z\), \(\alpha\ge-1\), and
\[
 S(N)=\sum_{r\ge1}\sum_{n\ge1}\lambda_\pi(r,n)\lambda_f(n)
       V_N\!\left(\frac{r^2n}{N}\right).
\]
Here each \(V_N\) is a smooth function supported in \([1,2]\)
satisfying \(\|V_N^{(j)}\|_\infty\ll_{\pi,j}1\) uniformly in \(N\) and \(k\) for every integer \(j\ge0\).
\end{lemma}
\begin{remark}
  When no confusion can arise, we will omit the subscript \(N\) and write \(V\) for \(V_N\).
\end{remark}

\begin{proof}
  Applying \cite[Theorem~5.3]{IwaniecKowalski2004} with \(s = 1/2\), \(X = 1\), and \(G(u) = e^{u^2}\), we obtain
\begin{equation*}
  L(1/2, \pi \otimes f)
  =\sum_{r\ge1}\sum_{n \ge 1}
  \frac{\lambda_\pi(r,n)\lambda_f(n)}{r \sqrt n}\,W(r^2n)
  +\epsilon_{\pi \otimes f}
  \frac{L_\infty(1/2, \tilde\pi \otimes f)}
      {L_\infty(1/2, \pi \otimes f)}
  \sum_{r\ge1}\sum_{n \ge 1}
  \frac{\lambda_{\tilde\pi}(r, n)\lambda_f(n)}{r \sqrt n}\,
  \overline{W(r^2n)},
\end{equation*}
where
\[
 W(y) = \frac{1}{2\pi i} \int_{(3)}
   y^{-u} e^{u^2}
   \frac{L_\infty(1/2+u, \pi \otimes f)}
        {L_\infty(1/2, \pi \otimes f)}
   \,\frac{\mathrm{d}u}{u}.
\]
Since \(\lambda_{\tilde\pi}(r, n) = \overline{\lambda_\pi(r, n)}\)
and \(\lambda_f(n) \in \mathbb{R}\), the second sum is the complex conjugate of the first. Moreover, as
\(L_\infty(1/2, \tilde\pi \otimes f)
 =\overline{L_\infty(1/2, \pi \otimes f)}\) and \(|\epsilon_{\pi \otimes f}| = 1\),
we have
\[
  |L(1/2, \pi \otimes f)|
  \le 2\left|\sum_{r \ge 1}\sum_{n \ge 1}
   \frac{\lambda_\pi(r, n)\lambda_f(n)}{r \sqrt n}\,W(r^2n)\right|.
\]
The analytic conductor of \(L(s, \pi \otimes f)\) at the central point is \(\asymp k^6\).
Then, by \cite[Proposition~5.4]{IwaniecKowalski2004}, the weight function \(W\) satisfies
\begin{equation}\label{eq:approximate-derivative-W}
  y^j W^{(j)}(y) \ll_{j,A} \left(1 + \frac{y}{k^3}\right)^{-A},
\end{equation}
for every integer \(j \ge 0\) and every \(A > 0\).

Choose a smooth partition of unity
\begin{equation*}
    \sum_{\alpha=-\infty}^{\infty}
    p\left(\frac{x}{2^{\alpha/2}}\right)
    = 1,
    \qquad x>0,
\end{equation*}
where \(p\) is a smooth function compactly supported in \([1,2]\).
Setting \(N = 2^{\alpha/2}\) and \(V_N(x)=p(x)x^{-1/2}W(Nx)\), we have \(\operatorname{supp} V_N \subset [1, 2]\). Thus, the derivative bound \eqref{eq:approximate-derivative-W} for \(W\) yields
\[
  V_N^{(j)}(x) \ll_{j, A} \left(1 + \frac{N}{k^3}\right)^{-A},
\]
uniformly in \(x\) for every integer \(j\ge 0\) and every \(A > 0\). In particular, \(\|V_N^{(j)}\|_\infty \ll_{\pi, j} 1\). Furthermore,
\begin{align}\label{eq:approximate-dyadic}
  \sum_{r\ge1}\sum_{n \ge 1} \frac{\lambda_\pi(r, n)\lambda_f(n)}{r \sqrt n}\,W(r^2n)
  &= \sum_{\substack{N=2^{\alpha/2} \\ \alpha \ge -1}}
    \sum_{r\ge1}\sum_{n \ge 1}  
    \frac{\lambda_\pi(r, n)\lambda_f(n)}{r \sqrt n}\,
    p\!\left(\frac{r^2n}{N}\right) W(r^2n) \notag\\
  &= \sum_{\substack{N=2^{\alpha/2} \\ \alpha \ge -1}}
    \frac{1}{\sqrt N}\sum_{r\ge1}\sum_{n \ge 1}  
    \lambda_\pi(r, n)\lambda_f(n)
    V_N\!\left(\frac{r^2n}{N}\right).
\end{align}
Here only the scales with \(\alpha \ge - 1\) contribute.
By Cauchy's inequality and the Rankin--Selberg bounds \eqref{eq:RankinSelbergGL3} and \eqref{eq:RankinSelbergGL2}, the total contribution of the scales \(N > k^{3+\varepsilon}\) is bounded by
\[
 \ll
 \sum_{N > k^{3+\varepsilon}} \frac{1}{\sqrt N}\left(\frac{N}{k^3}\right)^{-A} \sum_{r^2n \asymp N} |\lambda_\pi(r,n)\lambda_f(n)|
 \ll
 k^{-2026},
\]
upon choosing \(A\) sufficiently large in terms of \(\varepsilon\).
Since there are \(O_\varepsilon(\log k)\) dyadic scales with \(2^{-1/2} \le N \le k^{3+\varepsilon}\), combining this tail bound with \eqref{eq:approximate-dyadic} establishes \eqref{eq:approximate-functional-equation}.
\end{proof}

\subsection{The Poisson summation formula}
We recall the Poisson summation formula over an arithmetic progression.
\begin{lemma}\label{lem:Poisson-progression}
  Let \(\beta \in \mathbb{Z}\) and \(c \in \mathbb{Z}_{\geq 1}\).
  For any Schwartz function \(f\colon \mathbb{R} \to \mathbb{C}\), we have
  \begin{equation*}
      \sum_{\substack{n\in\mathbb{Z} \\ n\equiv\beta\bmod c}}
      f(n)
      =
      \frac{1}{c}\sum_{n\in\mathbb{Z}}
      \widehat{f}\left(\frac{n}{c}\right)
      e\left(\frac{n\beta}{c}\right),
  \end{equation*}
  where
  \(\widehat{f}(y) = \int_{\mathbb{R}}f(x)e(-xy)\,\mathrm{d}x\)
  is the Fourier transform of \(f\).
\end{lemma}
\begin{proof}
  See, for example \cite[Equation~(4.24)]{IwaniecKowalski2004}.
\end{proof}

\subsection{The \(\mathrm{GL}(3)\) Voronoi summation formula}
Let \(\pi\) be a Hecke--Maass cusp
form of type \((\nu_1,\nu_2)\) for \(\mathrm{SL}(3,\mathbb{Z})\) with Langlands parameters \(\alpha_1, \alpha_2, \alpha_3\) and normalized Fourier coefficients \(\lambda_\pi(r,n)\).
Let \(\psi\) be a smooth compactly supported function on \((0,\infty)\),
and let \(\widetilde{\psi}\) denote its Mellin transform.
For \(\sigma>5/14\), we define
\begin{equation}
    \label{eq:GL3-Voronoi-Kernel}
    \Psi^{\pm}(z)
    \coloneqq \frac{z}{2\pi i}
    \int_{(\sigma)} (\pi^{3}z)^{-s}
    \gamma^{\pm}(s) \widetilde{\psi}(1-s)\,\mathrm{d}s,
\end{equation}
with
\begin{equation}
    \gamma^{\pm}(s)
    \coloneqq \prod_{j=1}^{3}
    \frac{\Gamma\left(\frac{s+\alpha_j}{2}\right)}
         {\Gamma\left(\frac{1-s-\alpha_j}{2}\right)}
    \pm \frac{1}{i}\prod_{j=1}^{3}
    \frac{\Gamma\left(\frac{1+s+\alpha_j}{2}\right)}
         {\Gamma\left(\frac{2-s-\alpha_j}{2}\right)}.
\end{equation}
Note that changing \(\psi(y)\) to \(\psi(y/N)\) for a positive real number
\(N\) has the effect of changing \(\Psi^{\pm}(z)\) to \(\Psi^{\pm}(zN)\).

The \(\mathrm{GL}(3)\) Voronoi summation formula was first proved by
Miller--Schmid~\cite{MillerSchmid2006}. 
We use the following formulation due to Goldfeld--Li~\cite{GoldfeldLi2006} with slightly renormalized variables (see Blomer~\cite[Lemma~3]{Blomer2012}).

\begin{lemma}\label{lem:gl3-voronoi}
  Let \(r, c \in \mathbb{Z}_{\ge 1}\) and \(d, \bar{d} \in \mathbb{Z}\) with \((c, d) = 1\) and \(d\bar{d} \equiv 1 \pmod{c}\). Then
  \begin{equation*}
    \sum_{n=1}^{\infty}
    \lambda_\pi(r, n)
    e\!\left(\frac{n\bar{d}}{c}\right) \psi(n)
    =
    \frac{c\pi^{3/2}}{2}
    \sum_{\pm} \sum_{n_1 \mid cr} \sum_{n_2=1}^{\infty}
    \frac{\lambda_\pi(n_2, n_1)}{n_1 n_2}
    S\!\left(rd, \pm n_2; \frac{rc}{n_1}\right)
    \Psi^{\pm}\!\left(\frac{n_1^{2} n_2}{c^{3} r}\right),
  \end{equation*}
  where \(S(a, b; m) \coloneqq \sum_{v(m)}^{*} e\left(\frac{av+b\bar{v}}{m}\right)\) denotes the classical Kloosterman sum.
\end{lemma}

For large arguments, the integral transform \(\Psi^{\pm}(z)\) admits the following asymptotic expansion.
\begin{lemma}\label{lem:gl3-kernel-expansion}
Suppose \(\psi\) is a smooth function compactly supported on \([N,2N]\). Let \(\Psi^{\pm}\) be defined in \eqref{eq:GL3-Voronoi-Kernel}.
Then for any fixed integer \(L \ge 1\) and \(zN \gg 1\), we have
\begin{equation*}
 \Psi^{\pm}(z)
 = z \int_0^\infty
   \psi(y) \sum_{\ell=1}^L \frac{\gamma_\ell}{(zy)^{\ell/3}} e\!\left(\pm 3(zy)^{1/3}\right)\,\mathrm dy
  + O\!\left((zN)^{1-L/3}\right),
\end{equation*}
where the constant \(\gamma_\ell\) depends only on \(\alpha_1, \alpha_2, \alpha_3\), and \(L\).
\end{lemma}
\begin{proof}
See Li \cite[Lemma~6.1]{LiXiqing2009} and Blomer \cite[Lemma~6]{Blomer2012}.
\end{proof}

\subsection{The \(\mathrm{GL}(2)\) Voronoi summation formula}
Let \(f\) be a Hecke--Maass cusp form for
\(\mathrm{SL}(2,\mathbb{Z})\) with spectral parameter \(k\) and parity \(\epsilon_f \in \{1, -1\}\), according as \(f\) is even or odd.
Let \(g(x)\) be a smooth function compactly supported on the
positive reals, and let \(q \in \mathbb{Z}_{\ge 1}\) and \(a, \bar{a} \in \mathbb{Z}\) satisfy \((q, a) = 1\) and \(a\bar{a} \equiv 1 \pmod{q}\).

\begin{lemma}\label{lem:gl2-voronoi}
  With the notation as above, we have
  \begin{equation}
      \sum_{n\geq 1} \lambda_f(n) e\left(\frac{an}{q}\right)g(n)
      =
      q \sum_{\pm} \sum_{n\geq 1}
      \frac{\lambda_f(n)}{n}
      e\left(\mp\frac{\bar a n}{q}\right)
      G^{\pm}\left(\frac{n}{q^{2}}\right),
  \end{equation}
  where
  \begin{align}\label{eq:GL2-Voronoi-Kernel}
      G^{\pm}(y)
      &=
      \frac{\epsilon_f^{(1\mp 1)/2}}{4\pi^{2}i}
      \int_{(\sigma)}(\pi^{2}y)^{-s}
      \Biggl(
      \frac{
          \Gamma\left(\frac{1+s+ik}{2}\right)
          \Gamma\left(\frac{1+s-ik}{2}\right)
      }{
          \Gamma\left(\frac{-s+ik}{2}\right)
          \Gamma\left(\frac{-s-ik}{2}\right)
      }
      \mp
      \frac{
          \Gamma\left(\frac{2+s+ik}{2}\right)
          \Gamma\left(\frac{2+s-ik}{2}\right)
      }{
          \Gamma\left(\frac{1-s+ik}{2}\right)
          \Gamma\left(\frac{1-s-ik}{2}\right)
      }
      \Biggr)\widetilde{g}(-s)\,\mathrm{d}s \notag\\
      &=
      \epsilon_f^{(1\mp 1)/2}y
      \int_{0}^{\infty}
      g(x)J_f^{\pm}\left(4\pi\sqrt{yx}\right)\,\mathrm{d}x,
  \end{align}
  with \(\sigma > \theta_2 - 1\) and
  \begin{equation*}
      J_f^{+}(x)
      =
      \frac{-\pi}{\sin(\pi ik)}
      \bigl(J_{2ik}(x) - J_{-2ik}(x)\bigr),
      \qquad
      J_f^{-}(x)
      =
      4 \cosh (\pi k) K_{2ik}(x).
  \end{equation*}
  Here, \(\theta_2 \le 7/64\) is the Kim--Sarnak bound toward the Ramanujan conjecture for \(\mathrm{GL}(2)\) \cite[Appendix~2]{Kim2003}.
\end{lemma}

\begin{proof}
    See \cite[Equations (1.12) \& (1.15)]{MillerSchmid2006} and \cite[Appendix A]{KowalskiMichelVanderKam2002}.
\end{proof}

\subsection{Weight functions}
Following \cite[Section~2]{KiralPetrowYoung2019}, let \(\mathcal{F}\) be an index set and
\(X = X_T \colon \mathcal{F} \to \mathbb{R}_{\geq 1}\)
be a function of \(T \in \mathcal{F}\). A family
\(\{w_T\}_{T \in \mathcal{F}}\) of smooth functions supported on a product of dyadic intervals in \(\mathbb{R}_{>0}^{d}\) is called
\(X\)-\emph{inert} if for each
\(j = (j_1, \ldots, j_d) \in \mathbb{Z}_{\geq 0}^{d}\) we have
\begin{equation*}
    \sup_{T \in \mathcal{F}}
    \sup_{(x_1, \ldots, x_d) \in \mathbb{R}_{>0}^{d}}
    X_T^{-j_1 - \cdots - j_d}
    \left|
        x_1^{j_1} \cdots x_d^{j_d}
        w_T^{(j_1, \dots, j_d)}(x_1, \dots, x_d)
    \right|
    \ll_{j_1, \dots, j_d} 1.
\end{equation*}


\subsection{Oscillatory integrals}
We will repeatedly use the following integration by parts and stationary phase estimates.

\begin{lemma}\label{lem:non-stationary-phase}
Let \(Y \geq 1\) and \(X, V, R, Q > 0\). Suppose that \(w\) is a smooth
function with support on \([\alpha, \beta]\) satisfying
\(w^{(j)}(\xi) \ll_j XV^{-j}\) for all \(j \geq 0\).
Suppose that \(h\) is smooth and real-valued on \([\alpha, \beta]\) such that
\(|h'(\xi)| \gg R\) and \(h^{(j)}(\xi) \ll_j YQ^{-j}\) for all \(j \geq 2\).
Then, for any \(A > 0\), we have
\begin{equation*}
    \int_{\mathbb{R}} w(\xi) e(h(\xi))\,\mathrm{d}\xi
    \ll_A (\beta - \alpha)X
    \left[
        \left(\frac{QR}{\sqrt{Y}}\right)^{-A} + (RV)^{-A}
    \right].
\end{equation*}
\end{lemma}

\begin{proof}
  See \cite[Lemma~8.1]{BlomerKhanYoung2013}.
\end{proof}

\begin{lemma}[Stationary phase]\label{lem:stationary-phase}
Suppose \(w_T\) is \(X\)-inert in \(t_1, \dots, t_d\),
supported on \(t_i \asymp X_i\) for \(i=1, 2, \dots,d\).
Suppose that on the support of \(w_T\), \(h=h_T\) satisfies that
\begin{equation*}
    \frac{\partial^{a_1+a_2+\cdots+a_d}}
         {\partial t_1^{a_1}\cdots\partial t_d^{a_d}}
    h(t_1,t_2,\ldots,t_d)
    \ll_{a_1,\ldots,a_d}
    \frac{Y}{X_1^{a_1}X_2^{a_2}\cdots X_d^{a_d}},
\end{equation*}
for all \(a_1,\ldots,a_d\in\mathbb{Z}_{\geq 0}\).
Suppose
\(\frac{\partial^2}{\partial t_1^2}h(t_1,t_2,\ldots,t_d)
 \gg Y/X_1^2\)
for all \(t_1,t_2,\ldots,t_d\) in the support of \(w_T\),
and there exists \(t_0\in\mathbb{R}\), such that
\(\frac{\partial}{\partial t_1}h(t_0,t_2,\ldots,t_d)=0\) (note \(t_0\) is necessarily unique).
Suppose that \(Y/X^2\geq R\geq 1\). Then
\begin{equation*}
    \int_{\mathbb{R}}
    w_T(t_1,t_2,\ldots,t_d)
    e^{ih(t_1,t_2,\ldots,t_d)}\,\mathrm{d}t_1
    =\frac{X_1}{\sqrt{Y}}
    e^{ih(t_0,t_2,\ldots,t_d)}
    W_T(t_2,\ldots,t_d)
    +O_A(X_1R^{-A}),
\end{equation*}
for some \(X\)-inert family of functions \(W_T\) and any \(A>0\).
\end{lemma}

\begin{proof}
See \cite[Proposition~8.2]{BlomerKhanYoung2013} and \cite[Section~3]{KiralPetrowYoung2019}.
\end{proof}

We next establish a two-dimensional oscillatory integral estimate, which will be a key input in the bilinear form estimate of Section~\ref{sec:main-range}.

\begin{lemma}\label{lem:2d-oscillatory}
Let \(K \subset \Omega \subset \mathbb{R}^2\) with \(K\) compact and \(\Omega\) open, and let \(D > 0\) and \(B > 0\).
Let \(\Phi \in C_c^\infty(\mathbb{R}^2)\) be supported in \(K\), and let \(\Theta \in C^\infty(\Omega)\) be real-valued. Suppose that on \(\Omega\),
\begin{equation*}
  \partial_x^{i_1} \partial_y^{i_2} \Phi(x,y) \ll_{i_1,i_2} B \quad (i_1, i_2 \ge 0),
  \qquad
  \partial_x^{i_1} \partial_y^{i_2} \Theta(x,y) \ll_{i_1,i_2} D \quad (i_1 + i_2 \ge 2),
\end{equation*}
and 
\begin{equation*}
  |\det\operatorname{Hess}(\Theta)(x,y)|
  = \mathrm{abs} \left|
  \begin{matrix}
    \partial_{xx} \Theta(x,y) & \partial_{xy} \Theta(x,y) \\
    \partial_{yx} \Theta(x,y) & \partial_{yy} \Theta(x,y)
  \end{matrix}
  \right|
  \gg D^2.
\end{equation*}
Then
\begin{equation}\label{eq:2d-integral-estimate}
  I = \iint_{\mathbb{R}^2} \Phi(x,y)\,e\bigl(\Theta(x,y)\bigr)\,\mathrm{d}x\,\mathrm{d}y
  \ll B D^{-1},
\end{equation}
where the implied constant depends only on \(K\), \(\Omega\), and finitely many implied constants in the hypotheses.
\end{lemma}

\begin{proof}
By homogeneity, we may assume without loss of generality that \(B = 1\). For \(0 < D \le 1\), the bound \eqref{eq:2d-integral-estimate} is trivial. Hence we assume \(D > 1\).

Let \(|\cdot|\) denotes the Euclidean norm on \(\mathbb{R}^2\).
Write \(z = (x,y) \in \mathbb{R}^2\) and \(H(z) \coloneqq \operatorname{Hess}(\Theta)(z)\). 
Since \(H(z)\) is a \(2 \times 2\) matrix with entries \(O(D)\) and \(|\det H(z)| \gg D^2\), its inverse \(H(z)^{-1} = (\det H(z))^{-1}\operatorname{adj} H(z)\) has entries \(O(D^{-1})\). Consequently, \(|u| = |H(z)^{-1} H(z) u| \ll D^{-1}|H(z) u|\), so \(|H(z) u| \gg D|u|\) for all \(z \in \Omega\) and \(u \in \mathbb{R}^2\).
For any open disk \(U \subset \Omega\) of radius \(\delta \in (0, \tfrac{1}{2}]\) centered at \(z^* \in K\), we have
\begin{equation*}
  \nabla\Theta(z) - \nabla\Theta(z - u)
  = \int_0^1 H(z - \tau u)u\,\mathrm{d}\tau
  = H(z^*)u + O(\delta D|u|)
  \qquad (z, z - u \in U).
\end{equation*}
Here, the first equality follows from the fundamental theorem of calculus, and the second equality from the mean value theorem.

Now fix \(\delta \in (0, \tfrac{1}{2}]\) sufficiently small (depending only on \(K\), \(\Omega\)) so that every open disk \(U\) of radius \(\delta\) centered in \(K\) satisfies \(\overline{U} \subset \Omega\), and so that for \(u \ne 0\) the unit vector \(v_u \coloneqq H(z^*)u / |H(z^*)u|\) satisfies
\begin{equation}\label{eq:directional-grad-lower}
  v_u \cdot \bigl(\nabla\Theta(z) - \nabla\Theta(z - u)\bigr) \gg D|u|
  \qquad (z, z - u \in U).
\end{equation}

Since \(K\) is compact, we can cover \(K\) by finitely many open disks \(U_1, \dots, U_M\) of radius \(\delta\) centered at points of \(K\) (each satisfying \(\overline{U}_m \subset \Omega\)). Let \(\rho_1, \dots, \rho_M\) be smooth functions with \(\rho_m \in C_c^\infty(U_m)\) such that \(\sum_{m=1}^M \rho_m(z) = 1\) for all \(z \in K\). Then
\begin{equation*}
  I = \sum_{m=1}^M \iint_{\mathbb{R}^2} \rho_m(z)\Phi(z)\,e\bigl(\Theta(z)\bigr)\,\mathrm{d}z.
\end{equation*}
Since each \(\rho_m\Phi\) is supported in a compact subset of \(U_m\) and satisfies the same derivative bounds as \(\Phi\),
it suffices to prove \eqref{eq:2d-integral-estimate} assuming that \(\operatorname{supp}\Phi\) is a compact subset of one such disk \(U\) centered at \(z^* \in K\).

Squaring \(|I|\) and changing variables \(z' = z - u\), we have
\begin{equation*}
  |I|^2 = \iint_{|u| \le 2\delta} J(u)\,\mathrm{d}u,
  \qquad
  J(u) \coloneqq \iint_{U \cap (U+u)} \Phi(z)\overline{\Phi(z - u)}\,e\bigl(\Theta(z) - \Theta(z - u)\bigr)\,\mathrm{d}z.
\end{equation*}
For \(|u| \le D^{-1}\), the trivial bound \(J(u) \ll 1\) gives \(\iint_{|u| \le D^{-1}} |J(u)|\,\mathrm{d}u \ll D^{-2}\).
For \(D^{-1} < |u| \le 2\delta\), choose a unit vector \(v_u^\perp \in S^1\) orthogonal to \(v_u\) and change variables \(z = z^* + \xi v_u + \eta v_u^\perp\), obtaining
\begin{equation*}
  J(u) = \int_{-\delta}^{\delta} \left(\int_{\mathbb{R}} w_\eta(\xi)\,e\bigl(\theta_\eta(\xi)\bigr)\,\mathrm{d}\xi\right) \mathrm{d}\eta,
\end{equation*}
where \(w_\eta(\xi) = \Phi(z)\overline{\Phi(z - u)}\) is compactly supported inside \(\{\xi \in (-\delta, \delta) : z, z - u \in U\}\) and \(\theta_\eta(\xi) = \Theta(z) - \Theta(z - u)\).
Here \(w_\eta^{(j)}(\xi) \ll_j 1\) for all \(j \ge 0\). On \(\operatorname{supp} w_\eta\), \eqref{eq:directional-grad-lower} gives \(\theta_\eta'(\xi) \gg D|u|\), while the mean value theorem gives
\begin{equation*}
  \theta_\eta^{(j)}(\xi) = \partial_{v_u}^j\Theta(z) - \partial_{v_u}^j\Theta(z - u) \ll_j D|u| \qquad (j \ge 2).
\end{equation*}
By Lemma~\ref{lem:non-stationary-phase} in \(\xi\) with \(X = V = Q = 1\), \(R = Y = D|u| > 1\), and \(A = 6\), it follows that \(J(u) \ll (D|u|)^{-3}\). Hence, we have
\begin{equation*}
  \iint_{D^{-1} < |u| \le 2\delta} |J(u)|\,\mathrm{d}u
  \ll D^{-3} \int_{D^{-1}}^{\infty} r^{-2}\,\mathrm{d}r
  = D^{-2}.
\end{equation*}
Combining both ranges yields \(|I|^2 \ll D^{-2}\), and hence \(|I| \ll D^{-1}\).

This completes the proof of Lemma~\ref{lem:2d-oscillatory}.
\end{proof}

\subsection{Stirling's formula}\label{subsec:Stirling}
For any fixed \(\sigma \in \mathbb R\), real \(|t| \ge 10\), and any \(J \ge 0\), we have Stirling's formula
\begin{equation*}
 \Gamma(\sigma + it)
 = e^{-\pi|t|/2} |t|^{\sigma-1/2}
   \exp\!\left(it\log\frac{|t|}{e}\right)
   \left(a_{\sigma,J}(t)+O_{\sigma,J}(|t|^{-J})\right),
\end{equation*}
where
\begin{equation*}
  t^j \frac{\partial^j}{\partial t^j} a_{\sigma,J}(t)
  \ll_{j,\sigma,J} 1
\end{equation*}
for all fixed \(j \in \mathbb{Z}_{\ge 0}\). Similarly, we have
\begin{equation*}
  \frac{1}{\Gamma(\sigma + it)}
  = e^{\pi|t|/2} |t|^{-\sigma + 1/2}
    \exp\left(-it\log\frac{|t|}{e}\right)
    \left(b_{\sigma,J}(t) + O_{\sigma,J}(|t|^{-J})\right),
\end{equation*}
where
\begin{equation*}
  t^j \frac{\partial^j}{\partial t^j} b_{\sigma,J}(t)
  \ll_{j,\sigma,J} 1
\end{equation*}
for all fixed \(j \in \mathbb{Z}_{\ge 0}\). Hence
\begin{equation}\label{eq:gamma-ratio}
  \frac{\Gamma(\sigma+it)}{\Gamma(\sigma-it)}
  = \exp\left(2it\log\frac{|t|}{e}\right)
    \left(c_{\sigma,J}(t) + O_{\sigma,J}(|t|^{-J})\right),
\end{equation}
where
\begin{equation*}
  t^j \frac{\partial^j}{\partial t^j} c_{\sigma,J}(t)
  \ll_{j,\sigma,J} 1
\end{equation*}
for all fixed \(j \in \mathbb{Z}_{\ge 0}\).

\subsection{A scale-invariant delta method}
Let \(\delta \colon \mathbb{Z} \to \{0,1\}\) denote the Kronecker delta symbol:
\begin{equation*}
  \delta(n) =
  \begin{cases}
    1, & \text{ if }\ n = 0,\\
    0, & \text{ otherwise}.
  \end{cases}
\end{equation*}
To separate the oscillation of the Fourier coefficients \(\lambda_\pi(r,n)\) and \(\lambda_f(n)\) arising in the convolution sum \(S(N)\), we formulate a scale-invariant variant of the Heath-Brown delta method \cite{HeathBrown1996} (originally introduced by Duke, Friedlander, and Iwaniec \cite{DFI1993}), in which the normalization factor \(\eta(Q)\) is kept explicitly on the left-hand side so that the weight \(g(q,x;Q)\) depends on \((q,Q)\) only through the ratio \(q/Q\).

Fix a nonnegative function \(\omega \in C_c^\infty((1/2, 1))\) with
\(\int_{-\infty}^\infty \omega(t)\,\mathrm{d}t=1\), and an even function \(\chi \in C_c^\infty((-1/2, 1/2))\) equal to \(1\) in a neighborhood of \(0\).
For \(Q, u, q>0\) and \(x, y \in \R\), define
\begin{align*}
 \eta(Q) &= \frac1Q \sum_{j\ge1} \omega\left(\frac{j}{Q}\right),\qquad \eta(0) = 0, \\
 h(u,y) &= \sum_{j \ge 1}
           \frac{\omega(uj) - \omega(|y|/(uj))}{uj}, \\
 g(q,x;Q) &= \int_{\R} \chi(y) \,h\!\left(\frac{q}{Q},y\right)
             e\!\left(-\frac{Qxy}{q}\right)\,\mathrm{d}y.
\end{align*}

\begin{lemma}\label{lem:delta}
  For every \(Q > 0\) and \(n \in \Z\), we have
  \begin{equation}\label{eq:delta}
    \eta(Q)\delta(n)
    =\frac1Q \sum_{1 \le q \le Q} \frac1q
      \,\,\sumstar_{a \bmod q} e\!\left(\frac{na}{q}\right)
      \int_{\R} g(q,x;Q) e\!\left(\frac{nx}{qQ}\right)\,\mathrm{d}x.
  \end{equation}
  The weight has the properties
  \begin{align}
  g(c,x;Q/r) &= g(rc,x;Q),\label{eq:g-scale-invariance} \\
  \partial_q^a \partial_x^b g(q,x;Q)
  &\ll_{a,b,A} q^{-a}(1+|x|)^{-A},\qquad 0 < q \leq Q,\label{eq:g-derivatives} \\
  g(q,x;Q) &= 1 + O_A((q/Q)^A),\qquad |x| \leq 1,\label{eq:g-asymp} \\
  |1-\eta(Q)| &\ll_A \min(1,Q^{-A}).\label{eq:eta-asymp}
  \end{align}
  Moreover, there exists a fixed constant \(c_\omega < 1\) such that \(g(q,x;Q) = 0\) for \(q > c_\omega Q\), while \(\eta(Q) = 0\) for all \(0 < Q \le 1\).
\end{lemma}
\begin{remark}
  The asymptotic \eqref{eq:g-asymp} is not used in this paper, but we include it for completeness.
\end{remark}

\begin{proof}
Write Ramanujan's sum as
\(c_q(n) = \sum_{a\bmod q}^* e(na/q).\)
Since
\[
 \sum_{q\mid v}c_q(n)
 = \sum_{b\bmod v} e\!\left(\frac{nb}{v}\right)
 = v\,\mathbf{1}_{v\mid n},
\]
we have
\begin{equation*}
 \frac1{Q^2} \sum_{q\ge1} c_q(n) h\left(\frac{q}{Q}, \frac{n}{Q^2}\right)
 =\frac1Q \sum_{v \mid |n|}
   \left(\omega\left(\frac{v}{Q}\right) - \omega\left(\frac{|n|}{vQ}\right)\right) = \eta(Q) \delta(n).
\end{equation*}
Multiplying both sides by \(\chi(n/Q^2)\) and using \(\chi(0) = 1\), we obtain
\begin{align}\label{eq:eta-delta-q-ge-1}
  \eta(Q) \delta(n)
  &= \frac1{Q^2} \sum_{q\ge1} c_q(n) \chi\left(\frac{n}{Q^2}\right) h\left(\frac{q}{Q}, \frac{n}{Q^2}\right) \notag\\
  &= \frac1{Q} \sum_{q\ge1} \frac1q \sumstar_{a \bmod q} e\!\left(\frac{na}{q}\right) \int_{\R} g(q,x;Q) e\!\left(\frac{nx}{qQ}\right)\,\mathrm{d}x,
\end{align}
where we have used Fourier inversion for \(y \mapsto \chi(y)h(q/Q,y)\):
\begin{equation*}
  \chi\left(\frac{n}{Q^2}\right) h\left(\frac{q}{Q}, \frac{n}{Q^2}\right)
  = \frac{Q}{q}\int_{\R} g(q,x;Q) e\!\left(\frac{nx}{qQ}\right)\,\mathrm{d}x.
\end{equation*}

Choose \(1/2 < \alpha < \beta < 1\) with
\(\operatorname{supp} \omega \subset [\alpha, \beta]\), and let
\(c_\omega \coloneqq \max\{\beta, (2\alpha)^{-1}\} < 1\).
If \(u > c_\omega\), then
\(uj > \beta\) and \(|y|/(uj) < \alpha\) for all \(|y| \le 1/2\) and \(j \ge 1\).
Thus \(\chi(y)h(u,y) = 0\) for \(u > c_\omega\), and hence
\(g(q,x;Q) = 0\) for \(q > c_\omega Q\). We may therefore restrict the sum over \(q\) in \eqref{eq:eta-delta-q-ge-1} to \(1 \le q \le Q\), which gives \eqref{eq:delta}.

For \(0 < Q \le 1\), we have \(j/Q \ge 1 > \beta\) for every \(j \ge 1\), whence \(\eta(Q) = 0\) and \(|1 - \eta(Q)| = 1 = \min(1, Q^{-A})\). For \(Q > 1\), the Poisson summation formula gives
\[
 \eta(Q)=\sum_{m\in\Z} \widehat\omega(mQ)
        = 1 + O_A(Q^{-A}).
\]
Here, the second identity follows from integration by parts. This proves \eqref{eq:eta-asymp}.

We now prove \eqref{eq:g-derivatives}. Since \(g(q,x;Q) = 0\) for \(q > c_\omega Q\), we may assume \(0 < u \coloneqq q/Q \le c_\omega < 1\). Changing variables \(y = ut\), we obtain
\begin{equation*}
  g(q,x;Q)
  = \int_{\R} u\chi(ut)h(u,ut)\,e(-xt)\,\mathrm{d}t.
\end{equation*}
On the support of \(\chi(ut)\) we have \(|ut| \le 1/2\), and hence \(u \le (2|t|)^{-1}\). By \cite[Lemma~5]{HeathBrown1996}, we have
\begin{equation*}
  (\partial_1^i\partial_2^j h)(u,ut)
   \ll_{i,j,M} u^{-1-i-j}\bigl(u^M + \min(1, |t|^{-M})\bigr)
  \ll_{i,j,M} u^{-1-i-j}(1+|t|)^{-M}
\end{equation*}
for any integers \(i,j \ge 0\) and every \(M > 0\). Hence, by the chain rule and the Leibniz rule,
\begin{equation*}
  \partial_t^c \partial_u^a \bigl[u\chi(ut)h(u,ut)\bigr]
  \ll_{a,c,M} u^{-a}(1+|t|)^{-M},
\end{equation*}
for all integers \(a, c \ge 0\) and every \(M > 0\).
Integrating by parts repeatedly, we deduce that
\begin{align*}
  \partial_q^a \partial_x^b g(q,x;Q)
  &= Q^{-a}\int_{\R} (-2\pi i t)^b\, \partial_u^a\bigl[u\chi(ut)h(u,ut)\bigr]\,e(-xt)\,\mathrm{d}t \\
  &\ll_{a,b,A} Q^{-a}u^{-a}(1+|x|)^{-A}
  = q^{-a}(1+|x|)^{-A}
\end{align*}
proving \eqref{eq:g-derivatives}.

Next, we prove \eqref{eq:g-asymp}. For \(q > c_\omega Q\), we have \(g(q,x;Q) = 0\), so \eqref{eq:g-asymp} holds trivially. Suppose now that \(0 < u = q/Q \le c_\omega\). From the definitions of \(g\) and \(h\), changing variables \(|y| = ujv\), we obtain
\begin{equation*}
  g(q,x;Q)
  = \frac{\widehat\chi(x/u)}{u}\sum_{j\ge1}\frac{\omega(uj)}{j}
    - \int_0^\infty \omega(v)
      \sum_{j\in\Z\setminus\{0\}}\chi(ujv)e(-jxv)\,\mathrm{d}v.
\end{equation*}
Adding and subtracting the term \(j = 0\), and applying the Poisson summation formula in \(j\), we get
\begin{equation*}
  g(q,x;Q) - 1
  = \frac{\widehat\chi(x/u)}{u}
     \left(\sum_{j\ge1}\frac{\omega(uj)}{j}
           - \int_0^\infty\frac{\omega(v)}{v}\,\mathrm{d}v\right)
  - \frac{1}{u}\sum_{m\ne0}\int_0^\infty
      \frac{\omega(v)}{v}
      \widehat\chi\!\left(\frac{x-m/v}{u}\right)\,\mathrm{d}v.
\end{equation*}
Applying the Poisson summation formula to the function \(v \mapsto \omega(v)/v\) gives
\begin{equation*}
  \sum_{j\ge1}\frac{\omega(uj)}{j}
  - \int_0^\infty\frac{\omega(v)}{v}\,\mathrm{d}v
  \ll_A u^{A+1}
\end{equation*}
for any \(A > 0\). Since \(\widehat\chi(x/u) \ll 1\), the first term on the right-hand side is \(O_A(u^A)\). For the second term, note that for \(|x| \le 1\), \(v \in \operatorname{supp}\omega \subset [\alpha, \beta]\), and \(m \ne 0\), we have
\begin{equation*}
  \left|x - \frac{m}{v}\right| \ge \frac{|m|}{\beta} - 1 \ge (\beta^{-1}-1)|m| > 0.
\end{equation*}
By the rapid decay of \(\widehat{\chi}\), it follows that
\begin{equation*}
  \widehat\chi\!\left(\frac{x-m/v}{u}\right)
  \ll_A \left(\frac{u}{|m|}\right)^{A+1},
\end{equation*}
and hence the second term is also \(O_A(u^A)\) uniformly for \(|x| \le 1\). Thus, we get \(g(q,x;Q) = 1 + O_A(u^A)\) for \(|x| \le 1\). This proves \eqref{eq:g-asymp}.

Finally, \eqref{eq:g-scale-invariance} follows directly from the definition of \(g\). This completes the proof of Lemma~\ref{lem:delta}.
\end{proof}

\section{Reduction and application of the delta method}\label{sec:reduction}

\subsection{Initial reduction}
By the approximate functional equation (Lemma~\ref{lem:the-approximate-functional-equation}), to prove Theorem~\ref{thm:main-theorem}, it suffices to show that
\begin{equation}\label{eq:S-goal}
  S(N) \ll \sqrt N\,k^{9/7+\varepsilon},
\end{equation}
for \(N \le k^{3+\varepsilon}\).
Note that by Cauchy's inequality, \eqref{eq:RankinSelbergGL3} and \eqref{eq:RankinSelbergGL2}, the trivial bound for \(S(N)\) is
\begin{equation}\label{eq:S-trivial}
  S(N)
  \ll \left(\sum_{r^2n\le 2N}| \lambda_\pi(r,n)|^2\right)^{1/2}
       \left(\sum_{r\le\sqrt{2N}} \sum_{n\le 2N/r^2}| \lambda_f(n)|^2\right)^{1/2}
  \ll k^\varepsilon N.
\end{equation}
Thus \eqref{eq:S-goal} holds immediately for \(N\le k^{18/7}\).
For the remainder of the paper, we therefore only consider the range
\begin{equation}\label{eq:N-range}
  k^{18/7} < N \le k^{3+\varepsilon}.
\end{equation}

In order to apply the scale-invariant delta method with parameter \(Q/r\), we first introduce the sum
\begin{equation*}
  S_\eta(N)=\sum_{r\ge1}\sum_{n\ge1}\eta(Q/r)\lambda_\pi(r,n)\lambda_f(n)
                  V\!\left(\frac{r^2n}{N}\right).
\end{equation*}
The next lemma shows that the resulting error is acceptably small.
\begin{lemma}\label{lem:remove-eta}
  For \(N,Q\ge1\), we have
  \begin{equation}\label{eq:eta-removal}
    S(N) = S_\eta(N) + O\left(k^\varepsilon\frac{N}{Q}\right),
  \end{equation}
  where the implied constant depends only on \(\pi\) and \(\varepsilon\).
\end{lemma}
\begin{proof}
By the Hecke relation \eqref{eq:GL3-coefficient-Mobius} and Cauchy's inequality, we have
\begin{align*}
  \sum_{n \sim  Y}|\lambda_\pi(r,n)\lambda_f(n)|
  &\le \sum_{n \sim Y}\sum_{d|(n,r)}|\lambda_\pi(r/d,1)\lambda_\pi(1,n/d)\lambda_f(n)| \\
  &\le \sum_{d\mid r}|\lambda_\pi(r/d,1)|
       \left(\sum_{v\le 2Y/d}|\lambda_\pi(1,v)|^2\right)^{1/2}
       \left(\sum_{v\le 2Y/d}|\lambda_f(dv)|^2\right)^{1/2}\\
  &\ll_\varepsilon k^\varepsilon Y
       \sum_{d\mid r}\frac{|\lambda_\pi(r/d,1)|}{\sqrt d}.
\end{align*}
Hence, together with \eqref{eq:eta-asymp}, we obtain
\begin{align*}
  |S(N)-S_\eta(N)|
  &\ll \sum_{r\ge1} \sum_{n\sim N/r^2} |\lambda_\pi(r,n)\lambda_f(n)|
     |1-\eta(Q/r)|\\
  &\ll k^\varepsilon N \sum_{r\ge1}\frac1{r^2}
     \sum_{d\mid r} \frac{|\lambda_\pi(r/d,1)|}{\sqrt d}
     \min\!\left(1,\frac{r^2}{Q^2}\right)\\
  &\ll k^\varepsilon N\sum_{d\ge1}\frac1{d^{5/2}}
     \sum_{a\ge1} \frac{|\lambda_\pi(a,1)|}{a^2}
     \min\!\left(1, \frac{a^2d^2}{Q^2}\right).
\end{align*}
By partial summation, for every \(T > 0\), we have
\begin{equation*}
  \sum_{a \ge 1}\frac{|\lambda_\pi(a, 1)|}{a^2}
      \min\!\left(1, \frac{a^2}{T^2}\right)
  = \frac1{T^2} \sum_{a \le T}|\lambda_\pi(a, 1)|
    + \sum_{a>T} \frac{|\lambda_\pi(a, 1)|}{a^2}
  \ll \frac{1}{T}.
\end{equation*}
Taking \(T = Q/d\), we conclude that
\begin{equation*}
  |S(N) - S_\eta(N)|
  \ll k^\varepsilon \frac{N}{Q} \sum_{d \ge 1} \frac{1}{d^{3/2}}
  \ll k^\varepsilon \frac{N}{Q},
\end{equation*}
which proves \eqref{eq:eta-removal}.
\end{proof}
We choose \(Q = \sqrt{N}\,k^{-5/14}\). Under \eqref{eq:N-range}, the error term in \eqref{eq:eta-removal} is \(\ll\sqrt{N}\,k^{5/14+\varepsilon} \ll \sqrt{N}\,k^{9/7+\varepsilon}\). Hence, it remains to prove that
\begin{equation}\label{eq:S-eta-goal}
  S_\eta(N) \ll \sqrt{N}\,k^{9/7+\varepsilon}
\end{equation}
for \(N\) satisfying \eqref{eq:N-range} and \(Q = \sqrt{N}\,k^{-5/14}\).

\subsection{Application of the scale-invariant delta method}
Fix a smooth function \(W \in C_c^\infty((1/2, 5/2))\) such that \(W(x) = 1\) for \(x \in [1, 2]\). Applying Lemma~\ref{lem:delta} with parameter \(Q/r\) together with the scale-invariance property \eqref{eq:g-scale-invariance}, we obtain
\begin{align}\label{eq:S-eta-delta-application}
  S_\eta(N)
    &= \sum_{r \ge 1}
    \sum_{m \ge 1} \lambda_\pi(r,m) V\!\left(\frac{r^2m}{N}\right)
    \sum_{n \ge 1} \lambda_f(n) W\!\left(\frac{r^2n}{N}\right)
      \eta(Q/r)\delta(n-m), \notag \\
    &= \frac{1}{Q} \sum_{r \ge 1} \sum_{1 \le c \le Q/r} \frac{r}{c}
       \,\,\sumstar_{a \bmod c}
       \int_{\mathbb{R}} g(cr, x; Q)
       \sum_{m \ge 1} \lambda_\pi(r,m) e\!\left(-\frac{ma}{c}\right) e\!\left(-\frac{mrx}{cQ}\right) V\!\left(\frac{r^2m}{N}\right) \notag \\
    & \qquad\qquad\qquad\qquad\qquad\qquad\quad\qquad
    \times
    \sum_{n \ge 1} \lambda_f(n) e\!\left(\frac{na}{c}\right) e\!\left(\frac{nrx}{cQ}\right) W\!\left(\frac{r^2n}{N}\right) \mathrm{d}x.
\end{align}

\section{Voronoi summation formulas} \label{sec:Voronoi}
We now apply the \(\mathrm{GL}(3)\) and \(\mathrm{GL}(2)\) Voronoi summation formulas to the \(m\)-sum and \(n\)-sum in \eqref{eq:S-eta-delta-application}, respectively.

By the \(\mathrm{GL}(3)\) Voronoi summation formula (Lemma~\ref{lem:gl3-voronoi}) with \(d \equiv -\bar{a} \pmod{c}\), we have
\begin{align*}
  &\sum_{m\ge1} \lambda_\pi(r,m)
    e\!\left(-\frac{ma}{c}\right) e\!\left(-\frac{mrx}{cQ}\right)
    V\!\left(\frac{r^2m}{N}\right) \\
  &\qquad= \frac{c\pi^{3/2}}{2}
    \sum_{\pm_1} \sum_{n_1\mid cr} \sum_{n_2\ge1}
    \frac{\lambda_\pi(n_2,n_1)}{n_1n_2}
    S\!\left(-r\bar a,\pm_1 n_2;\frac{cr}{n_1}\right)
    \Psi^{\pm_1}\!\left(\frac{n_1^2n_2}{(cr)^3}\right),
\end{align*}
where
\begin{equation*}
  \Psi^{\pm_1}(z)
  = \frac{z}{2 \pi i}
    \int_{(1)}
    (\pi^3z)^{-s} \gamma^{\pm_1}(s)
    \left(\int_0^\infty V\!\left(\frac{y}{N}\right)
    e\!\left(-\frac{yx}{crQ}\right)y^{-s}\,\mathrm{d}y\right)\mathrm{d}s.
\end{equation*}

Similarly, applying the \(\mathrm{GL}(2)\) Voronoi summation formula (Lemma~\ref{lem:gl2-voronoi})
to the \(n\)-sum in \eqref{eq:S-eta-delta-application}, we get
\begin{align*}
  &\sum_{n\ge1} \lambda_f(n)
    e\!\left(\frac{na}{c}\right) e\!\left(\frac{nrx}{cQ}\right)
    W\!\left(\frac{r^2n}{N}\right) \\
  &\qquad=
    c\sum_{\pm_2} \sum_{m\ge1} \frac{\lambda_f(m)}{m}
    e\!\left(\mp_2\frac{\bar a m}{c}\right)
    G^{\pm_2}\!\left(\frac{m}{(cr)^2}\right),
\end{align*}
where
\begin{equation*}
  G^{\pm_2}(z)
  = \epsilon_f^{(1\mp_2 1)/2}\,z
    \int_0^\infty
    W\!\left(\frac{y}{N}\right)
    e\!\left(\frac{yx}{crQ}\right)
    J_f^{\pm_2}\!\left(4\pi\sqrt{zy}\right)\,\mathrm{d}y.
\end{equation*}
Crucially, writing \(q \coloneqq cr\), we observe that the integral transforms \(\Psi^{\pm_1}(z)\) and \(G^{\pm_2}(z)\), as well as the delta-method weight \(g(cr, x; Q)\), depend on \(c\) and \(r\) solely through their product \(q = cr\). By grouping terms by \(q = cr\), we may explicitly evaluate the resulting character sum modulo \(q\).

\begin{proposition}\label{prop:S-eta-completion}
  With the notation above, we have
  \begin{equation}\label{eq:S-eta-completion}
  \begin{aligned}
    S_\eta(N)
    &= \frac{\pi^{3/2}}{2Q} \sum_{1\le q\le Q} q
      \sum_{\pm_1,\pm_2} \sum_{n_1 \mid q} \sum_{n_2\ge1}\sum_{m\ge1}
      \frac{\lambda_\pi(n_2,n_1) \lambda_f(m)}{n_1n_2m}
      \mathcal C_{n_1}^{\pm_1,\pm_2}(n_2,m;q) \\
    &\qquad\times
      \int_{\mathbb R} g(q,x;Q)
      \Psi^{\pm_1}\!\left(\frac{n_1^2n_2}{q^3}\right)
      G^{\pm_2}\!\left(\frac{m}{q^2}\right)\,\mathrm{d}x,
  \end{aligned}
  \end{equation}
  where
  \begin{equation*}
    \mathcal C_{n_1}^{\pm_1,\pm_2}(n_2,m;q)=
    \begin{cases}
      q\,e\!\left(\dfrac{(\pm_1)(\mp_2)n_2\,\overline{m/n_1}}{q/n_1}\right),
        & \text{if } n_1 = (m, q),\\[5pt]
      0, & \text{otherwise}.
    \end{cases}
  \end{equation*}
  Here, \(\overline{m/n_1}\) denotes the multiplicative inverse of \(m/n_1\) modulo \(q/n_1\).
\end{proposition}

\begin{proof}
Substituting the two Voronoi summation formulas into \eqref{eq:S-eta-delta-application}, we obtain
\begin{align*}
  S_\eta(N)
  &= \frac{1}{Q}\sum_{r\ge1}\sum_{1\le c\le Q/r}\frac{r}{c}
    \sumstar_{a\bmod c}\int_{\mathbb R}g(cr,x;Q)\\
  &\quad \times
    \left(\frac{c\pi^{3/2}}{2}
    \sum_{\pm_1} \sum_{n_1\mid cr} \sum_{n_2\ge1}
    \frac{\lambda_\pi(n_2,n_1)}{n_1n_2}
    S\!\left(-r\bar a,\pm_1 n_2;\frac{cr}{n_1}\right)
    \Psi^{\pm_1}\!\left(\frac{n_1^2n_2}{(cr)^3}\right)\right)\\
  &\quad\times
    \left(c\sum_{\pm_2} \sum_{m\ge1} \frac{\lambda_f(m)}{m}
    e\!\left(\mp_2\frac{\bar a m}{c}\right)
    G^{\pm_2}\!\left(\frac{m}{(cr)^2}\right)\right)\,\mathrm{d}x.
\end{align*}
Writing \(q = cr\), so that \(1 \le q \le Q\), \(r \mid q\), and \(c = q/r\), we obtain
\begin{align*}
  S_\eta(N)
  &= \frac{\pi^{3/2}}{2Q} \sum_{1\le q \le Q} q
    \sum_{\pm_1, \pm_2} \sum_{n_1 \mid q} \sum_{n_2 \ge 1} \sum_{m \ge 1}
    \frac{\lambda_\pi(n_2,n_1) \lambda_f(m)}{n_1 n_2m} \\
  &\quad\times
    \left(\sum_{r \mid q} \,\sumstar_{a \bmod q/r}
    S\!\left(-r\bar a,\pm_1 n_2; \frac{q}{n_1}\right)
    e\!\left(\mp_2\frac{r \bar a m}{q}\right)\right) \\
  &\quad\times
    \int_{\mathbb R} g(q, x; Q)
    \Psi^{\pm_1}\!\left(\frac{n_1^2 n_2}{q^3}\right)
    G^{\pm_2}\!\left(\frac{m}{q^2}\right)\,\mathrm{d}x.
\end{align*}

For each \(r \mid q\), as \(a\) runs over the reduced residue classes modulo \(q/r\), \(b \equiv r\bar{a} \pmod{q}\) runs once through all residue classes modulo \(q\) satisfying \((b, q) = r\). Hence, we have
\begin{align*}
  \sum_{r\mid q} \,\sumstar_{a\bmod q/r}
    S\!\left(-r\bar a,\pm_1 n_2; \frac{q}{n_1}\right)
    e\!\left(\mp_2\frac{r \bar a m}{q}\right)
  &= \sum_{b\bmod q} S\!\left(-b, \pm_1 n_2;\frac{q}{n_1}\right) 
    e\!\left(\mp_2 \frac{bm}{q}\right) \\
  &= \sumstar_{v \bmod q/n_1} e\!\left(\frac{\pm_1 n_2 \bar v}{q/n_1}\right)
    \sum_{b \bmod q} e\!\left(-\frac{b(n_1 v \pm_2 m)}{q}\right)\\
  &= q\sumstar_{\substack{v \bmod q/n_1 \\ n_1 v \pm_2 m \equiv 0 \bmod q}}
    e\!\left(\frac{\pm_1 n_2 \bar v}{q/n_1}\right).
\end{align*}
Since \(n_1 \mid q\), the congruence \(n_1 v \pm_2 m \equiv 0 \pmod{q}\) forces \(n_1 \mid m\), in which case it is equivalent to \(v \equiv \mp_2 m/n_1 \pmod{q/n_1}\). Together with the coprimality condition \((v, q/n_1) = 1\), this congruence has a solution if and only if \((m/n_1, q/n_1) = 1\), that is, \(n_1 = (m, q)\). When \(n_1 = (m, q)\), the unique solution satisfies \(\bar{v} \equiv \mp_2\,\overline{m/n_1} \pmod{q/n_1}\), so the character sum equals
\begin{equation*}
  q\,e\!\left(\frac{\pm_1 n_2\bar v}{q/n_1}\right)
  =q\,e\!\left(\frac{(\pm_1)(\mp_2)n_2\,\overline{m/n_1}}{q/n_1}\right).
\end{equation*}

This completes the proof of Proposition~\ref{prop:S-eta-completion}.
\end{proof}

\section{The integral transforms}\label{sec:transforms}
In this section, we evaluate the \(x\)-integral in \eqref{eq:S-eta-completion}. 
Fix a smooth partition of unity
\begin{equation*}
  \sum_{\nu \in \mathbb{Z}} w\!\left(\frac{\alpha}{2^{\nu/2}}\right) = 1 \qquad (\alpha > 0),
\end{equation*}
where \(w\) is a smooth function compactly supported in \((1,2)\).
Inserting this partition of unity in both \(q\) (with \(P = 2^{\mu/2}\)) and \(|x|\) via the change of variables \(x = u X \xi\) (\(u = \pm 1\), \(X = 2^{\nu/2}\)) into \eqref{eq:S-eta-completion}, we may truncate the \(X\)-sum to \(k^{-H} \le X \le k^\varepsilon\) at negligible cost by the rapid decay \eqref{eq:g-derivatives} of \(g(q, x; Q)\).
Since there are \(O_A((\log k)^2)\) remaining dyadic pairs \((P, X)\), for every \(A > 0\) there exists \(H = H(A) > 0\) such that
\begin{equation}\label{eq:S-eta-dyadic-estimate}
  S_\eta(N) \ll_A k^\varepsilon
  \sup_{k^{-H} \le X \le k^\varepsilon}
  \sup_{1/2 < P \le Q}
  |\mathcal S_\eta(N; P, X)| + k^{-A},
\end{equation}
where
\begin{equation}\label{eq:S-eta-dyadic-block}
\begin{aligned}
  \mathcal S_\eta(N;P,X)
  ={}&\frac{\pi^{3/2}X}{2Q}
    \sum_{u = \pm1} \sum_{\pm_1, \pm_2}
    \sum_{q \ge 1} q\,w\!\left(\frac{q}{P}\right)
    \sum_{n_1 \mid q} \sum_{n_2\ge1}\sum_{m\ge1}
    \frac{\lambda_\pi(n_2,n_1) \lambda_f(m)}{n_1 n_2 m}
    \mathcal C_{n_1}^{\pm_1, \pm_2}(n_2, m; q)\\
  &{}\times\int_0^\infty w(\xi) g(q, uX\xi; Q)
    \Psi^{\pm_1}\!\left(\frac{n_1^2 n_2}{q^3}\right)
    G^{\pm_2}\!\left(\frac m{q^2}\right)\,\mathrm d\xi,
\end{aligned}
\end{equation}
with
\begin{equation}\label{eq:S-eta-Psi}
  \Psi^{\pm_1}\left(\frac{n_1^2 n_2}{q^3}\right)
  = \frac{n_1^2 n_2}{2 \pi i q^3}
    \int_{(1)}
    \left(\frac{\pi^3 n_1^2 n_2}{q^3}\right)^{-s} \gamma^{\pm_1}(s)
    \left(\int_0^\infty V\!\left(\frac{y}{N}\right)
    e\!\left(-\frac{u X \xi y}{q Q}\right)y^{-s}\,\mathrm{d}y\right)\mathrm{d}s,
\end{equation}
and
\begin{align}\label{eq:S-eta-G}
  G^{\pm_2}\!\left(\frac m{q^2}\right)
  &= \epsilon_f^{(1\mp_2 1)/2} \frac{Nm}{q^2}
    \int_0^\infty W(y) \,e\!\left(\frac{uNX\xi y}{qQ}\right)
       J_f^{\pm_2}\!\left(\frac{4\pi\sqrt{Nmy}}q\right)\,\mathrm dy \notag\\
  &= \frac{\epsilon_f^{(1 \mp_2 1)/2}}{4\pi^2 i}\int_{(1)}
    \left(\frac{\pi^2 Nm}{q^2}\right)^{-s}
    \gamma_f^{\mp_2}(s)\left(\int_0^\infty W(y)\,e\!\left(\frac{u N X \xi y}{qQ}\right) y^{-s-1}\,\mathrm{d}y\right)\,\mathrm ds.
\end{align}
Here \(\gamma_f^{\mp_2}(s)\) denotes the combination of Gamma quotients appearing in \eqref{eq:GL2-Voronoi-Kernel}.

\medskip
In this section, we focus on the main parameter range
\begin{equation}\label{eq:main-range}
  Qk^{-1/14} < P \le Q,\qquad k^{-1/7} < X \le k^\varepsilon.
\end{equation}
The complementary ranges will be treated in Section~\ref{sec:complementary-ranges}.

\subsection{The \(\mathrm{GL}(2)\) Voronoi transform}
We first evaluate the \(\mathrm{GL}(2)\) Voronoi transform of a function with a cubic-root oscillatory phase.
\begin{lemma}\label{lem:GL2-Kernel-Asymp}
Fix \(0 < \varepsilon < 1/2\) and \(C > 2\). Let \(N, B, z > 0\) satisfy
\(k^{\varepsilon} \ll B \ll k^C\) and \(k^{-C} \ll Nz \ll k^C\).
Let \(W \in C^\infty_c((0,\infty))\) be fixed, and set
\begin{equation*}
  g_u(y) = W\!\left(\frac{y}{N}\right)e\!\left(3uB \left(\frac{y}{N}\right)^{1/3}\right),\qquad u=\pm1.
\end{equation*}
Denote by \(G^{\pm}[F]\) the integral transform defined in \eqref{eq:GL2-Voronoi-Kernel} with input function \(F\). Then for every \(A > 0\), the following statements hold.

\smallskip
(i) There exists a \(1\)-inert smooth weight \(W_1(v; B)\) in \((v, B)\), supported on \(v \asymp 1\), such that
\begin{equation}\label{eq:G-Tu-asymp}
  G^\pm[g_u](z)
  = \frac{\sqrt{Nz}}{\sqrt B}
    \int_{u\tau>0} \left(\frac{B^3}{Nz}\right)^{i\tau}
    W_1\!\left(\frac{u\tau}{B};B\right)
    w^{\pm}(\tau)\,\mathrm d\tau + O(k^{-A}),
\end{equation}
where \(w^{\pm}\) is some function such that \(w^{\pm}(\tau) \ll 1\).

\smallskip
(ii) If \(k^\varepsilon \ll B \ll k^{1-\varepsilon}\), then
\begin{equation*}
  G^+[g_u](z) \ll k^{-A}.
\end{equation*}
Moreover, \(G^-[g_u](z)\) is negligible unless \(Nz\asymp k^2\), in which case there exists a \(1\)-inert smooth weight \(W_2(v;B)\) in \((v, B)\), supported on \(v\asymp1\), such that
\begin{equation}\label{eq:GL2-Kernel-neg-asymp}
  G^-[g_u](z)
  = \sqrt{Nz}\,
    W_2\!\left(\frac{Nz}{k^2};B\right)
    e\!\left(\frac{u}{2\pi}
          \left(Z+k\log\frac{k+Z}{k-Z}\right)\right) + O(k^{-A}),
\end{equation}
where \(Z\) is the unique solution in \((0, k)\) of the equation
\begin{equation*}
  N z Z^3 = 2 \pi B^3(k^2-Z^2).
\end{equation*}
\end{lemma}

\begin{proof}
(i) Taking \(\sigma = -1/2\) and writing \(s = -1/2 + i\tau\) in the first expression of \eqref{eq:GL2-Voronoi-Kernel}, we obtain
\begin{equation*}
  G^\pm[g_u](z)=\frac{\epsilon_f^{(1\mp1)/2}}{4\pi^2}
  \int_{\mathbb R}(\pi^2z)^{1/2-i\tau}
  \bigl(R_{1/4}(\tau)\mp R_{3/4}(\tau)\bigr)
  \widetilde g_u(1/2-i\tau)\,\mathrm d\tau,
\end{equation*}
where
\begin{equation*}
 R_b(\tau) =
 \frac{\Gamma\!\left(b+\frac{i(\tau + k)}2\right)
       \Gamma\!\left(b+\frac{i(\tau - k)}2\right)}
      {\Gamma\!\left(b-\frac{i(\tau + k)}2\right)
       \Gamma\!\left(b-\frac{i(\tau - k)}2\right)},
 \qquad b = \frac14, \frac34,
\end{equation*}
and, after the substitution \(y = N\xi^3\),
\begin{equation*}
  \widetilde g_u(1/2 - i\tau)
  = 3 N^{1/2-i\tau} \int_0^\infty W(\xi^3) \xi^{1/2}
  e\!\left(3uB\xi - \frac{3\tau}{2\pi}\log\xi\right)\,\mathrm d\xi.
\end{equation*}
Write temporarily
\begin{equation*}
  h(\xi) = 3uB\xi-\frac{3\tau}{2\pi}\log\xi.
\end{equation*}
Then
\begin{equation*}
  h'(\xi) = 3uB-\frac{3\tau}{2\pi\xi},\qquad
  h''(\xi) = \frac{3\tau}{2\pi\xi^2}.
\end{equation*}
By Lemma~\ref{lem:non-stationary-phase}, \(\widetilde g_u(1/2 - i\tau)\) is negligible
unless \(u\tau\asymp B\), in which case the unique stationary point, the solution of \(h'(\xi_0)=0\), is
\begin{equation*}
  \xi_0 = \frac{u\tau}{2\pi B}.
\end{equation*}
Note that
\begin{equation*}
  h(\xi_0) = -\frac{3\tau}{2\pi} \log\frac{u\tau}{2\pi eB}.
\end{equation*}
Applying Lemma~\ref{lem:stationary-phase}
with \(t_1 = \xi\), \(t_2 = u\tau\), \(t_3 = B\), \(X = 1\), \((X_1, X_2, X_3) = (1, B, B)\), and \(Y = R = B\), we have
\begin{equation*}
  \widetilde g_u(1/2-i\tau)
  =\frac{N^{1/2-i\tau}}{\sqrt B}
  W_1\!\left(\frac{u\tau}{B};B\right)
  e\!\left(-\frac{3\tau}{2\pi}\log\frac{u\tau}{2\pi eB}\right)
  +E(\tau),
\end{equation*}
where \(W_1(v; B)\) is \(1\)-inert in \((v, B)\) and supported on \(v \asymp 1\), and the error term satisfies \(E(\tau) \ll N^{1/2} B^{-A} (1 + |\tau|)^{-2}\), for any \(A > 0\).
Substituting into the integral for \(G^\pm[g_u]\) yields \eqref{eq:G-Tu-asymp} with
\begin{equation}\label{eq:w-pm}
  w^{\pm}(\tau)
  = \frac{\epsilon_f^{(1\mp1)/2}}{4\pi}\,\pi^{-2i\tau}
    e\!\left(-\frac{3\tau}{2\pi}\log\frac{u\tau}{2\pi e}\right)
    \bigl(R_{1/4}(\tau)\mp R_{3/4}(\tau)\bigr).
\end{equation}
Indeed, \(|R_b(\tau)|=1\), then \(w^{\pm}(\tau) \ll 1\).

(ii)
By Euler's reflection formula for the Gamma function, we have
\begin{equation*}
 \frac{R_{3/4}(\tau)}{R_{1/4}(\tau)}
 =\frac{\cosh(\pi k)+i\sinh(\pi\tau)}
        {\cosh(\pi k)-i\sinh(\pi\tau)},
\end{equation*}
whence
\begin{equation*}
  R_{1/4} - R_{3/4} \ll e^{-\pi(k-|\tau|)},\qquad
  R_{1/4} + R_{3/4}
  = 2R_{1/4} + O\!\left(e^{-\pi(k-|\tau|)}\right).
\end{equation*}
Since \(|\tau| \asymp B \ll k^{1-\varepsilon}\), we have \(k - |\tau| \ge k/2\) (for \(k\) sufficiently large). Thus, by \eqref{eq:G-Tu-asymp} and \eqref{eq:w-pm}, we have
\begin{equation*}
  G^+[g_u](z) \ll \frac{\sqrt{Nz}}{\sqrt B} \cdot B e^{-\pi k/2} + k^{-A} \ll k^{-A}.
\end{equation*}

For \(G^-\), applying \eqref{eq:gamma-ratio} to both Gamma quotients in \(R_{1/4}(\tau)\), we get
\begin{equation*}
 R_{1/4}(\tau)
 = \mathcal A_{k,J}(\tau) e\!\left(\frac{\Theta_k(\tau)}{2\pi}\right)
   + O_J(k^{-J}),
\end{equation*}
where
\begin{equation*}
 \Theta_k(\tau)
 = (\tau+k) \log\frac{k+\tau}{2e}
   + (\tau-k) \log\frac{k-\tau}{2e},
\end{equation*}
and
\begin{equation*}
  \mathcal A_{k,J}(\tau)
  = c_{J}\!\left(\frac{\tau+k}{2}\right)
    c_{J}\!\left(\frac{\tau-k}{2}\right),
 \qquad
 k^j \mathcal A_{k,J}^{(j)}(\tau) \ll_{j,J} 1.
\end{equation*}
Substituting this expansion into \eqref{eq:G-Tu-asymp} and \eqref{eq:w-pm}, choosing \(J\) sufficiently large so that the Stirling remainder \(\ll_J \sqrt{Nz}\,B^{1/2} k^{-J}\) is \(O(k^{-A})\), and changing variables \(\tau = ur\), we obtain
\begin{equation*}
 G^-[g_u](z) = \frac{\sqrt{Nz}}{\sqrt B}
 \int_0^k a\left(\frac{r}{B}\right) e(\Phi_u(r))\,\mathrm dr
 + O(k^{-A}),
\end{equation*}
where
\begin{equation*}
 a\left(\frac{r}{B}\right) = \frac{\epsilon_f}{2\pi}
 W_1\left(\frac{r}{B}; B\right)\mathcal A_{k,J}(ur),
\end{equation*}
and
\begin{equation*}
 \Phi_u(r) = \frac{1}{2\pi}
 \left\{\Theta_k(ur) + ur\log\frac{B^3}{\pi^2Nz}
       - 3ur\log\frac{r}{2\pi e}\right\}.
\end{equation*}
Since \(\Theta_k\) is odd, we have
\begin{equation*}
 \Theta_k(ur)
 =u\left\{r\log\frac{k^2-r^2}{4e^2}
          +k\log\frac{k+r}{k-r}\right\},
\end{equation*}
and therefore
\begin{align*}
 2\pi\Phi_u(r)
 &=\Theta_k(ur)+ur\log\frac{B^3}{Nz}
   -2ur\log\pi-3ur\log\frac{r}{2\pi e}\\
 &=u\left\{r\log\frac{2\pi B^3(k^2-r^2)}{Nz\,r^3}
       +r+k\log\frac{k+r}{k-r}\right\}.
\end{align*}
Differentiating with respect to \(r\), we get
\begin{equation*}
 \Phi_u'(r) = \frac{u}{2\pi}
 \log\frac{2\pi B^3(k^2-r^2)}{Nz\,r^3}, \qquad
 \Phi_u''(r) = -\frac{u}{2\pi}
 \left(\frac3r+\frac{2r}{k^2-r^2}\right),
\end{equation*}
so \(|\Phi_u''(r)| \asymp B^{-1}\) and \(\Phi_u^{(j)}(r) \ll_j B^{1-j}\) (\(j \ge 2\)) on the support \(r \asymp B\).
By Lemma~\ref{lem:non-stationary-phase} with \(X = 1\), \(V = Q = B\), \(Y = B\), \(R = 1\), the integral is negligible unless \(Nz \asymp k^2\). In that range, the unique stationary point \(Z \in (0, k)\), the solution of \(\Phi_u'(Z) = 0\) satisfies
\begin{equation*}
  NzZ^3 = 2\pi B^3(k^2-Z^2),\qquad Z\asymp B,
\end{equation*}
and
\begin{equation*}
  \Phi_u(Z) = \frac{u}{2\pi}
  \left(Z + k \log\frac{k+Z}{k-Z}\right).
\end{equation*}
Applying Lemma~\ref{lem:stationary-phase} with \(t_1 = r\), \(t_2 = Nz\), \(t_3 = B\), \(X = 1\), \((X_1, X_2, X_3) = (B, k^2, B)\), and \(Y = R = B\), we obtain
\begin{equation*}
  \int_0^k a\!\left(\frac{r}{B}\right) e(\Phi_u(r))\,\mathrm{d}r
  = \sqrt{B}\, W_2\!\left(\frac{Nz}{k^2}; B\right) e(\Phi_u(Z)) + O_{A}(B^{1 - A}),
\end{equation*}
where \(W_2(v; B)\) is \(1\)-inert in \((v, B)\) and supported on \(v \asymp 1\). Substituting this integral into the formula for \(G^{-}[g_u](z)\) establishes \eqref{eq:GL2-Kernel-neg-asymp}.
\end{proof}

\subsection{The \(\mathrm{GL}(3)\) Voronoi transform}
Next, we analyze the \(\mathrm{GL}(3)\) Voronoi transform of a function with a linear oscillatory phase.
\begin{lemma}\label{lem:GL3-Kernel}
Fix \(0 < \varepsilon < 1/2\) and \(C > 2\). Let \(N \ge 1\) and
\(Y, z > 0\) satisfy \(k^\varepsilon \ll Y \ll k^C\) and
\(k^{-C} \ll Nz \ll k^C\). Let \(V\) be a fixed smooth function compactly
supported in \([1,2]\), and set
\begin{equation*}
  \psi_u(y) = V\left(\frac{y}{N}\right) e\left(-\frac{uYy}{N}\right),\qquad u = \pm1.
\end{equation*}
Denote by \(\Psi^{\pm}[\psi]\) the integral transform defined in \eqref{eq:GL3-Voronoi-Kernel} with input function \(\psi\). Then for every \(A > 0\), the following statements hold.

\smallskip
(i) We have \(\Psi^{-u}[\psi_u](z) \ll k^{-A}\).

\smallskip
(ii) The transform \(\Psi^u[\psi_u](z)\) is negligible unless \(Nz \asymp Y^3\), in which case there exists a smooth weight \(U_u(v; Y)\) supported on
\(v\asymp1\) such that
\begin{equation*}
 \Psi^u[\psi_u](z) = Y^{3/2} U_u\!\left(\frac{Nz}{Y^3}; Y\right)
 e\!\left(2u\sqrt{\frac{Nz}{Y}}\right) + O(k^{-A}),
\end{equation*}
where the weight satisfies
\begin{equation*}
 \partial_Y^a\partial_v^bU_u(v;Y) \ll_{a,b} Y^{-a}.
\end{equation*}
\end{lemma}

\begin{proof}
First suppose \(k^{-C} \ll Nz \ll k^{\varepsilon}\), and set \(x \coloneqq Nz\).
Taking \(\sigma = 1/2\) and writing \(s = 1/2 + i\tau\) in \eqref{eq:GL3-Voronoi-Kernel}, we get
\begin{equation*}
  \Psi^\sigma[\psi_u](z)
  = \frac{\sqrt x}{2\pi^{5/2}}
    \int_{\mathbb R} (\pi^3x)^{-i\tau}
    \gamma^\sigma(1/2+i\tau) I_u(\tau)\,\mathrm d\tau,
    \qquad \sigma=\pm1,
\end{equation*}
where
\begin{equation*}
 I_u(\tau) = \int_0^\infty V(\xi) \xi^{-1/2}
 e\!\left(-uY\xi - \frac{\tau}{2\pi} \log\xi\right)\,\mathrm d\xi.
\end{equation*}
Write temporarily
\begin{equation*}
  h(\xi) = -uY\xi - \frac{\tau}{2\pi}\log\xi,
\end{equation*}
so that
\begin{equation*}
  h'(\xi) = -uY-\frac{\tau}{2\pi\xi},\qquad
  h''(\xi) = \frac{\tau}{2\pi\xi^2}.
\end{equation*}
By Lemma~\ref{lem:non-stationary-phase}, we have \(I_u(\tau) \ll (Y + |\tau|)^{-A}\)
unless \(-u\tau\asymp Y\), in which case the unique stationary point,
the solution of \(h'(\xi_0) = 0\), is \(\xi_0 = - u\tau / 2\pi Y\), with
\begin{equation*}
  h(\xi_0) = \frac{\tau}{2\pi}
  - \frac{\tau}{2\pi} \log\frac{-u\tau}{2\pi Y}.
\end{equation*}
Applying Lemma~\ref{lem:stationary-phase} with \(t_1 = \xi\), \(t_2 = -u\tau\), \(X = 1\), \((X_1, X_2) = (1, Y)\), we obtain
\begin{equation*}
  I_u(\tau) = Y^{-1/2}\, A_u\!\left(\frac{-u\tau}{Y}; Y\right)
  e\!\left(\frac{\tau}{2\pi}
  - \frac{\tau}{2\pi}\log\frac{-u\tau}{2\pi Y}\right) + O\bigl(Y^{-A}(1 + |\tau|)^{-2}\bigr),
\end{equation*}
where \(A_u(v; Y)\) is \(1\)-inert and supported on \(v \asymp 1\).

Note that \(\gamma^\sigma(1/2 + i\tau) \ll 1\) for all \(\tau \in \mathbb R\),
and by Stirling's formula (Section \ref{subsec:Stirling}), we have for \(|\tau| \gg 1\),
\begin{equation*}
  \gamma^\sigma(1/2 + i\tau)
  = \exp\!\left(3i\tau\log\frac{|\tau|}{2e}\right)
  \left(b_{\sigma,A}(\tau) + O_{A}(|\tau|^{-A})\right),
  \qquad
  |\tau|^j b_{\sigma,A}^{(j)}(\tau) \ll_{j} 1.
\end{equation*}
Substituting these expansions into the integral for \(\Psi^{\sigma}[\psi_u](z)\) and changing variables \(\tau=-ur\),
we get
\begin{equation*}
 \Psi^\sigma[\psi_u](z)
 =\frac{\sqrt x}{2\pi^{5/2}\sqrt Y}
 \int_0^\infty a_{\sigma,u}\left(\frac{r}{Y}; Y\right) e(\varphi_u(r))\,\mathrm dr
 +\mathcal E_A,
\end{equation*}
where
\begin{equation*}
 a_{\sigma,u}\left(\frac{r}{Y}; Y\right)
 = A_u\left(\frac{r}{Y}; Y\right) b_{\sigma,A}(-ur),
\end{equation*}
and
\begin{equation*}
  2\pi\varphi_u(r)
  = ur\log(\pi^3x) - 3ur\log\frac r{2e}
    + ur\log\frac r{2\pi eY}
  = - ur\log\frac{Yr^2}{4\pi^2e^2x}.
\end{equation*}
Here \(a_{\sigma, u}(v; Y)\) is supported on \(v\asymp1\),
with bounded derivatives in \(v\), and the remainders contribute in total
\begin{equation*}
 \mathcal E_A
 \ll \sqrt x\,Y^{-A} + \frac{\sqrt x}{\sqrt Y}\,Y\,Y^{-A}
 \ll \sqrt x\,Y^{1/2-A}.
\end{equation*}
Moreover,
\begin{equation*}
  \varphi_u'(r) = -\frac{u}{2\pi}\log\frac{Yr^2}{4\pi^2x},
  \qquad
  \varphi_u''(r) = -\frac{u}{\pi r}.
\end{equation*}
Since \(r \asymp Y\), \(Y \gg k^\varepsilon\), and
\(x \ll k^{\varepsilon}\), we have
\begin{equation*}
  \frac{Yr^2}{4\pi^2x} \gg k^{2\varepsilon}, \qquad
  |\varphi_u'(r)| \gg \log k,\qquad
  \varphi_u^{(j)}(r) \ll_j Y^{1-j} \quad(j\ge2).
\end{equation*}
By Lemma~\ref{lem:non-stationary-phase} with \(X = 1\), \(V = Q = Y\), \(R = 1\), we have
\begin{equation*}
 \int_0^\infty a_{\sigma,u}\left(\frac{r}{Y};Y\right) e(\varphi_u(r))\,\mathrm dr
 \ll Y^{-A}.
\end{equation*}
Hence, this proves both (i) and (ii) in the range \(k^{-C} \ll Nz \ll k^{\varepsilon}\).

Suppose now that \(k^{\varepsilon} \ll Nz \ll k^C\), and set \(B \coloneqq (Nz)^{1/3}\).
By Lemma~\ref{lem:gl3-kernel-expansion}, changing variables \(y = N\xi\), for \(\sigma = \pm1\) and any fixed integer \(J \ge 1\) we have
\begin{equation*}
  \Psi^\sigma[\psi_u](z)
  = B^2\int_0^\infty a(\xi;B) e(h_\sigma(\xi))\,\mathrm d\xi + O(B^{3-J}),
\end{equation*}
where
\begin{equation*}
  a(\xi;B)
  = V(\xi) \sum_{\ell=1}^J \gamma_\ell B^{1-\ell} \xi^{-\ell/3},
  \qquad
  h_\sigma(\xi) = -uY\xi + 3\sigma B\xi^{1/3}.
\end{equation*}
The weight \(a(\xi;B)\) is supported on \(\xi \in [1,2]\) and satisfies
\(\partial_\xi^j a(\xi;B) \ll_{j,J} 1\).
Furthermore,
\begin{equation*}
  h_\sigma'(\xi) = -uY + \sigma B\xi^{-2/3},\qquad
  h_\sigma''(\xi) = -\frac{2\sigma}{3} B \xi^{-5/3}.
\end{equation*}

\smallskip
(i) Take \(\sigma=-u\). Then
\begin{equation*}
 h_{-u}'(\xi)=-u\bigl(Y+B\xi^{-2/3}\bigr),\qquad
 |h_{-u}'(\xi)|\asymp B+Y,\qquad
 h_{-u}^{(j)}(\xi)\ll_j B\quad(j\ge2).
\end{equation*}
By Lemma~\ref{lem:non-stationary-phase} with \(X = V = Q = 1\),
\begin{equation*}
  \int_0^\infty a(\xi;B) e(h_{-u}(\xi))\,\mathrm d\xi
  \ll_{A} (B+Y)^{-A}
\end{equation*}
for any \(A>0\). Note that \(B \gg k^{\varepsilon/3}\) and \(Y \gg k^\varepsilon\), we obtain \(\Psi^{-u}[\psi_u](z) \ll k^{-A}\), proving (i).

\smallskip
(ii) Take \(\sigma = u\). By Lemma~\ref{lem:non-stationary-phase}, \(\Psi^{u}[\psi_u](z)\) is negligible unless
\(B \asymp Y\), that is, \(Nz \asymp Y^3\). In this case, put
\(\beta \coloneqq B/Y \asymp 1\). The unique stationary point, the solution of
\(h_u'(\xi_0) = 0\), is \(\xi_0 = \beta^{3/2} \asymp 1\) with
\begin{equation*}
  h_u(\xi_0) = 2uB^{3/2} Y^{-1/2},\qquad
  |h_u''(\xi)| \asymp Y.
\end{equation*}
By Lemma~\ref{lem:stationary-phase} with \( t_1=\xi, t_2=\beta, t_3=Y, X=1, (X_1,X_2,X_3)=(1,1,Y), R=Y\), we obtain
\begin{equation*}
  \int_0^\infty a(\xi;B) e(h_u(\xi))\,\mathrm d\xi
  = Y^{-1/2} W_u(\beta;Y) e(h_u(\xi_0)) + O(Y^{-A}),
\end{equation*}
where \(W_u(\beta; Y)\) is supported on \(\beta \asymp 1\) and satisfies
\begin{equation*}
  \partial_Y^a \partial_\beta^b W_u(\beta; Y) \ll_{a, b, J} Y^{-a}.
\end{equation*}
Substituting into the expression for \(\Psi^u[\psi_u]\), we have
\begin{align*}
  \Psi^u[\psi_u](z)
  &= B^2Y^{-1/2} W_u(\beta;Y)
  e\!\left(2uB^{3/2}Y^{-1/2}\right) + O\left(k^{-A}\right) \\
  &= Y^{3/2} U_u\!\left(\frac{Nz}{Y^3}; Y\right)
  e\!\left(2u\sqrt{\frac{Nz}{Y}}\right) + O(k^{-A}),
\end{align*}
where \(U_u(v; Y) \coloneqq v^{2/3} W_u(v^{1/3}; Y)\) is supported on \(v \asymp 1\) and satisfies
\begin{equation*}
 \partial_Y^a \partial_v^b U_u(v;Y) \ll_{a,b} Y^{-a}.
\end{equation*}

This completes the proof of Lemma~\ref{lem:GL3-Kernel}.
\end{proof}

\subsection{Evaluation of the combined integral}
We now apply Lemmas~\ref{lem:GL2-Kernel-Asymp} and~\ref{lem:GL3-Kernel} to evaluate the \(\xi\)-integral in \eqref{eq:S-eta-dyadic-block}, obtaining the following formula for \(\mathcal{S}_\eta(N; P, X)\) in the main range \eqref{eq:main-range}.

\begin{proposition}\label{prop:integral-transforms}
Suppose that \eqref{eq:main-range} holds with \(\varepsilon > 0\) sufficiently small.
Then for every \(A > 0\), there exist smooth 1-inert weights \(W_u(v_1,v_2,v_3)\) (\(u=\pm1\)), supported on \(v_1,v_2,v_3 \asymp 1\) and satisfying
\begin{equation*}
  \partial_{v_1}^{j_1} \partial_{v_2}^{j_2} \partial_{v_3}^{j_3}
  W_u(v_1, v_2, v_3)
  \ll_{j_1, j_2, j_3} 1,
\end{equation*}
such that
\begin{equation}\label{eq:S-eta-main}
\begin{aligned}
  \mathcal S_\eta(N;P,X)
  ={}&\frac{N^{3/2}X^2}{Q^2}
    \sum_{u=\pm1} \sum_{n_1\ge1} \frac1{n_1}
    \sum_{\substack{n_2\ge1\\n_1^2n_2\asymp L}}
    \frac{\lambda_\pi(n_2,n_1)}{n_2}
    \sum_{\substack{q\ge1 \\ n_1\mid q}}\frac1q
    \sum_{m\asymp M} \frac{\lambda_f(m)}{\sqrt m} \\
  &{}\times \mathcal C_{n_1}^{u,-}(n_2,m;q)\,
  W_u\!\left(\frac{n_1^2n_2}{L},\frac{q}{P},\frac{m}{M}\right) e\!\left(\mathcal H_u(n_1^2n_2;m,q)\right)
  + O(k^{-A}),
\end{aligned}
\end{equation}
where the dual lengths are
\begin{equation}\label{eq:S-eta-dual-lengths}
  L = \frac{N^2X^3}{Q^3}, \qquad M = \frac{P^2k^2}{N}.
\end{equation}
In particular, \(n_1 \ll \min(P,\sqrt L)\).
Here the character is
\begin{equation}\label{eq:C}
  \mathcal C_{n_1}^{u,-}(n_2,m;q)=
  \begin{cases}
    q\,e\!\left(\dfrac{u n_2\,\overline{m/n_1}}{q/n_1}\right),
    & \text{if}\quad n_1 \mid m,\quad (m/n_1,q/n_1)=1, \\[3pt]
    0,& \text{otherwise},
 \end{cases}
\end{equation}
and the phase is
\begin{equation}\label{eq:action}
  \mathcal H_u(t;m,q) = \frac{uk}{2\pi}
  \mathfrak f\!\left(\frac{\Lambda(t;m,q)}k\right),\qquad
  \Lambda(t;m,q) = \left(\frac{2\pi k^2t}{mq}\right)^{1/3},
\end{equation}
where \(\mathfrak f(w) \coloneqq z(w) + 2\operatorname{artanh}z(w)\) and
\(z(w)\) is the unique solution in \((0, 1)\) of
\begin{equation*}
  z^3 =  w^3(1-z^2).
\end{equation*}
Moreover, letting \(Z \coloneqq k\,z(\Lambda(t; m, q)/k)\), we have
\begin{equation}\label{eq:fw-derivative}
  \mathfrak{f}(w) = 3w - \frac{w^3}{3} + O(w^5) \quad (w \to 0), \qquad
  \mathfrak{f}'(w) = \frac{3z(w)}{w}, \qquad
  \frac{\partial}{\partial t}\mathcal{H}_u(t; m, q) = \frac{uZ}{2\pi t}.
\end{equation}
\end{proposition}

\begin{proof}
For convenience, we write
\begin{equation*}
  t = n_1^2 n_2,\qquad
  B = \frac{(Nt)^{1/3}}q, \qquad C = \frac{NX}{qQ},\qquad
  D = \frac{NX}{PQ} = k^{5/7}\frac QP X.
\end{equation*}
By \eqref{eq:main-range}, these parameters satisfy
\begin{equation}\label{eq:twist-scale}
 C \asymp D, \qquad k^{4/7} \ll D \ll k^{11/14+\varepsilon}.
\end{equation}
Shifting the Mellin contours in \eqref{eq:S-eta-Psi} and \eqref{eq:S-eta-G} to the right, we have that there exists a fixed constant \(c_0 > 0\) such that for every \(b \ge 1\),
\begin{equation*}
  \Psi^{\pm_1}\left(\frac{t}{q^3}\right) \ll_b k^{c_0(b+1)} t^{-b},\qquad
  G^{\pm_2}\left(\frac{m}{q^2}\right) \ll_b k^{c_0(b+1)} m^{-b}.
\end{equation*}
Together with \eqref{eq:RankinSelbergGL2}, \eqref{eq:RankinSelbergGL3}, and \(|\mathcal{C}_{n_1}^{\pm_1, \pm_2}(n_2, m; q)| \le q\), choosing \(b\) sufficiently large allows us to restrict the dual variables to \(t, m \ll k^H\) for some fixed \(H > 0\), at a total cost of \(O(k^{-A})\) in \(\mathcal{S}_\eta(N; P, X)\).

Note that the integral in \eqref{eq:S-eta-dyadic-block} is of the form
\begin{equation}\label{eq:I}
  \mathcal I(t,m,q)
  \coloneqq w\!\left(\frac{q}{P}\right) \int_0^\infty w(\xi) g(q,uX\xi;Q)
  \Psi^{\pm_1}\!\left(\frac t{q^3}\right)
  G^{\pm_2}\!\left(\frac m{q^2}\right)\,\mathrm d\xi
  = G^{\pm_2}[F]\!\left(\frac m{q^2}\right),
\end{equation}
where
\begin{equation*}
  F(y) = W\left(\frac{y}{N}\right)\,w\!\left(\frac{q}{P}\right) \int_0^\infty w(\xi) g(q,uX\xi;Q)
  \Psi^{\pm_1}\!\left(\frac t{q^3}\right)
  e\!\left(uC\xi\frac yN\right)\,\mathrm d\xi.
\end{equation*}
By Lemma~\ref{lem:GL3-Kernel} with
\(Y = C\xi\asymp D\) and \(z = t/q^3\),
\(\Psi^{\pm_1}\!\left(t/q^3\right)\) is negligible unless
\begin{equation*}
  \pm_1 = u, \quad B = \frac{(Nt)^{1/3}}q \asymp C\xi \asymp C.
\end{equation*}
Note that the latter condition \(B \asymp C\) is equivalent to \(t \asymp L\), and \(B^3/(C\xi)^3 = t/(L\xi^3)\).
In this case,
\begin{equation*}
  \Psi^u\!\left(\frac t{q^3}\right)
    =(C\xi)^{3/2} \,U_u\!\left(\frac{t}{L\xi^3};C\xi\right)
    e\!\left(2uB^{3/2}(C\xi)^{-1/2}\right) + O(k^{-A}).
\end{equation*}
Substituting this into \(F(y)\), we obtain
\begin{equation}\label{eq:F-middle}
  F(y) = C^{3/2}\,W\left(\frac{y}{N}\right)\int_0^\infty
  a_0\left(\frac{t}{L}, \xi, \frac{q}{P}\right) e(h_u(\xi))\,\mathrm d\xi + O(k^{-A}),
\end{equation}
where
\begin{align*}
  a_0(s, \xi, \rho)
  &= w(\xi)\,w(\rho)\,\xi^{3/2} g(P\rho,uX\xi;Q)
     \,U_u\!\left(\frac{s}{\xi^3}; \frac{D\xi}{\rho}\right),\\
  h_u(\xi)
  &= u C \xi \frac yN + 2uB^{3/2} C^{-1/2} \xi^{-1/2}.
\end{align*}
By \eqref{eq:g-derivatives}, for \(\rho,\xi\asymp1\), we have
\begin{equation*}
 \partial_\rho^a\partial_\xi^b g(P\rho,uX\xi;Q)
 \ll_{a,b,J}X^b(1+X)^{-J}\ll1\qquad(J\ge b).
\end{equation*}
Combined with the derivative bounds for \(U_u\) in Lemma~\ref{lem:GL3-Kernel}, this shows that \(\partial_s^{j_1} \partial_\xi^{j_2} \partial_\rho^{j_3} a_0(s, \xi, \rho) \ll_{j_1, j_2, j_3} 1\). Moreover,
\begin{equation*}
  h_u'(\xi) = uC\frac{y}{N} - u B^{3/2} C^{-1/2}\xi^{-3/2}, \qquad
  h_u''(\xi) = \frac{3u}{2} B^{3/2} C^{-1/2}\xi^{-5/2},
\end{equation*}
so \(|h_u''(\xi)| \asymp D\), and the unique stationary point, the solution of \(h_u'(\xi_0) = 0\), is
\begin{equation*}
  \xi_0 = \frac{B}{C}\left(\frac{y}{N}\right)^{-2/3},
\end{equation*}
with
\begin{equation*}
  h_u(\xi_0) = 3uB\left(\frac{y}{N}\right)^{1/3}.
\end{equation*}
Applying Lemma~\ref{lem:stationary-phase} with
\begin{equation*}
  t_1 = \xi, \qquad (t_2, t_3, t_4) = \left(\frac{t}{L}, \frac{y}{N}, \frac{q}{P}\right), \qquad
  X = X_1 = X_2 = X_3 = X_4 = 1, \qquad Y = R = D,
\end{equation*}
we obtain
\begin{equation*}
  \int_0^\infty a_0\!\left(\frac{t}{L}, \xi, \frac{q}{P}\right) e(h_u(\xi))\,\mathrm{d}\xi
  = D^{-1/2}\, a_1\!\left(\frac{t}{L}, \frac{y}{N}, \frac{q}{P}\right) e(h_u(\xi_0)) + O(D^{-A}),
\end{equation*}
where \(a_1\) is \(1\)-inert. Substituting this into \eqref{eq:F-middle} and noting that \(C^{3/2} D^{-1/2} = (NX/(qQ))(q/P)^{-1/2}\), we arrive at
\begin{equation}\label{eq:cubic-test}
  F(y) = \frac{NX}{qQ}\,
  a\!\left(\frac{t}{L}, \frac{y}{N}, \frac{q}{P}\right)
  e\!\left(3uB\left(\frac{y}{N}\right)^{1/3}\right) + O(k^{-A}),
\end{equation}
where \(a(s, \eta, \rho) \coloneqq \rho^{-1/2} W(\eta) a_1(s, \eta, \rho)\) is supported on \(s, \eta, \rho \asymp 1\) and has bounded derivatives of all orders.

Let
\begin{equation*}
  g_u(y) \coloneqq a\!\left(\frac tL,\frac yN,\frac qP\right)
  e\!\left(3uB\left(\frac{y}{N}\right)^{1/3}\right).
\end{equation*}
Since the Bessel kernels satisfy \(|J_f^{\pm_2}(x)| \ll 1\) uniformly for \(x > 0\), the remainder in \eqref{eq:cubic-test} contributes \(O(k^{-A})\) to \(G^{\pm_2}[F](m/q^2)\). By \eqref{eq:twist-scale} and \(B \asymp D\), for \(\varepsilon > 0\) sufficiently small we have \(k^\varepsilon \ll B \ll k^{11/14 + \varepsilon} \ll k^{1 - \varepsilon}\).
Applying Lemma~\ref{lem:GL2-Kernel-Asymp}(ii) with \(z = m/q^2\), we have \(G^{+}[g_u](m/q^2) \ll k^{-A}\). Moreover, \(G^{-}[g_u](m/q^2)\) is negligible unless
\begin{equation*}
  \frac{Nm}{q^2} \asymp k^2,
\end{equation*}
that is, \(m \asymp M\). In this range, we have
\begin{equation}\label{eq:GL2-output}
  G^{-}[g_u]\!\left(\frac{m}{q^2}\right)
  = \frac{\sqrt{Nm}}{q}\, a_2\!\left(\frac{t}{L}, \frac{q}{P}, \frac{m}{M}\right)
    e\!\bigl(\mathcal{H}_u(t; m, q)\bigr) + O(k^{-A}),
\end{equation}
where \(a_2(v_1,v_2,v_3)\) is \(1\)-inert and supported on \(v_1, v_2, v_3 \asymp 1\), and
\begin{equation*}
  \mathcal{H}_u(t; m, q) = \frac{u}{2\pi}\left(Z + k\log\frac{k + Z}{k - Z}\right).
\end{equation*}
Here, \(Z \in (0,k)\) satisfies \(NmZ^3/q^2 = 2\pi B^3(k^2-Z^2)\), which upon substituting \(B^3 = Nt/q^3\) becomes
\begin{equation*}
  \left(\frac{Z}{k}\right)^3 = \left(\frac{\Lambda}{k}\right)^3\left(1-\frac{Z^2}{k^2}\right),\qquad
  \Lambda^3 = \frac{2\pi k^2t}{mq}.
\end{equation*}
Thus \(Z = k\, z(\Lambda/k)\), where \(z(w)\) is the unique solution in \((0, 1)\) of \(z^3 = w^3(1 - z^2)\). Setting \(\mathfrak{f}(w) \coloneqq z(w) + 2\operatorname{artanh} z(w)\), we have
\begin{equation*}
  \mathcal{H}_u(t; m, q)
  = \frac{uk}{2\pi}\bigl(z(\Lambda/k) + 2\operatorname{artanh} z(\Lambda/k)\bigr)
  = \frac{uk}{2\pi}\,\mathfrak{f}(\Lambda/k).
\end{equation*}
As \(w \to 0\),  \(z = w(1 - z^2)^{1/3}\) gives \(z(w) = w - \tfrac{1}{3}w^3 + O(w^5)\) by Taylor expansion, whence \begin{equation*}
  \mathfrak{f}(w) = 3w - \tfrac{1}{3}w^3 + O(w^5).
\end{equation*}
Differentiating \(z^3 = w^3(1 - z^2)\) yields \(3z^2 z' = 3w^2(1 - z^2) - 2w^3 z z'\). Thus, substituting \(w^3 = z^3/(1 - z^2)\), we have \(\frac{3 - z^2}{1 - z^2} z' = \frac{3z}{w}\), and hence
\begin{equation*}
  \mathfrak{f}'(w) = \left(1 + \frac{2}{1 - z^2}\right) z'(w) = \frac{3z(w)}{w}.
\end{equation*}
By the chain rule,
\begin{equation*}
  \partial_t \mathcal{H}_u(t; m, q) = \frac{uk}{2\pi}\mathfrak{f}'(\Lambda/k)\frac{\partial_t\Lambda}{k} = \frac{u}{2\pi}\frac{3z(\Lambda/k)}{\Lambda/k}\frac{\Lambda}{3t} = \frac{uZ}{2\pi t},
\end{equation*}
which establishes \eqref{eq:fw-derivative}.

Combining \eqref{eq:I}, \eqref{eq:cubic-test} and \eqref{eq:GL2-output}, only
\((\pm_1,\pm_2)=(u,-)\) remains, thus
\begin{equation*}
 \mathcal I(t,m,q)
 = \frac{NX}{qQ}\frac{\sqrt{Nm}}q\,
   a_2\left(\frac{t}{L},\frac{q}{P},\frac{m}{M}\right)
   e\!\left(\mathcal H_u(t;m,q)\right) + O(k^{-A}).
\end{equation*}
Substituting this into \eqref{eq:S-eta-dyadic-block} with \(W_u=(\pi^{3/2}/2)a_2\), we get \eqref{eq:S-eta-main}.
Finally, the bound \(n_1 \ll \min(P,\sqrt L)\) follows from \(n_1\mid q\), \(q \sim P\), and \(n_1^2 n_2 \asymp L\).

This completes the proof of Proposition~\ref{prop:integral-transforms}.
\end{proof}

\section{Cauchy and Poisson}\label{sec:Cauchy-Poisson}

In this section, we apply Cauchy's inequality and Poisson summation
to the main term of \eqref{eq:S-eta-main}.
Throughout this section, we assume \eqref{eq:N-range} and \eqref{eq:main-range}, namely,
\begin{equation*}
  k^{18/7}<N\le k^{3+\varepsilon},\qquad Q = \sqrt N\,k^{-5/14},
  \qquad Qk^{-1/14}<P\le Q,\qquad k^{-1/7}<X\le k^\varepsilon.
\end{equation*}

\subsection{Cauchy's inequality}\label{sec:Cauchy}
Since the contributions of \(u = \pm 1\) in \eqref{eq:S-eta-main} are treated identically, it suffices to bound the \(u = 1\) term. We henceforth suppress \(u\) from the notation, writing \(\mathcal{C}_{n_1} = \mathcal{C}_{n_1}^{1, -}\), \(\mathcal{H} = \mathcal{H}_1\), and \(W = W_1\), and omitting the negligible error \(O(k^{-A})\) from \eqref{eq:S-eta-main}.

For each \(n_1 \mid q\), write \(q\) uniquely as \(q = n_1 \ell q_2\) with \(\ell \mid n_1^\infty\) and \((q_2, n_1) = 1\).
Applying Cauchy's inequality in \(n_2\) to \eqref{eq:S-eta-main}, we obtain
\begin{align*}
  \frac{\mathcal S_\eta(N;P,X)}{\sqrt N}
  &\ll \frac{NX^2}{Q^2} \sum_{n_1\ge1} \frac1{n_1}
  \left(\sum_{n_1^2n_2\asymp L} |\lambda_\pi(n_2,n_1)|^2\right)^{1/2} \\
  &\quad \times
  \left(\sum_{n_1^2n_2 \asymp L} \frac1{n_2^2}
  \left|
    \begin{aligned}
      & \sum_{\ell\mid n_1^\infty}
        \sum_{\substack{q = n_1 \ell q_2 \\
                (q_2,n_1)=1}}
        \frac1q
        \sum_{m\asymp M}
        \frac{\lambda_f(m)}{\sqrt m}
        \mathcal C_{n_1}(n_2,m;q)\\
      &\qquad\times W\!\left(\frac{n_1^2n_2}{L},\frac qP,\frac mM\right)
        e\!\left(\mathcal H(n_1^2n_2;m,q)\right)
    \end{aligned}
  \right|^2\right)^{1/2}.
\end{align*}

We absorb the smooth factors into the weight by writing
\begin{equation*}
  \mathcal W_1\!\left(\frac{n_1^2n_2}{L},\frac qP,\frac mM\right)
  \coloneqq
  \frac{L}{n_1^2n_2} \frac Pq \left(\frac Mm\right)^{1/2}
  W\!\left(\frac{n_1^2n_2}{L},\frac qP,\frac mM\right).
\end{equation*}
By Proposition~\ref{prop:integral-transforms}, \(\mathcal W_1(v_1, v_2, v_3)\) is smooth, supported
on \(v_1,v_2,v_3\asymp1\) and satisfies
\begin{equation*}
 \partial_{v_1}^{j_1} \partial_{v_2}^{j_2} \partial_{v_3}^{j_3} \mathcal W_1(v_1,v_2,v_3) \ll_{j_1,j_2,j_3} 1.
\end{equation*}
Choose a nonnegative smooth function \(W_0 \in C_c^\infty((0, \infty))\) such that \(W_0(v_1) = 1\) whenever \((v_1, v_2, v_3) \in \operatorname{supp}\mathcal{W}_1\).
Using \(L = N^2 X^3 / Q^3\), we obtain
\begin{align*}
 \frac{\mathcal S_\eta(N;P,X)}{\sqrt N}
 &\ll \frac{Q}{NPX\sqrt M}\sum_{n_1\ge1}n_1
 \left(\sum_{n_1^2n_2\asymp L}
       |\lambda_\pi(n_2,n_1)|^2\right)^{1/2}\\
 &\quad\times
 \left(\sum_{n_2\ge1}W_0\!\left(\frac{n_1^2n_2}{L}\right)
 \left|\begin{aligned}
 &\sum_{\ell\mid n_1^\infty}
  \sum_{\substack{q=n_1\ell q_2 \\ (q_2,n_1)=1}}
  \sum_{m\asymp M}\lambda_f(m)\mathcal C_{n_1}(n_2,m;q)\\
 &\qquad\times
  \mathcal W_1\!\left(\frac{n_1^2n_2}{L},\frac qP,\frac mM\right)
  e\!\left(\mathcal H(n_1^2n_2;m,q)\right)
 \end{aligned}\right|^2\right)^{1/2}.
\end{align*}

Observe that for every \(\varepsilon > 0\),
\begin{equation*}
  \#\{\ell \mid n_1^\infty: n_1 \ell \ll P\}
  \ll \sum_{\ell \mid n_1^\infty}
            \left(\frac{P}{n_1\ell}\right)^{\varepsilon}
  \ll \left(\frac P{n_1}\right)^{\varepsilon}
        \prod_{p \mid n_1}\left(1-\frac1{p^{\varepsilon}}\right)^{-1}
  \ll P^{\varepsilon}.
\end{equation*}
Indeed, \((1-p^{-\varepsilon})^{-1}\le p^{\varepsilon}\) for all sufficiently large \(p\), and the remaining factors are bounded in terms of \(\varepsilon\).
Applying Cauchy's inequality in \(\ell\)
and using the above bound, we obtain
\begin{equation*}
  \frac{\mathcal S_\eta(N;P,X)}{\sqrt N}
  \ll k^{\varepsilon} \frac Q{NPX\sqrt M}
  \sum_{n_1} n_1
  \left(\sum_{n_1^2n_2\asymp L} |\lambda_\pi(n_2,n_1)|^2\right)^{1/2}
  \left(\sum_{\ell\mid n_1^\infty} \Omega_{n_1,\ell}\right)^{1/2},
\end{equation*}
where
\begin{equation}\label{eq:Omega-moment}
  \Omega_{n_1, \ell}
  \coloneqq \sum_{n_2 \ge 1} W_0\!\left(\frac{n_1^2 n_2}{L}\right)
  \left|\begin{aligned}
    &\sum_{\substack{q = n_1 \ell q_2 \\ (q_2, n_1) = 1}}
     \sum_{m \asymp M} \lambda_f(m)\,\mathcal{C}_{n_1}(n_2, m; q) \\
    &\qquad\qquad\times
     \mathcal{W}_1\!\left(\frac{n_1^2 n_2}{L}, \frac{q}{P}, \frac{m}{M}\right)
     e\!\bigl(\mathcal{H}(n_1^2 n_2; m, q)\bigr)
  \end{aligned}\right|^2.
\end{equation}
Finally, applying Cauchy's inequality in \(n_1\) together with \eqref{eq:RankinSelbergGL3}, we arrive at
\begin{align}\label{eq:S-eta-Omega}
  \frac{\mathcal S_\eta(N;P,X)}{\sqrt N}
  &\ll k^{\varepsilon} \frac Q{NPX\sqrt M}
  \left(\sum_{n_1} \sum_{n_1^2n_2\asymp L}
        |\lambda_\pi(n_2,n_1)|^2\right)^{1/2}
  \left(\sum_{n_1} \sum_{\ell\mid n_1^\infty} n_1^2 \Omega_{n_1,\ell}\right)^{1/2} \notag \\
  &\ll k^{\varepsilon} \frac{Q\sqrt L}{NPX\sqrt M}
  \left(\sum_{n_1} \sum_{\ell\mid n_1^\infty} n_1^2 \Omega_{n_1,\ell}\right)^{1/2},
\end{align}
where the summation ranges are restricted to \(n_1 \ll \min(P, \sqrt{L})\) and \(n_1 \ell \ll P\).

\subsection{The Poisson summation formula}
Opening the square in \eqref{eq:Omega-moment}, we obtain
\begin{align}\label{eq:Omega-open-square}
  \Omega_{n_1, \ell}
  ={}&
  \sum_{\substack{q=n_1\ell q_2 \\ (q_2,n_1)=1}} \,
  \sum_{\substack{q'=n_1\ell q_2'\\(q_2',n_1)=1}} \,
  \sum_{m\asymp M} \sum_{m'\asymp M}
  \lambda_f(m) \overline{\lambda_f(m')} \notag \\
  &\quad\times
  \sum_{n_2\ge1}W_0\!\left(\frac{n_1^2n_2}{L}\right)
  \mathcal C_{n_1}(n_2,m;q)
  \overline{\mathcal C_{n_1}(n_2,m';q')} \notag \\
  &\quad\times
  \mathcal W_1\!\left(\frac{n_1^2n_2}{L},\frac qP,\frac mM\right)
  \overline{\mathcal W_1\!\left(
  \frac{n_1^2n_2}{L}, \frac{q'}P, \frac{m'}M\right)} \notag\\
  &\quad\times
  e\!\left(\mathcal H(n_1^2n_2;m,q) - \mathcal H(n_1^2n_2;m',q')\right).
\end{align}
By \eqref{eq:C}, only terms with
\(n_1 \mid m\) and \(n_1 \mid m'\) contribute. Write
\begin{equation*}
  m=n_1m_0,\qquad m'=n_1m_0',\qquad
  q_0 = \frac{q}{n_1}=\ell q_2,\qquad q_0'= \frac{q'}{n_1}=\ell q_2'.
\end{equation*}
When \((m_0,q_0)=(m_0',q_0')=1\), we have
\begin{equation*}
  \mathcal C_{n_1}(n_2,m;q)
  \overline{\mathcal C_{n_1}(n_2,m';q')}
  = qq'e\!\left(n_2\left(
  \frac{\overline{m_0}}{q_0}-\frac{\overline{m_0'}}{q_0'}\right)\right)
  = qq'e\!\left(\frac{n_2(q_2'\overline{m_0}-q_2\overline{m_0'})}{q_0q_0'/\ell}\right),
\end{equation*}
and the product vanishes otherwise.
Applying Lemma~\ref{lem:Poisson-progression} to
\(n_2\equiv v\pmod{q_0q_0'/\ell}\), we arrive at
\begin{equation}\label{eq:Omega-poisson}
  \Omega_{n_1, \ell}
  = \sum_{q,q'} qq' \sum_{m_0,m_0'}
  \lambda_f(n_1m_0) \overline{\lambda_f(n_1m_0')}
  \sum_{\substack{h\in\ell\mathbb Z \\ 
  h+q_0'\overline{m_0}-q_0\overline{m_0'} \equiv 0 \pmod{q_0q_0'}}}
  \mathcal I_{n_1}(h;m,m',q,q'),
\end{equation}
where \(q,q',m,m'\) satisfy the summation conditions of \eqref{eq:Omega-open-square}
together with \((m_0,q_0)=(m_0',q_0')=1\), and
\begin{align}
  \mathcal I_{n_1}(h;m,m',q,q')
  &= \frac L{n_1^2}\int_0^\infty
      \mathcal A(\xi;m,m',q,q')e(\psi(\xi))\,\mathrm d\xi,
      \label{eq:poisson-integral} \\
  \mathcal A(\xi;m,m',q,q')
  &= W_0(\xi)\mathcal W_1(\xi,q/P,m/M)
      \overline{\mathcal W_1(\xi,q'/P,m'/M)},
      \label{eq:Omega-poisson-amplitude} \\
  \psi(\xi)
  &= \mathcal H(L\xi;m,q)-\mathcal H(L\xi;m',q')
     -\frac{hL\xi}{qq'}.
     \label{eq:Omega-poisson-phase}
\end{align}
In particular, for \(h=0\), the congruence condition in \eqref{eq:Omega-poisson} is \(q_0'\overline{m_0}-q_0\overline{m_0'} \equiv 0 \pmod{q_0 q_0'}\), which is equivalent to
\begin{equation*}
  q_0 = q_0', \qquad
  m_0 \equiv m_0'\pmod{q_0}.
\end{equation*}

We now determine the effective range of \(h\) in \eqref{eq:Omega-poisson}.
Note that
\begin{equation}\label{eq:Omega-poisson-phase-derivative}
  \psi'(\xi) = \frac{\partial}{\partial\xi}\mathcal H(L\xi;m,q)
  - \frac{\partial}{\partial\xi}\mathcal H(L\xi;m',q') - \frac{hL}{qq'}.
\end{equation}
By \eqref{eq:action} and \eqref{eq:fw-derivative}, we have
\begin{equation*}
  \frac{\mathrm d}{\mathrm d\xi}\mathcal H(L\xi;m,q)
  =\frac{k}{2\pi\xi}
    z\!\left(\frac{\Lambda(L\xi;m,q)}k\right).
\end{equation*}
On the support of the integral, \(\xi\asymp1\), \(m\asymp M\), \(q\asymp P\), and
\begin{equation*}
  \Lambda(L\xi;m,q)
  \asymp\left(\frac{k^2L}{MP}\right)^{1/3}
  =\frac{NX}{PQ}=D=o(k).
\end{equation*}
Hence \(\partial_\xi^a\mathcal H(L\xi;m,q)\ll_a D\) for any integer \(a\ge1\).
The phase in \eqref{eq:Omega-poisson-phase-derivative} therefore satisfies
\begin{equation*}
  \psi'(\xi) = -\frac{hL}{qq'}+O(D),\qquad
  \psi^{(a)}(\xi) \ll_a D\quad(a\ge2).
\end{equation*}
Define
\begin{equation}\label{eq:Omega-poisson-cutoff}
  \mathcal U \coloneqq \frac{DP^2}{L}
  = \frac{PQ^2}{NX^2}
  \gg k^{1/7-2\varepsilon},
\end{equation}
where the last bound follows from \eqref{eq:N-range}  and \eqref{eq:main-range}.
Whenever \(|h| \gg \mathcal{U}\), we have
\begin{equation*}
  |\psi'(\xi)| \asymp \frac{|h|L}{P^2} = D\frac{|h|}{\mathcal{U}}  \gg D.
\end{equation*}
By the derivative bounds for \(\mathcal W_1\), the amplitude in
\eqref{eq:Omega-poisson-amplitude} satisfies
\(\partial_\xi^a\mathcal A\ll_a1\) for all \(a\ge0\).
Applying Lemma~\ref{lem:non-stationary-phase}, we obtain, for every \(b \ge 2\),
\begin{equation*}
  \mathcal I_{n_1}(h;m,m',q,q')
  \ll_b
  \frac L{n_1^2} D^{-b}
       \left(\frac{|h|}{\mathcal U}\right)^{-b}.
\end{equation*}
Summing over \(h\) and using \(D \gg k^{4/7}\) from \eqref{eq:twist-scale}, we deduce that
\begin{equation*}
  \sum_{\substack{h\in\ell\mathbb Z \\ |h|\gg \mathcal U}}
  |\mathcal I_{n_1}(h;m,m',q,q')|
  \ll_b \frac L{n_1^2} \mathcal U D^{-b}
  \ll_b \frac L{n_1^2} \mathcal U k^{-4b/7}.
\end{equation*}
Since the remaining sums in \eqref{eq:Omega-poisson} contribute only a fixed
power of \(k\), taking \(b\) sufficiently large shows that the total contribution
of this tail is \(O(k^{-A})\). We may therefore restrict
\eqref{eq:Omega-poisson} to
\begin{equation}\label{eq:h-cutoff}
  h \in \ell \mathbb Z,\qquad |h| \ll \mathcal U,
\end{equation}
up to a negligible error.

\section{Estimates in the main range}\label{sec:main-range}
In this section, we estimate the moment \(\Omega_{n_1,\ell}\) in \eqref{eq:Omega-poisson} in the main range, and substitute the resulting bound into \eqref{eq:S-eta-Omega} to establish the following proposition.

\begin{proposition}\label{prop:main-range-estimate}
Suppose that \(\varepsilon > 0\) is sufficiently small and that
\begin{equation*}
  k^{18/7} < N \le k^{3+\varepsilon}, \qquad
  Q = \sqrt N\,k^{-5/14}, \qquad
  Qk^{-1/14} < P \le Q, \qquad
  k^{-1/7}<X\le k^{\varepsilon}.
\end{equation*}
Then
\begin{equation}\label{eq:main-estimate}
  \frac{\mathcal S_\eta(N;P,X)}{\sqrt N}
  \ll k^{\varepsilon}
  \left(\frac{k^2P^2}{N}
        + \frac{N\sqrt P\,X^2}{Q^2}\right).
\end{equation}
\end{proposition}

\begin{remark}
With \(Q = \sqrt N\,k^{-5/14}\), the two terms in \eqref{eq:main-estimate} take the form
\begin{equation*}
  \frac{k^2P^2}{N} = k^{9/7}\left(\frac{P}{Q}\right)^2,
  \qquad
  \frac{N\sqrt P\,X^2}{Q^2} = k^{15/28}N^{1/4}\left(\frac{P}{Q}\right)^{1/2}X^2.
\end{equation*}
Thus the first term (arising from the nonzero Poisson frequencies) attains the bound \(k^{9/7}\) whenever \(P \asymp Q\), while the second term (arising from the zero frequency) attains \(k^{9/7}\) when \(N \asymp k^3\), \(P \asymp Q\), and \(X \asymp 1\). In particular, both terms balance at \(k^{9/7}\) in the generic case \(N \asymp k^3\), \(P \asymp Q \asymp k^{8/7}\), and \(X \asymp 1\).
\end{remark}

We retain the notation of Section~\ref{sec:Cauchy-Poisson}.
Recall that
\begin{equation*}
  L = \frac{N^2X^3}{Q^3}, \qquad
  M = \frac{P^2k^2}{N}, \qquad
  D = \frac{NX}{PQ}, \qquad
  \mathcal U = \frac{DP^2}{L} = \frac{PQ^2}{NX^2},
\end{equation*}
and
\begin{equation}\label{eq:mq-decomposition}
  m = n_1 m_0, \qquad m' = n_1 m_0', \qquad
  q = n_1 q_0 = n_1 \ell q_2, \qquad
  q' = n_1 q_0' = n_1 \ell q_2'.
\end{equation}
Moreover, the summation variables in \eqref{eq:Omega-poisson} satisfy
\begin{equation*}
  (m_0, q_0) = (m_0', q_0') = 1, \qquad
  (q_2 q_2', n_1) = 1, \qquad
  h \in \ell \mathbb Z, \qquad |h| \ll \mathcal U,
\end{equation*}
together with the congruence
\begin{equation}\label{eq:h-reciprocal-condition}
  h + q_0' \overline{m_0} - q_0 \overline{m_0'} \equiv 0 \pmod{q_0 q_0'}.
\end{equation}

\subsection{Parametrization of the congruence condition}
In this subsection, we parametrize the solutions of
\eqref{eq:h-reciprocal-condition} with \(h \ne 0\) in terms of
integers \(a, b, c\), and determine the sizes of these parameters.

Note that \(m_0/q_0 = m/q \asymp H\) and \(m_0'/q_0' = m'/q' \asymp H\), where
\begin{equation}\label{eq:ratio-scale}
  H \coloneqq \frac{M}{P} = \frac{Pk^2}{N}
    \gg k^{1/14-\varepsilon},
\end{equation}
the lower bound following from \(Q = \sqrt N\,k^{-5/14}\), \(P > Qk^{-1/14}\), and \(N \le k^{3+\varepsilon}\).

\begin{lemma}\label{lem:h-reciprocal-condition-parametrization}
Let \(h \in \ell \mathbb Z \setminus \{0\}\), and let \(m_0, m_0' \asymp M/n_1\) and \(q_0, q_0' \asymp P/n_1\) be positive integers with \((m_0, q_0) = (m_0', q_0') = 1\) and \(\ell \mid q_0, q_0'\).
Then \eqref{eq:h-reciprocal-condition} is equivalent to
\begin{equation}\label{eq:abc}
  hm_0 + q_0' = aq_0, \qquad hm_0' - q_0 = bq_0', \qquad ab + 1 = hc,
\end{equation}
for unique integers \(a, b, c\). Moreover, \(c \ne 0\) and
\begin{equation}\label{eq:affine-moduli}
  q_0 = \frac{bm_0+m_0'}{c},\qquad
  q_0' = \frac{am_0'-m_0}{c},\qquad
  m_0' \equiv -bm_0 \pmod{|c|\ell}.
\end{equation}
For \(|h|\asymp U\), we have
\begin{equation}\label{eq:abc-sizes}
 \operatorname{sgn}a = \operatorname{sgn}b = \operatorname{sgn}c = \operatorname{sgn}h,
 \qquad |a|,|b| \asymp HU, \qquad |c| \asymp H^2U.
\end{equation}
There are \(O(H^2U^2/\ell)\) possible triples \((h,a,b)\), uniformly
in \(n_1\) and \(\ell\).
\end{lemma}

\begin{remark}\label{rm:m-br-bijective}
The congruence \(m_0' \equiv - bm_0 \pmod{|c|\ell}\) in \eqref{eq:affine-moduli} pairs the residue classes modulo \(|c| \ell\) bijectively via \(r \mapsto -br\), with inverse \(r' \mapsto ar'\).
Indeed, eliminating \(q_0\) and \(q_0'\) in \eqref{eq:abc}, we have
\(cq_0 = bm_0+m_0'\) and \(cq_0' = am_0'-m_0\).
Thus
\begin{equation*}
  \ell \mid q_0 \iff m_0' \equiv -bm_0 \pmod{|c|\ell}
   \iff m_0 \equiv am_0' \pmod{|c|\ell} \iff \ell \mid q_0',
\end{equation*}
since \(ab \equiv -1 \pmod{|c|\ell}\). Hence, in the double sum over \(m_0,m_0'\), the class \(m_0 \equiv r \pmod {|c|\ell}\)
is paired with \(m_0' \equiv -br \pmod {|c|\ell}\), and \(-br\) runs over all residue classes modulo \(|c|\ell\) as \(r\) does.
\end{remark}

\begin{proof}[Proof of Lemma~\ref{lem:h-reciprocal-condition-parametrization}]
Reducing \eqref{eq:h-reciprocal-condition} modulo \(q_0\)
and \(q_0'\) and multiplying by \(m_0\) and \(m_0'\), respectively, we have
\begin{equation*}
  hm_0 \equiv -q_0' \pmod{q_0}, \qquad
  hm_0' \equiv q_0 \pmod{q_0'}.
\end{equation*}
Thus there exist unique integers \(a, b\) such that
\begin{equation*}
  a = \frac{hm_0+q_0'}{q_0}, \qquad
  b = \frac{hm_0'-q_0}{q_0'}.
\end{equation*}
Multiplying \eqref{eq:h-reciprocal-condition} by
\(m_0m_0'\), we obtain
\begin{equation*}
  hm_0m_0' + q_0'm_0' - q_0m_0 \equiv 0 \pmod{q_0q_0'},
\end{equation*}
so there is a unique integer \(c\) such that
\begin{equation*}
  c = \frac{hm_0m_0' + q_0'm_0' - q_0m_0}{q_0q_0'}.
\end{equation*}
Since
\begin{align*}
  (ab+1)q_0q_0'
  &= (hm_0+q_0')(hm_0'-q_0) + q_0q_0' \\
  &= h(hm_0m_0'+q_0'm_0'-q_0m_0) =  hcq_0q_0',
\end{align*}
we have \(ab+1 = hc\), giving \eqref{eq:abc}.

Conversely, suppose that \eqref{eq:abc} holds. Eliminating \(q_0'\) from the second relation via the first relation \(q_0' = aq_0 - hm_0\) gives \(m_0' = -bm_0 + cq_0\). We may therefore write \eqref{eq:abc} in matrix form as
\begin{equation}\label{eq:m0q0-matrix}
  \binom{m_0'}{q_0'} =
  \begin{pmatrix}
    -b & c\\
    -h & a
  \end{pmatrix}
  \binom{m_0}{q_0}, \qquad hc-ab=1.
\end{equation}
Since \((m_0, q_0) = 1\), there are integers \(v, w\) such that \(vm_0 - wq_0 = 1\). Setting \(v' \coloneqq av-hw\), we have
\begin{align*}
  v'm_0'-(cv-bw)q_0' &= (hc-ab)(vm_0-wq_0) = 1, \\
  q_0v'-q_0'v &= h(vm_0-wq_0) = h.
\end{align*}
The first identity shows that
\(v'\equiv\overline{m_0'}\pmod{q_0'}\), while
\(v\equiv\overline{m_0}\pmod{q_0}\).
Reducing the  second identity modulo \(q_0q_0'\) shows that \(h + q_0' \overline{m_0} - q_0 \overline{m_0'} \equiv 0 \pmod{q_0 q_0'}\).
This establishes the desired equivalence.

Next,
since \(m_0, m_0' \asymp M/n_1\) and \(q_0, q_0' \asymp P/n_1\), we have
\begin{equation*}
  a = h\frac{m_0}{q_0} + \frac{q_0'}{q_0} = h\frac{m_0}{q_0}+O(1),\qquad
  b = h\frac{m_0'}{q_0'} - \frac{q_0}{q_0'} = h\frac{m_0'}{q_0'}+O(1),\qquad
  \frac{m_0}{q_0},\frac{m_0'}{q_0'}\asymp H.
\end{equation*}
With \(H\gg k^{1/14-\varepsilon}\) and \(|h|\ge1\), for \(k\) sufficiently large we have
\(\operatorname{sgn}a = \operatorname{sgn}b = \operatorname{sgn}h\)
and \(|a|,|b|\asymp H|h|\).
In particular, \(ab > 0\), so \(c = (ab+1)/h\) is nonzero and satisfies \(\operatorname{sgn} c = \operatorname{sgn} h\) and
\begin{equation*}
 |c|=\frac{|ab+1|}{|h|}\asymp H^2|h|,
\end{equation*}
which proves \eqref{eq:abc-sizes}.

Finally, for fixed \(h, a\), the congruence
\(ab \equiv -1 \pmod{|h|}\) restricts \(b\) to at most one residue
class modulo \(|h|\). By \eqref{eq:abc-sizes}, the total number of possible triples \((h,a,b)\) for \(|h| \asymp U\) is
\begin{equation*}
 \ll \sum_{\substack{|h|\asymp U \\ \ell\mid h}}
       HU \cdot \frac{HU}{U}
 \ll \frac U\ell \cdot HU \cdot H
 = \frac{H^2U^2}{\ell}.
\end{equation*}
Here \(U \gg \ell\) guarantees that the sum over \(h\) is nonempty.
\end{proof}

\subsection{The bilinear form estimate}
For a fixed triple \((h,a,b)\) from Lemma~\ref{lem:h-reciprocal-condition-parametrization}, we write
\begin{equation*}
  \mathcal I_h(m_0,m_0') \coloneqq
  \mathcal I_{n_1}(h;n_1m_0,n_1m_0',n_1q_0,n_1q_0'),
\end{equation*}
with \(q_0,q_0'\) given by \eqref{eq:affine-moduli}.

\begin{lemma}\label{lem:bilinear-bound}
Fix a triple \((h, a, b)\) from Lemma~\ref{lem:h-reciprocal-condition-parametrization} with \(|h| \asymp U\) (\(1 \le U \ll \mathcal U\)). Let \(q,q'\) be as in \eqref{eq:mq-decomposition} and set \(d_0 \coloneqq |c| \ell \asymp H^2 U \ell\). Then for any complex sequences \((A_{m_0})\) and \((B_{m_0'})\), we have
\begin{equation}\label{eq:bilinear-bound}
    \sumstar_{m_0,m_0'} qq'\,A_{m_0} B_{m_0'} \mathcal I_h(m_0,m_0')
  \ll k^\varepsilon \frac{P^2L}{n_1^2}
  \left(1+\frac{M}{n_1d_0D}\right) \|A\|_2 \|B\|_2,
\end{equation}
where the star restricts the summation to \(m_0, m_0' \asymp M/n_1\), \(m_0' \equiv -bm_0 \pmod{d_0}\), \((q_2, n_1) = (q_2', n_1) = 1\), and \((m_0, q_0) = (m_0', q_0') = 1\).
\end{lemma}
\begin{remark}
  Since the matrix in \eqref{eq:m0q0-matrix} has determinant 1, we have \((m_0, q_0) = (m_0', q_0')\). Thus the conditions \((m_0, q_0) = 1\) and \((m_0', q_0') = 1\) are equivalent and we may omit the latter.
\end{remark}

\begin{proof}
We first rewrite the integral \(qq'\,\mathcal I_h(m_0,m_0')\) via a change of variables so that its oscillatory phase depends only on the ratio \(m_0'/m_0\) and the new integration variable.

By Section~\ref{sec:Cauchy-Poisson}, the smooth weight \(\mathcal W_1(v_1,v_2,v_3)\) is supported in \([c_0,C_0]^3\) for fixed constants \(0<c_0<C_0\). Put \(x=m/M\) and \(e^w=m_0'/m_0=m'/m\). Using \eqref{eq:affine-moduli} and \(H=M/P\), we may write
\begin{equation}\label{eq:rho-def}
  \frac{q}{P} = x\,\frac{H(b+e^w)}{c} \eqqcolon \rho_1(x,w),
  \qquad
  \frac{q'}{P} = x\,\frac{H(ae^w-1)}{c} \eqqcolon \rho_2(x,w).
\end{equation}
Making the change of variables \(\xi = \frac{qq'}{P^2} y = \rho_1 \rho_2 y\) in \eqref{eq:poisson-integral}, so that \(qq'\,\mathrm d\xi=P^2(\rho_1\rho_2)^2\,\mathrm dy\), we obtain
\begin{equation*}
  qq'\,\mathcal I_h(m_0,m_0')
  = \frac{P^2L}{n_1^2} \int_0^\infty
    \mathcal G\!\left(y;\frac mM,e^w\right)e \bigl(\Psi(y,w)\bigr)\,\mathrm dy,
\end{equation*}
where the amplitude is
\begin{equation*}
  \mathcal G(y;x,e^w)
  = (\rho_1\rho_2)^2 W_0(\rho_1\rho_2 y)\,
    \mathcal W_1(\rho_1\rho_2 y,\rho_1,x)\,
    \overline{\mathcal W_1(\rho_1\rho_2 y,\rho_2,xe^w)},
\end{equation*}
and the phase is
\begin{equation*}
  \Psi(y,w)
  = \psi\!\left(\frac{qq'}{P^2}y\right)
  = \mathcal H\!\left(\frac{qq'}{P^2}Ly;m,q\right)
    - \mathcal H\!\left(\frac{qq'}{P^2}Ly;m',q'\right)
    - \frac{hL}{P^2}y.
\end{equation*}
Since \(\operatorname{supp} \mathcal W_1\subset[c_0,C_0]^3\), viewed as a function of \((y,x,w)\), the amplitude \(\mathcal G(y;x,e^w)\)  is supported in
\begin{equation*}
  [y_{\min},y_{\max}] \times [c_0,C_0] \times [-w_0,w_0],
\end{equation*}
where \(y_{\min}=c_0/C_0^2\), \(y_{\max}=C_0/c_0^2\), and \(w_0=\log(C_0/c_0)\).
By \eqref{eq:abc-sizes}, we have \(|Ha/c|,|Hb/c|\asymp1\) and \(|H/c|\ll(HU)^{-1}\ll H^{-1}=o(1)\), so \(\rho_1\) and \(\rho_2\) have uniformly bounded derivatives of all orders on \([c_0,C_0]\times[-w_0,w_0]\), and hence
\begin{equation}\label{eq:G-derivative}
  \partial_y^{i_1}\partial_x^{i_2}\partial_w^{i_3}\,\mathcal G(y;x,e^w) \ll_{i_1,i_2,i_3} 1.
\end{equation}
By \eqref{eq:abc-sizes}, we have \(a/c, b/c > 0\) with \(a/c, b/c \asymp H^{-1} = P/M\). Setting
\begin{equation*}
  \mu_1 \coloneqq \left(\frac{2\pi k^2La}{P^2c}\right)^{1/3}\asymp D,
  \qquad
  \mu_2 \coloneqq \left(\frac{2\pi k^2Lb}{P^2c}\right)^{1/3}\asymp D,
\end{equation*}
we obtain
\begin{equation*}
  \Psi(y,w)
  = \frac{k}{2\pi}\left(\mathfrak f\!\left(\frac{\Lambda_1}{k}\right)
    - \mathfrak f\!\left(\frac{\Lambda_2}{k}\right)\right)
    - \frac{hL}{P^2}y,
\end{equation*}
where
\begin{align*}
  \Lambda_1 
  &= \left(\frac{2 \pi k^2 L \xi}{mq}\right)^{1/3} = \mu_1 y^{1/3}e^{w/3}\!\left(1-\frac{e^{-w}}{a}\right)^{1/3}
  =\Lambda_1^o\left(1-\frac{e^{-w}}{a}\right)^{1/3}, \\
  \Lambda_2 
  &= \left(\frac{2 \pi k^2 L \xi}{m'q'}\right)^{1/3} = \mu_2 y^{1/3}e^{-w/3}\!\left(1+\frac{e^w}{b}\right)^{1/3}
  =\Lambda_2^o\left(1+\frac{e^w}{b}\right)^{1/3},
\end{align*}
with \(\Lambda_1^o \coloneqq \mu_1 y^{1/3} e^{w/3} \asymp D\) and \(\Lambda_2^o \coloneqq \mu_2 y^{1/3} e^{-w/3} \asymp D\).
Here, we use \(\xi = \frac{qq'}{P^2}y\) and \eqref{eq:rho-def} to write
\begin{equation*}
  \frac{\xi}{mq} = \frac{q_0'}{m_0}\frac{y}{P^2} = \frac{ae^w-1}{c}\frac{y}{P^2},
  \qquad
  \frac{\xi}{m'q'} = \frac{q_0}{m_0'}\frac{y}{P^2} = \frac{be^{-w}+1}{c}\frac{y}{P^2}.
\end{equation*}
In particular, \(\Psi(y,w)\) depends only on \((y,w)\) and is independent of \(x=m/M\).

Next, we separate \(x\) from the amplitude \(\mathcal G(y;x,e^w)\) by Mellin inversion:
\begin{equation*}
  \mathcal G(y;x,e^w)
  = \frac{1}{2\pi i}\int_{(0)} \Phi_s(y,w)\,x^{-s}\,\mathrm ds,
  \qquad
  \Phi_s(y,w)
  = \int_0^\infty \mathcal G(y;x,e^w)\,x^{s-1}\,\mathrm dx \quad (s \in i\mathbb{R}).
\end{equation*}
Note that \(\Phi_s\) is supported in \(K \coloneqq [y_{\min}, y_{\max}] \times [-w_0, w_0]\). Integrating by parts arbitrarily many times in \(x\) and using \eqref{eq:G-derivative}, we obtain, for all nonnegative integers \(i_1, i_2\) and every \(A > 0\),
\begin{equation}\label{eq:Phi-s-derivative-bound}
  \partial_{y}^{i_1} \partial_{w}^{i_2} \Phi_s(y,w)
  \ll_{i_1,i_2,A} (1+|\operatorname{Im} s|)^{-A}.
\end{equation}
Interchanging the \(y\)- and \(s\)-integrals gives
\begin{equation*}
  qq'\,\mathcal I_h(m_0,m_0')
  = \frac{P^2L}{n_1^2} \frac{1}{2\pi i}\int_{(0)} \left(\frac{n_1m_0}{M}\right)^{-s} K_s\left(\frac{m_0'}{m_0}\right)\,\mathrm ds,
\end{equation*}
where the kernel is defined by
\begin{equation*}
  K_s(e^w) \coloneqq \int_0^\infty\Phi_s(y,w)\,e\bigl(\Psi(y,w)\bigr)\,\mathrm dy.
\end{equation*}

We now remove the coprimality conditions in \eqref{eq:bilinear-bound}. By Möbius inversion and additive characters, we have
\begin{align*}
  \mathbf 1_{(m_0,q_0)=1}
  &= \sum_{d\mid(m_0,m_0')}\frac{\mu(d)}{d}\sum_{j\bmod d}e\!\left(\frac{jq_0}{d}\right)
  = \sum_{d\mid(m_0,m_0')}\frac{\mu(d)}{d}\sum_{j\bmod d}e\!\left(\frac{jbm_0}{dc}\right)e\!\left(\frac{jm_0'}{dc}\right), \\
  \mathbf 1_{(q_2,n_1)=1}
  &= \sum_{d_1\mid n_1}\frac{\mu(d_1)}{d_1}\sum_{j_1\bmod d_1}e\!\left(\frac{j_1q_2}{d_1}\right)
  = \sum_{d_1\mid n_1}\frac{\mu(d_1)}{d_1}\sum_{j_1\bmod d_1}e\!\left(\frac{j_1bm_0}{d_1c\ell}\right)e\!\left(\frac{j_1m_0'}{d_1c\ell}\right), \\
  \mathbf 1_{(q_2',n_1)=1}
  &= \sum_{d_2\mid n_1}\frac{\mu(d_2)}{d_2}\sum_{j_2\bmod d_2}e\!\left(\frac{j_2q_2'}{d_2}\right)
  =\sum_{d_2\mid n_1}\frac{\mu(d_2)}{d_2}\sum_{j_2\bmod d_2}e\!\left(\frac{j_2am_0'}{d_2c\ell}\right)
e\!\left(-\frac{j_2m_0}{d_2c\ell}\right).
\end{align*}
Here in the first identity, we use the fact that \(d\mid(m_0,q_0)\) is equivalent to \(d\mid(m_0,m_0')\) and \(d\mid q_0\) because \(m_0'=cq_0-bm_0\), together with the formulas from \eqref{eq:affine-moduli}:
\begin{equation*}
  q_0 = \frac{bm_0+m_0'}{c}, \qquad
  q_2 = \frac{bm_0+m_0'}{c\ell}, \qquad
  q_2' = \frac{am_0'-m_0}{c\ell}.
\end{equation*}
For fixed \(s, d_1, j_1, d_2, j_2, d, j\), define the sequences
\begin{align*}
\widetilde{A}_{m_0}
&\coloneqq A_{m_0}
    \mathbf{1}_{d \mid m_0}
    \mathbf{1}_{m_0 \asymp M/n_1}
    \left(\frac{n_1 m_0}{M}\right)^{-s}
    e\!\left(
        \left(
            \frac{j_1 b}{c\ell d_1}
            - \frac{j_2}{c\ell d_2}
            + \frac{j b}{c d}
        \right) m_0
    \right), \\
\widetilde{B}_{m_0'}
&\coloneqq B_{m_0'}
    \mathbf{1}_{d \mid m_0'}
    \mathbf{1}_{m_0' \asymp M/n_1}
    e\!\left(
        \left(
            \frac{j_1}{c\ell d_1}
            + \frac{j_2 a}{c\ell d_2}
            + \frac{j}{c d}
        \right) m_0'
    \right).
\end{align*}
Then
\begin{align}\label{eq:bilinear-to-Ms}
  &\sumstar_{m_0, m_0'} qq'\,A_{m_0} B_{m_0'} \mathcal I_h(m_0, m_0') \notag\\
  &\qquad\quad= \frac{P^2 L}{n_1^2}\cdot\frac{1}{2\pi i}\int_{(0)}
  \sum_{d_1\mid n_1}\frac{\mu(d_1)}{d_1}
  \sum_{j_1\bmod d_1} \sum_{d_2\mid n_1}\frac{\mu(d_2)}{d_2}
  \sum_{j_2\bmod d_2} \sum_{d\ll M/n_1}\frac{\mu(d)}{d}
  \sum_{j\bmod d} \mathcal M_s(\widetilde A, \widetilde B)\,\mathrm ds,
\end{align}
where
\begin{equation*}
  \mathcal M_s(\widetilde A,\widetilde B)
  \coloneqq \sum_{m_0'\equiv-bm_0\bmod d_0}\widetilde A_{m_0}\widetilde B_{m_0'}\,K_s\!\left(\frac{m_0'}{m_0}\right).
\end{equation*}

To separate \(m_0\) and \(m_0'\) in \(\mathcal M_s(\widetilde A,\widetilde B)\), we apply Mellin inversion to the kernel \(K_s(m_0'/m_0)\):
\begin{equation*}
  K_s\!\left(\frac{m_0'}{m_0}\right)
  = \frac{1}{2\pi}\int_{-\infty}^\infty
    \widetilde K_s(it)\,m_0^{it}(m_0')^{-it}\,\mathrm dt.
\end{equation*}
Grouping by the residue class \(m_0\equiv r_0\pmod{d_0}\), we arrive at
\begin{equation}\label{eq:MsAB}
  \mathcal M_s(\widetilde A,\widetilde B)
  = \frac{1}{2\pi}\int_{-\infty}^\infty \widetilde K_s(it)
    \sum_{r_0\bmod d_0}
    \left(\sum_{m_0\equiv r_0\bmod d_0}\widetilde A_{m_0}\,m_0^{it}\right)
    \left(\sum_{m_0'\equiv-br_0\bmod d_0}\widetilde B_{m_0'}\,(m_0')^{-it}\right)
    \mathrm dt,
\end{equation}
where upon setting \(r=e^w\) (so \(\mathrm dr/r=\mathrm dw\)), we have
\begin{equation*}
  \widetilde K_s(it)
  = \int_0^\infty K_s(r)\,r^{it-1}\,\mathrm dr
  = \iint_{\mathbb R^2}\Phi_s(y,w)\,e\bigl(\Theta(y,w)\bigr)\mathrm dy\,\mathrm dw,
  \qquad
  \Theta(y,w) \coloneqq \Psi(y,w) + \frac{t}{2\pi}w.
\end{equation*}

We now estimate the two-dimensional oscillatory integral \(\widetilde K_s(it)\) uniformly for \(t \in \mathbb{R}\).
By \eqref{eq:fw-derivative}, we have \(\mathfrak f(\zeta) = 3\zeta - \frac{1}{3}\zeta^3 + O(\zeta^5)\) as \(\zeta \to 0\); moreover, \(\mathfrak f\) is real-analytic near \(0\), since \(z(\zeta)\) is determined implicitly by \(z = \zeta(1-z^2)^{1/3}\). We decompose \(\Psi = \Psi_{\mathrm{main}} + E\), where
\begin{align}
  \Psi_{\mathrm{main}}(y,w)
  &= \frac{3}{2\pi}(\Lambda_1^o - \Lambda_2^o) - \frac{hL}{P^2}y, \label{eq:Psi-main} \\
  E(y,w)
  &= \frac{3}{2\pi}\Lambda_1^o\!\left(\left(1-\frac{e^{-w}}{a}\right)^{1/3}-1\right)
     - \frac{3}{2\pi}\Lambda_2^o\!\left(\left(1+\frac{e^w}{b}\right)^{1/3}-1\right) \notag \\
  &\quad + \frac{k}{2\pi}\left(\mathfrak f\!\left(\frac{\Lambda_1}{k}\right) - \frac{3\Lambda_1}{k}\right)
     - \frac{k}{2\pi}\left(\mathfrak f\!\left(\frac{\Lambda_2}{k}\right) - \frac{3\Lambda_2}{k}\right).\label{eq:Psi-error}
\end{align}
Consider the open neighborhood \(\Omega \coloneqq (\tfrac12 y_{\min}, 2y_{\max}) \times (-w_0-1, w_0+1)\) of \(K\).
On \(\Omega\), we have \(|e^{-w}/a|, |e^w/b| \ll H^{-1} = o(1)\) and \(\Lambda_1/k, \Lambda_2/k \asymp D/k = o(1)\).
Because \(u \mapsto u^{-1}((1+u)^{1/3}-1)\) and \(\zeta \mapsto \zeta^{-3}(\mathfrak f(\zeta)-3\zeta)\) are smooth with bounded derivatives near \(0\), by the Leibniz rule, we have
\begin{equation}\label{eq:E-partial-bound}
  \partial_y^{i_1} \partial_w^{i_2} E(y,w)
  \ll_{i_1,i_2} D\!\left(H^{-1} + \frac{D^2}{k^2}\right) = o(D),
\end{equation}
for all nonnegative integers \(i_1, i_2\) on \(\Omega\). By \eqref{eq:Psi-main}, we have on \(\Omega\) that
\begin{equation*}
  \partial_w\Psi_{\mathrm{main}} = \frac{\Lambda_1^o+\Lambda_2^o}{2\pi}\asymp D,
\end{equation*}
and
\begin{equation*}
  \partial_{yy}\Psi_{\mathrm{main}} = -\frac{\Lambda_1^o-\Lambda_2^o}{3\pi y^2}, \qquad
  \partial_{yw}\Psi_{\mathrm{main}} = \frac{\Lambda_1^o+\Lambda_2^o}{6\pi y}, \qquad
  \partial_{ww}\Psi_{\mathrm{main}} = \frac{\Lambda_1^o-\Lambda_2^o}{6\pi}.
\end{equation*}
Consequently,
\begin{equation*}
  \det\operatorname{Hess}(\Psi_{\mathrm{main}})
  = \left|
    \begin{matrix}
      \partial_{yy}\Psi_{\mathrm{main}} & \partial_{yw}\Psi_{\mathrm{main}} \\
      \partial_{yw}\Psi_{\mathrm{main}} & \partial_{ww}\Psi_{\mathrm{main}}
    \end{matrix}
  \right|
  = -\frac{2(\Lambda_1^o-\Lambda_2^o)^2+(\Lambda_1^o+\Lambda_2^o)^2}{36\pi^2y^2}
  \asymp -D^2.
\end{equation*}
Combining this with \eqref{eq:E-partial-bound}, we deduce that
\begin{equation*}
  \det\operatorname{Hess}(\Theta)
  = \det\operatorname{Hess}(\Psi)
  = \det\operatorname{Hess}(\Psi_{\mathrm{main}}) + o(D^2),
\end{equation*}
so \(|\det\operatorname{Hess}(\Theta)| \asymp D^2\) on \(\Omega\), while \(\partial_y^{i_1}\partial_w^{i_2}\Theta(y,w) = \partial_y^{i_1}\partial_w^{i_2}\Psi(y,w) \ll_{i_1,i_2} D\) for all \(i_1 + i_2 \ge 2\).
For \(|t| \ll D\),
by Lemma~\ref{lem:2d-oscillatory} with \eqref{eq:Phi-s-derivative-bound}, we have 
\begin{equation*}
  \widetilde K_s(it) \ll (1+|\operatorname{Im}s|)^{-2}D^{-1}.
\end{equation*}
For \(|t| \gg D\), we have
\begin{equation*}
  |\partial_w\Theta|
  = \left|\partial_w\Psi+\frac{t}{2\pi}\right| \gg |t|,
\end{equation*}
whereas \(|\partial_w^j\Theta|=|\partial_w^j\Psi|\ll D\ll|t|\) for \(j=2,3\), so integrating by parts twice in \(w\) gives
\begin{equation*}
  \widetilde K_s(it) \ll (1+|\operatorname{Im}s|)^{-2}|t|^{-2}.
\end{equation*}
Thus both ranges combine into the estimate
\begin{equation}\label{eq:Ks-mellin-bound}
  \widetilde K_s(it)
  \ll (1+|\operatorname{Im}s|)^{-2}\,\frac{1}{D\bigl(1+(t/D)^2\bigr)}.
\end{equation}

Substituting \eqref{eq:Ks-mellin-bound} into the Mellin integral \eqref{eq:MsAB} for \(\mathcal M_s(\widetilde A,\widetilde B)\) and applying Cauchy's inequality, we obtain
\begin{equation*}
  |\mathcal M_s(\widetilde A,\widetilde B)|
  \ll (1+|\operatorname{Im}s|)^{-2}
      \left(\sum_{r_0\bmod d_0} I_{\widetilde A}(r_0)\right)^{1/2}
      \left(\sum_{r_0\bmod d_0} I_{\widetilde B}(-br_0)\right)^{1/2},
\end{equation*}
where
\begin{align*}
  I_{\widetilde A}(r)
  &\coloneqq \int_{-\infty}^\infty\frac{1}{D\bigl(1+(t/D)^2\bigr)}
    \left|\sum_{m_0\equiv r\bmod d_0}\widetilde A_{m_0}\,m_0^{it}\right|^2\mathrm dt,\\
  I_{\widetilde B}(r)
  &\coloneqq \int_{-\infty}^\infty\frac{1}{D\bigl(1+(t/D)^2\bigr)}
    \left|\sum_{m_0'\equiv r\bmod d_0}\widetilde B_{m_0'}\,(m_0')^{-it}\right|^2\mathrm dt.
\end{align*}
Opening the square and using the Fourier identity
\begin{equation*}
  \int_{-\infty}^\infty\frac{e^{it\xi}}{D\bigl(1+(t/D)^2\bigr)}\,\mathrm dt
  = \pi e^{-D|\xi|},
\end{equation*}
we get
\begin{align*}
  I_{\widetilde A}(r_0)
  &= \pi\sum_{m_1\equiv m_2\equiv r_0\bmod d_0}
     \widetilde A_{m_1}\overline{\widetilde A_{m_2}}\,e^{-D|\log(m_1/m_2)|} \\
  &\ll \sum_{m_1\equiv r_0\bmod d_0} |\widetilde A_{m_1}|^2
       \sum_{\substack{m_2\equiv r_0\bmod d_0 \\ m_2\asymp M/n_1}}
       e^{-D|\log(m_1/m_2)|},
\end{align*}
where we used \(2|\widetilde A_{m_1}\widetilde A_{m_2}|\le|\widetilde A_{m_1}|^2+|\widetilde A_{m_2}|^2\).
For \(m_1, m_2 \in [c_0 M/n_1, C_0 M/n_1]\) with \(m_2=m_1+\nu d_0\) (\(\nu\in\mathbb Z\)), the inequality \(|\log(x/y)|\ge|x-y|/\max(x,y)\) implies
\begin{equation*}
  |\log(m_1/m_2)|
  \ge \frac{|m_2-m_1|}{\max(m_1,m_2)}
  \ge \frac{n_1d_0|\nu|}{C_0M}.
\end{equation*}
Hence,
\begin{equation*}
  \sum_{\substack{m_2\equiv r_0\bmod d_0 \\ m_2\asymp M/n_1}}
  e^{-D|\log(m_1/m_2)|}
  \le \sum_{\nu\in\mathbb Z}\exp\!\left(-\frac{n_1d_0D}{C_0 M}|\nu|\right)
  \ll 1+\frac{M}{n_1d_0D},
\end{equation*}
and therefore
\begin{equation*}
  I_{\widetilde A}(r_0)
  \ll \left(1+\frac{M}{n_1d_0D}\right)\sum_{m_0\equiv r_0\bmod d_0}|\widetilde A_{m_0}|^2.
\end{equation*}
Summing over \(r_0\bmod d_0\), we have
\begin{equation*}
  \sum_{r_0\bmod d_0} I_{\widetilde A}(r_0)
  \ll \left(1+\frac{M}{n_1d_0D}\right)\|\widetilde A\|_2^2.
\end{equation*}
Similarly, by Remark~\ref{rm:m-br-bijective}, we have
\begin{equation*}
  \sum_{r_0\bmod d_0} I_{\widetilde B}(-br_0)
  = \sum_{r'\bmod d_0} I_{\widetilde B}(r')
  \ll \left(1+\frac{M}{n_1d_0D}\right)\|\widetilde B\|_2^2.
\end{equation*}
Therefore, for \(s\in i\mathbb{R}\),
\begin{equation}\label{eq:Ms-bound}
  \mathcal M_s(\widetilde A,\widetilde B)
  \ll (1+|\operatorname{Im}s|)^{-2}\left(1+\frac{M}{n_1d_0D}\right)\|\widetilde A\|_2\|\widetilde B\|_2.
\end{equation}

Finally, substituting \eqref{eq:Ms-bound} into \eqref{eq:bilinear-to-Ms} and applying Cauchy's inequality in \(d\), we conclude that
\begin{align*}
  &\sumstar_{m_0,m_0'} qq'\,A_{m_0} B_{m_0'} \mathcal I_h(m_0,m_0') \\
  &\quad\ll k^\varepsilon\frac{P^2 L}{n_1^2}\left(1+\frac{M}{n_1d_0D}\right)
          \left(\int_{-\infty}^{\infty}\frac{\mathrm d\tau}{(1+|\tau|)^2}\right)
          \sum_{d\ll M/n_1}
          \Biggl(\,\sum_{\substack{m_0\asymp M/n_1 \\ d\mid m_0}}|A_{m_0}|^2\Biggr)^{1/2}
          \Biggl(\,\sum_{\substack{m_0'\asymp M/n_1 \\ d\mid m_0'}}|B_{m_0'}|^2\Biggr)^{1/2} \\
  &\quad\ll k^\varepsilon\frac{P^2 L}{n_1^2}\left(1+\frac{M}{n_1d_0D}\right)
          \Biggl(\,\sum_{d\ll M/n_1}\sum_{\substack{m_0\asymp M/n_1 \\ d\mid m_0}}|A_{m_0}|^2\Biggr)^{1/2}
          \Biggl(\,\sum_{d\ll M/n_1}\sum_{\substack{m_0'\asymp M/n_1 \\ d\mid m_0'}}|B_{m_0'}|^2\Biggr)^{1/2} \\
  &\quad\ll k^\varepsilon \frac{P^2 L}{n_1^2}\left(1+\frac{M}{n_1d_0D}\right)\|A\|_2\|B\|_2.
\end{align*}
This completes the proof of Lemma~\ref{lem:bilinear-bound}.
\end{proof}

\subsection{The moment bound}
Fix \(n_1 \ll \min(P,\sqrt L)\) and \(\ell \mid n_1^\infty\) with \(n_1\ell \ll P\). By \eqref{eq:h-cutoff}, we restrict \eqref{eq:Omega-poisson} to \(|h| \ll \mathcal U\) up to a negligible error \(O(k^{-A})\). Splitting the sum into the terms \(h = 0\) and \(1 \le |h| \ll \mathcal U\), we write
\begin{equation*}
  \Omega_{n_1,\ell} = \Omega^0_{n_1,\ell} + \Omega^{\ne 0}_{n_1,\ell} + O(k^{-A}),
\end{equation*}
where \(\Omega^0_{n_1,\ell}\) and \(\Omega^{\ne 0}_{n_1,\ell}\) denote the contributions of \(h=0\) and \(1 \le |h| \ll \mathcal U\), respectively. Set
\begin{equation*}
  E_{n_1} \coloneqq \sum_{m_0 \asymp M/n_1} |\lambda_f(n_1 m_0)|^2.
\end{equation*}

\smallskip\noindent\textit{The zero frequency.}
When \(h=0\), the congruence \(h + q_0' \overline{m_0} - q_0 \overline{m_0'} \equiv 0 \pmod{q_0 q_0'}\) reduces to \(q_0'\overline{m_0} - q_0\overline{m_0'} \equiv 0 \pmod{q_0q_0'}\), which is equivalent to \(q_0 = q_0'\) (so \(q = q'\)) and \(m_0 \equiv m_0' \pmod{q_0}\). In this case, the phase \eqref{eq:Omega-poisson-phase} is
\begin{equation*}
  \psi(\xi) = \mathcal H(L\xi; m, q) - \mathcal H(L\xi; m', q).
\end{equation*}

(1) The off-diagonal case: \(m_0 \ne m_0'\).
Since \(m_0 \equiv m_0' \pmod{q_0}\), we have \(|m_0 - m_0'| \ge q_0\), and hence
\begin{equation*}
  |m - m'| = n_1|m_0 - m_0'| \ge n_1 q_0 = q \asymp P.
\end{equation*}
Write \(Z(\xi,m) \coloneqq k\,z(\Lambda(L\xi;m,q)/k)\). By \eqref{eq:action} and \eqref{eq:fw-derivative}, we have
\begin{equation*}
  \psi'(\xi) = \frac{Z(\xi,m) - Z(\xi,m')}{2\pi\xi},
  \qquad
  \frac{Z(\xi,m)^3}{k^2 - Z(\xi,m)^2} = \frac{2\pi L\xi}{mq}.
\end{equation*}
Take the logarithmic derivative of the second identity with respect to \(\xi\) and \(m\), respectively, we obtain
\begin{equation*}
  \xi\,\partial_\xi Z = -m\,\partial_m Z = \frac{Z(k^2 - Z^2)}{3k^2 - Z^2}.
\end{equation*}
Since \(Z \asymp D = o(k)\) (by \eqref{eq:twist-scale}) and \(m \asymp M\), we have \(-\partial_m Z \asymp D/M\). By the mean value theorem in \(m\), it follows that
\begin{equation*}
  |Z(\xi,m) - Z(\xi,m')| \asymp \frac{D|m - m'|}{M}.
\end{equation*}
Moreover, by induction on \(j \ge 1\) using \(\xi\,\partial_\xi Z = Z\cdot\frac{1 - Z^2/k^2}{3 - Z^2/k^2}\), we have \(\partial_\xi^{j-1}\bigl(\frac{Z}{2\pi\xi}\bigr) = \xi^{-j} Z F_j(Z^2/k^2)\) for a function \(F_j\) smooth near \(0\). Applying the mean value theorem in \(Z\) therefore yields
\begin{equation}\label{eq:zero-phase-derivatives}
  |\psi'(\xi)| \asymp \frac{D|m - m'|}{M},
  \qquad
  \psi^{(j)}(\xi) \ll_j \frac{D|m - m'|}{M} \quad (j \ge 2).
\end{equation}
In the range of Proposition~\ref{prop:main-range-estimate} (using \(P \le Q = \sqrt N\,k^{-5/14}\), \(N > k^{18/7}\), and \(X > k^{-1/7}\)), we have
\begin{equation*}
  \frac{H}{D}
  = \frac{P^2k^2Q}{N^2X}
  \le \frac{Q^3k^2}{N^2X}
  = \frac{k^{13/14}}{\sqrt N\,X}
  < k^{-3/14},
\end{equation*}
whence \(D|m - m'|/M \gg DP/M = D/H > k^{3/14}\).
Since the amplitude satisfies \(\partial_\xi^a\mathcal A \ll_a 1\) for all \(a \ge 0\), applying Lemma~\ref{lem:non-stationary-phase} with \eqref{eq:zero-phase-derivatives} shows that \(\mathcal I_{n_1}(0;m,m',q,q)\) is negligible, and hence the total contribution of all off-diagonal terms \(m_0 \ne m_0'\) to \(\Omega^0_{n_1,\ell}\) is \(O(k^{-A})\).

(2) The diagonal case: \(m_0 = m_0'\).
The phase \(\psi(\xi)\) vanishes identically, and \eqref{eq:poisson-integral} gives the trivial bound
\begin{equation*}
  \mathcal I_{n_1}(0;m,m,q,q) \ll \frac{L}{n_1^2}.
\end{equation*}
Since \(q = n_1\ell q_2 \sim P\), there are \(O(P/(n_1\ell))\) choices for \(q_2\), with \(qq' = q^2 \asymp P^2\). Summing over \(q_2\) and \(m_0 \asymp M/n_1\), we obtain
\begin{equation}\label{eq:zero-moment}
  \Omega^0_{n_1,\ell}
  \ll P^2 \cdot \frac{L}{n_1^2} \cdot \frac{P}{n_1\ell}\,E_{n_1} + k^{-A}
  = \frac{P^3 L}{n_1^3\ell}\,E_{n_1} + k^{-A}.
\end{equation}

\smallskip\noindent\textit{The nonzero frequencies.}
Partition the range \(1 \le |h| \ll \mathcal U\) into \(O(\log k)\) disjoint dyadic intervals \(|h| \sim U\), and let \(\Omega^{\ne 0}_{n_1,\ell}(U)\) denote the contribution of \(|h| \sim U\).

By Lemma~\ref{lem:h-reciprocal-condition-parametrization}, the terms in \(\Omega^{\ne 0}_{n_1,\ell}(U)\) are parametrized bijectively by triples \((h,a,b)\) with \(|h| \sim U\) satisfying \eqref{eq:abc-sizes} together with pairs \((m_0,m_0')\) satisfying \eqref{eq:affine-moduli}, \((q_2q_2',n_1)=1\), and \((m_0,q_0)=(m_0',q_0')=1\). Thus we may write
\begin{equation*}
  \Omega^{\ne 0}_{n_1,\ell}(U)
  = \sum_{(h,a,b)}\,\,
  \sumstar_{m_0, m_0'}
  qq'\,\lambda_f(n_1 m_0)\overline{\lambda_f(n_1 m_0')}\,\mathcal I_h(m_0, m_0'),
\end{equation*}
where \((h,a,b)\) runs over these triples and the star indicates the same summation conditions as in Lemma~\ref{lem:bilinear-bound}.
Applying Lemma~\ref{lem:bilinear-bound} to each triple \((h,a,b)\) with 
\begin{align*}
  A_{m_0} &= \lambda_f(n_1 m_0) \, \mathbf{1}_{m_0 \asymp M/n_1},\\
  B_{m_0'} &= \overline{\lambda_f(n_1 m_0')} \, \mathbf{1}_{m_0' \asymp M/n_1},
\end{align*}
(so \(\|A\|_2\|B\|_2 = E_{n_1}\)) and summing over the \(O(H^2 U^2/\ell)\) triples, we obtain
\begin{align*}
  \Omega^{\ne 0}_{n_1,\ell}(U)
  &\ll k^\varepsilon \frac{H^2 U^2}{\ell} \cdot \frac{P^2 L}{n_1^2}
       \left(1 + \frac{M}{n_1\ell H^2 U D}\right) E_{n_1} \\
  &= k^\varepsilon P^2 L E_{n_1}
     \left(\frac{H^2 U^2}{n_1^2\ell} + \frac{MU}{n_1^3\ell^2 D}\right).
\end{align*}
Summing over dyadic \(1 \le U \ll \mathcal U\) yields
\begin{equation}\label{eq:moment-bound}
  \Omega^{\ne 0}_{n_1,\ell}
  \ll k^\varepsilon P^2 L E_{n_1}
      \left(\frac{H^2 \mathcal U^2}{n_1^2\ell} + \frac{M\mathcal U}{n_1^3\ell^2 D}\right).
\end{equation}

\subsection{Completion of the main-range estimate}
For the sums over \(\ell \mid n_1^\infty\), we have
\begin{equation*}
  \sum_{\ell \mid n_1^\infty} \frac{1}{\ell}
  = \prod_{p \mid n_1} \!\left(1 - \frac{1}{p}\right)^{-1}
  = \frac{n_1}{\varphi(n_1)}
  \ll k^\varepsilon,
  \qquad
  \sum_{\ell \mid n_1^\infty} \frac{1}{\ell^2} \le \zeta(2),
\end{equation*}
and by \eqref{eq:RankinSelbergGL2},
\begin{equation*}
  \sum_{n_1} E_{n_1}
  = \sum_{n_1} \sum_{m_0 \asymp M/n_1} |\lambda_f(n_1 m_0)|^2
  \le \sum_{m \asymp M} \tau(m) |\lambda_f(m)|^2
  \ll k^\varepsilon M.
\end{equation*}
Thus, multiplying \eqref{eq:zero-moment} and \eqref{eq:moment-bound} by \(n_1^2\) and summing over \(\ell \mid n_1^\infty\) and \(n_1\), we obtain
\begin{align*}
  \sum_{n_1} \sum_{\ell \mid n_1^\infty} n_1^2 |\Omega^0_{n_1,\ell}|
  &\ll P^3 L \sum_{n_1} \frac{E_{n_1}}{n_1} \sum_{\ell \mid n_1^\infty} \frac{1}{\ell} + k^{-A}
   \ll k^\varepsilon P^3 L M, \\
  \sum_{n_1} \sum_{\ell \mid n_1^\infty} n_1^2 |\Omega^{\ne 0}_{n_1,\ell}|
  &\ll k^\varepsilon P^2 L \sum_{n_1} E_{n_1}
       \sum_{\ell \mid n_1^\infty} \left(\frac{H^2 \mathcal U^2}{\ell} + \frac{M\mathcal U}{n_1\ell^2 D}\right)
   \ll k^\varepsilon P^2 L M \left(H^2 \mathcal U^2 + \frac{M\mathcal U}{D}\right).
\end{align*}
Substituting these bounds together with \(0 \le \Omega_{n_1,\ell} \le |\Omega^0_{n_1,\ell}| + |\Omega^{\ne 0}_{n_1,\ell}| + O(k^{-A})\) into \eqref{eq:S-eta-Omega} yields
\begin{align*}
  \frac{\mathcal S_\eta(N;P,X)}{\sqrt N}
  &\ll k^\varepsilon \frac{Q\sqrt L}{NPX\sqrt M}
       \left(P^{3/2}\sqrt{LM} + P\sqrt{LM}\left(H\mathcal U + \sqrt{\frac{M\mathcal U}{D}}\right)\right) \\
  &= k^\varepsilon \frac{QL}{NX}
       \left(\sqrt P + H\mathcal U + \sqrt{\frac{M\mathcal U}{D}}\right).
\end{align*}
Recall that \(L = N^2 X^3/Q^3\), \(M = P^2 k^2/N\), \(H = P k^2/N\), \(D = NX/(PQ)\), and \(\mathcal U = PQ^2/(NX^2)\). Hence,
\begin{equation}\label{eq:zero-bound}
  \frac{QL}{NX}\sqrt P = \frac{N\sqrt P\,X^2}{Q^2},
\end{equation}
and
\begin{equation}\label{eq:new-bound}
  \frac{QL}{NX}\left(H\mathcal U + \sqrt{\frac{M\mathcal U}{D}}\right)
  = \frac{NX^2}{Q^2}\left(\frac{k^2 P^2 Q^2}{N^2 X^2} + \frac{k P^2 Q^{3/2}}{N^{3/2} X^{3/2}}\right)
  = \frac{k^2 P^2}{N} + \frac{k P^2 \sqrt X}{\sqrt{NQ}}.
\end{equation}
Note that the first term in \eqref{eq:new-bound} dominates the second term.

Combining \eqref{eq:zero-bound} and \eqref{eq:new-bound}, we finish the proof of Proposition~\ref{prop:main-range-estimate}.

\section{Estimates in the complementary ranges}\label{sec:complementary-ranges}
We now treat the dyadic blocks outside the main range \eqref{eq:main-range}.

\begin{proposition}\label{prop:complement-bound}
Suppose that \(\varepsilon > 0\) is sufficiently small, \(H > 0\) is fixed, and
\begin{equation*}
  k^{18/7} < N \le k^{3+\varepsilon}, \qquad
  Q = \sqrt N\,k^{-5/14}, \qquad
  1/2 < P \le Q, \qquad
  k^{-H} \le X \le k^\varepsilon,
\end{equation*}
with \(P \le Qk^{-1/14}\) or \(X \le k^{-1/7}\). Then
\begin{equation}\label{eq:complement-result}
  \frac{\mathcal S_\eta(N;P,X)}{\sqrt N}
  \ll k^\varepsilon\left(
    \frac{N}{Q^{3/2}}
    + \frac{kP^{7/4}X^{3/4}}{N^{1/4}Q^{3/4}}
    + \frac{N^{1/4}P^{5/4}X^{3/4}}{Q^{3/4}}\right).
\end{equation}
\end{proposition}

\begin{remark}
  With \(D = NX/(PQ)\), the first term in \eqref{eq:complement-result} suffices when \(D \le k^\varepsilon\) or \(D \ge k^{1-\varepsilon}\), while the remaining two terms arise from the nonzero Poisson frequencies in the range \(k^\varepsilon < D < k^{1-\varepsilon}\).
\end{remark}

We first determine the effective lengths of the two dual sums in \eqref{eq:S-eta-dyadic-block}. Put
\begin{equation*}
  A_1(y) \coloneqq V(y)\,e\!\left(-\frac{u N X \xi y}{qQ}\right),
  \qquad
  A_2(y) \coloneqq W(y)\,e\!\left(\frac{u N X \xi y}{qQ}\right).
\end{equation*}
By \eqref{eq:S-eta-Psi} and \eqref{eq:S-eta-G}, we have
\begin{align*}
  \Psi^{\pm_1}\!\left(\frac{n_1^2n_2}{q^3}\right)
  &= \frac{Nn_1^2n_2}{2\pi i q^3}\int_{(1)}
    \left(\frac{\pi^3 Nn_1^2n_2}{q^3}\right)^{-s}
    \gamma^{\pm_1}(s) \widetilde A_1(1-s)\,\mathrm ds,\\
  G^{\pm_2}\!\left(\frac{m}{q^2}\right)
  &= \frac{\epsilon_f^{(1 \mp_2 1)/2}}{4\pi^2 i}\int_{(1)}
    \left(\frac{\pi^2 Nm}{q^2}\right)^{-s}
    \gamma_f^{\mp_2}(s) \widetilde A_2(-s)\,\mathrm ds.
\end{align*}
Since \(q \asymp P\) and \(\xi \asymp 1\), the frequency \(NX\xi/(qQ)\) is of size \(D\), so \(A_i^{(j)}(y) \ll_j (1+D)^j\) for \(i = 1, 2\). Repeated integration by parts therefore gives, for every \(c \in \mathbb R\) and \(J \ge 0\),
\begin{equation*}
  \widetilde A_i(c+i\tau)
  = \int_0^\infty A_i(y)y^{c+i\tau}\frac{\mathrm dy}y
  \ll_{c,J}\left(1+\frac{|\tau|}{1+D}\right)^{-J}.
\end{equation*}
We may shift both contours of \(\Psi^\pm\) and \(G^\pm\) to \(\Re s = \sigma \ge 1\) without crossing
any poles. By Stirling's formula,
\begin{align*}
  \gamma^{\pm_1}(\sigma+i\tau)
  &\ll_\sigma (1+|\tau|)^{3\sigma-3/2},\\
  \gamma_f^{\mp_2}(\sigma+i\tau)
  &\ll_\sigma
    \bigl((1+|\tau+k|)(1+|\tau-k|)\bigr)^{\sigma+1/2}.
\end{align*}
Hence, we obtain
\begin{align*}
  \Psi^{\pm_1}\!\left(\frac{n_1^2n_2}{q^3}\right)
  &\ll_\sigma \left(\frac{Nn_1^2n_2}{q^3}\right)^{1-\sigma}
       (1+D)^{3\sigma-1/2}, \notag \\
  G^{\pm_2}\!\left(\frac{m}{q^2}\right)
  &\ll_\sigma \left(\frac{Nm}{q^2}\right)^{-\sigma}
       (1+k+D)^{2\sigma+1}(1+D).
\end{align*}
Taking \(\sigma\) sufficiently large, we may restrict
the dual sums in \eqref{eq:S-eta-dyadic-block} to
\begin{equation}\label{eq:complement-dual-cutoffs}
  n_1^2n_2\ll k^\varepsilon\frac{P^3}{N}(1+D)^3,
  \qquad
  m\ll k^\varepsilon\frac{P^2}{N}(k^2+D^2).
\end{equation}

\subsection{The range \(D\le k^\varepsilon\)}
Suppose that \(D \le k^\varepsilon\). Then \eqref{eq:complement-dual-cutoffs} gives \(n_1^2n_2 \ll k^\varepsilon P^3/N\) and \(m \ll k^\varepsilon P^2k^2/N\). Shifting the contours in \(\Psi^{\pm_1}\) and \(G^{\pm_2}\) to \(\Re(s) = 1/2\) (which crosses no poles since \(|\Re(\alpha_j)| \le 5/14 < 1/2\)) and \(\Re(s) = -1/2\) (where \(|\gamma_f^{\mp_2}(-1/2+i\tau)| \ll 1\)), respectively, we obtain
\begin{align*}
  \Psi^{\pm_1}\!\left(\frac{n_1^2n_2}{q^3}\right)
  &\ll \left(\frac{Nn_1^2n_2}{q^3}\right)^{1/2}(1+D)\ll k^\varepsilon,\\
  G^{\pm_2}\!\left(\frac{m}{q^2}\right)
  &\ll \left(\frac{Nm}{q^2}\right)^{1/2}(1+D)\ll k^{1+\varepsilon}.
\end{align*}
Substituting these bounds together with \(|\mathcal C_{n_1}^{\pm_1,\pm_2}(n_2,m;q)| \le q\), \eqref{eq:g-derivatives}, \eqref{eq:sum-GL2-div}, and \eqref{eq:sum-GL3-div} into \eqref{eq:S-eta-dyadic-block}, we deduce that
\begin{align*}
  \frac{\mathcal S_\eta(N;P,X)}{\sqrt N}
  &\ll k^{1+\varepsilon}\frac{X}{Q\sqrt N}
       \sum_{q\sim P} q^2
       \sum_{n_1\mid q} \frac{1}{n_1}
       \left(\sum_{n_2 \le k^{c_1}}\frac{|\lambda_\pi(n_2,n_1)|}{n_2}\right)
       \left(\sum_{m \le k^{c_2}}\frac{|\lambda_f(m)|}{m}\right) \\
  &\ll k^{1+\varepsilon} \frac{P^3X}{Q\sqrt N}
   \ll k^{1+\varepsilon} \frac{Q^4}{N^{3/2}}
   \ll k^\varepsilon \frac{N}{Q^{3/2}},
\end{align*}
where \(c_1, c_2 > 0\) are some fixed constants.
Here we used \(X = DPQ/N \le k^\varepsilon Q^2/N\) and \(P \le Q\).

\subsection{Poisson summation for \(D > k^\varepsilon\)}
Suppose now that \(D>k^\varepsilon\). By Lemma~\ref{lem:GL3-Kernel} with
\(Y = N X \xi / (qQ) \asymp D \gg k^\varepsilon\), the transform \(\Psi^{\pm_1}(n_1^2 n_2/q^3)\) is negligible unless \(\pm_1 = u\) and
\begin{equation*}
  \frac{Nn_1^2n_2}{q^3}
  \asymp \left(\frac{NX\xi}{qQ}\right)^3
  \quad\Longrightarrow\quad
  n_1^2n_2\asymp\frac{N^2X^3}{Q^3}=L.
\end{equation*}
Fix \(u,\pm_2\) and a dyadic block \(m\asymp M\) in
\eqref{eq:complement-dual-cutoffs}.
Since there are \(O(\log k)\) choices of \(M\), we continue to write \(\mathcal S_\eta(N;P,X)\) for the contribution of this block.

Write \(q=n_1\ell q_2\) with \(\ell\mid n_1^\infty\)
and \((q_2,n_1)=1\). 
Using \eqref{eq:I} and \eqref{eq:cubic-test}, and applying Cauchy's inequality to  \eqref{eq:S-eta-dyadic-block} exactly as in Section~\ref{sec:Cauchy}, we obtain
\begin{equation}\label{eq:complement-cauchy}
  \frac{\mathcal S_\eta(N;P,X)}{\sqrt N}
  \ll k^\varepsilon\frac{\sqrt X}{P\sqrt{QM}}
  \left(\sum_{n_1}\sum_{\ell\mid n_1^\infty}
      n_1^2\Omega_{n_1,\ell}\right)^{1/2},
\end{equation}
where \(n_1\ll\min(P,\sqrt L)\), \(n_1\ell\ll P\), and
\begin{equation*}
  \Omega_{n_1,\ell}
  = \sum_{n_2\ge1}W_0\!\left(\frac{n_1^2n_2}{L}\right)
    \left|
      \sum_{\substack{q=n_1\ell q_2\sim P\\q\le Q,\ (q_2,n_1)=1}}
      \sum_{m\asymp M}\lambda_f(m)\,\mathcal C_{n_1}^{u,\pm_2}(n_2,m;q)
        \mathscr K\!\left(\frac{n_1^2n_2}{L};\frac{m}{M},\frac{q}{P}\right)
    \right|^2.
\end{equation*}
Here \(W_0 \in C_c^\infty((0,\infty))\) is a nonnegative smooth cutoff equal to \(1\) on the support \(v \asymp 1\), and
\begin{align*}
  \mathscr K\!\left(\frac{n_1^2n_2}{L};\frac{m}{M},\frac{q}{P}\right)
  &= \epsilon_f^{(1\mp_2 1)/2}\,
  \!
  \frac{LP\sqrt{NM}}{n_1^2n_2q^2}
  \!
  \int_0^\infty
     \!\!
     a\!\left(\frac{n_1^2n_2}{L},v,\frac qP\right)
       \!e\!\left(3uB v^{1/3}\right)
       \!
       J_f^{\pm_2}\!\left(\frac{4\pi\sqrt{Nmv}}q\right)\,\!\mathrm dv \\
  &= \frac{L}{n_1^2n_2}\,\frac{P}{\sqrt{NM}}\,\frac{M}{m}\,
  G^{\pm_2}[g_u]\!\left(\frac m{q^2}\right),
\end{align*}
where \(B=(Nn_1^2n_2)^{1/3}/q\asymp D\) and
\begin{equation*}
  g_u(y) \coloneqq
  a\!\left(\frac{n_1^2n_2}{L},\frac yN,\frac qP\right)
  e\!\left(3uB\left(\frac yN\right)^{1/3}\right).
\end{equation*}

Expanding the square in \(\Omega_{n_1,\ell}\), write \(q'=n_1\ell q_2'\) with \(\ell \mid n_1^\infty\) and \((q_2',n_1)=1\) and set
\begin{equation*}
  m = n_1m_0, \qquad
  m' = n_1m_0', \qquad
  q_0 = \frac{q}{n_1} = \ell q_2, \qquad
  q_0' = \frac{q'}{n_1} = \ell q_2'.
\end{equation*}
By Proposition~\ref{prop:S-eta-completion}, only terms with \((m_0,q_0) = (m_0',q_0')=1\) contribute.
Applying Poisson summation in \(n_2\) modulo
\(q_0q_0'/\ell\) as in \eqref{eq:Omega-poisson}, we obtain
\begin{equation}\label{eq:Omega-poisson-remaing-range}
\begin{aligned}
  \Omega_{n_1,\ell}
  ={}&\sum_{\substack{q=n_1 \ell q_2,q'=n_1\ell q_2'\sim P\\ q,q'\le Q,\ (q_2q_2',n_1)=1}}
       qq'\!\!\sum_{\substack{m_0,m_0'\asymp M/n_1\\
                (m_0,q_0)=(m_0',q_0')=1}}
       \lambda_f(n_1m_0)\overline{\lambda_f(n_1m_0')}\\
  &\qquad\times
       \sum_{\substack{h\in\ell\mathbb Z\\
       h+\sigma(q_0'\overline{m_0}-q_0\overline{m_0'})\equiv0\bmod{q_0q_0'}}}
       \mathcal I_{n_1}(h;m,m',q,q'),
\end{aligned}
\end{equation}
where the inverses are taken modulo \(q_0\) and \(q_0'\), respectively, \(\sigma \coloneqq u(\mp_2)\) and
\begin{equation}\label{eq:poisson-integral-remaining-range}
  \mathcal I_{n_1}(h;m,m',q,q')
  \coloneqq
  \frac{L}{n_1^2}\int_0^\infty W_0(\xi)
  \mathscr K\!\left(\xi;\frac mM,\frac qP\right)
  \overline{\mathscr K\!\left(\xi;\frac{m'}M,\frac{q'}P\right)}\,
  e\!\left(-\frac{hL\xi}{qq'}\right)\,\mathrm d\xi.
\end{equation}
Note that \(B_\xi=(NL\xi)^{1/3}/q\) is the value of \(B\) in the first kernel.

Decompose \(\Omega_{n_1,\ell} = \Omega^0_{n_1,\ell} + \Omega^{\ne0}_{n_1,\ell}\) according as \(h = 0\) or \(h \ne 0\) in \eqref{eq:Omega-poisson-remaing-range}. Since \(0 \le \Omega_{n_1,\ell} \le |\Omega^0_{n_1,\ell}| + |\Omega^{\ne0}_{n_1,\ell}|\), it follows from \eqref{eq:complement-cauchy} that
\begin{equation*}
  \frac{\mathcal S_\eta(N;P,X)}{\sqrt N}
  \ll k^\varepsilon\frac{\sqrt X}{P\sqrt{QM}}
  \left(\sum_{n_1}\sum_{\ell\mid n_1^\infty}
      n_1^2\,|\Omega_{n_1,\ell}^0|\right)^{1/2}
  \!\!\!
  + k^\varepsilon\frac{\sqrt X}{P\sqrt{QM}}
  \left(\sum_{n_1}\sum_{\ell\mid n_1^\infty}
      n_1^2\,|\Omega_{n_1,\ell}^{\ne0}|\right)^{1/2}
  \!\!\!
  \eqqcolon \mathcal E_0 + \mathcal E_{\ne0},
\end{equation*}
say.

\subsection{The zero frequency}
For \(h=0\), the congruence condition \(q_0'\overline{m_0}-q_0\overline{m_0'} \equiv0 \pmod{q_0q_0'}\) in \eqref{eq:Omega-poisson-remaing-range} is equivalent to \(q_0 = q_0', m_0 \equiv m_0'\pmod{q_0}\), that is,
\begin{equation*}
  q = q', \qquad m \equiv m'\pmod{q}.
\end{equation*}

\medskip\noindent\textit{The range \(k^\varepsilon<D<k^{1-\varepsilon}\)}.
By Lemma~\ref{lem:GL2-Kernel-Asymp}(ii),
only \(G^-[g_u]\) contributes, and it is negligible unless \(Nm/q^2\asymp k^2\), i.e.\ \(m \asymp M = P^2k^2/N\).
By
\eqref{eq:GL2-output} we may write
\begin{equation}\label{eq:complement-oscillatory-kernel}
  \mathscr K\!\left(\xi;\frac mM,\frac qP\right)
  =\widetilde a_2\!\left(\xi;\frac mM,\frac qP\right)
    e\!\left(\mathcal H_u(L\xi;m,q)\right),
\end{equation}
where
\begin{equation*}
  \widetilde a_2\left(\xi;\frac{m}{M},\frac{q}{P}\right)
  \coloneqq \frac{1}{\xi} \frac{P\sqrt{M}}{q\sqrt{m}}a_2\left(\xi,\frac{q}{P},\frac{m}{M}\right)
\end{equation*}
has uniformly bounded derivatives of all orders on its support. Thus,
\begin{equation*}
  \mathcal I_{n_1}(0;m,m',q,q)
  =\frac{L}{n_1^2}\int_0^\infty W_0(\xi)\,
    \widetilde a_2\!\left(\xi;\frac mM,\frac qP\right)
    \overline{\widetilde a_2\!\left(\xi;\frac{m'}M,\frac qP\right)}
    e(\psi(\xi))\,\mathrm d\xi,
\end{equation*}
where \(\psi(\xi)=\mathcal H_u(L\xi;m,q)-\mathcal H_u(L\xi;m',q)\).
The parameter \(\Lambda(L\xi;m,q)\) in \eqref{eq:action} satisfies
\begin{equation*}
  \Lambda(L\xi;m,q) = \left(\frac{2\pi k^2 L\xi}{mq}\right)^{1/3}
  \asymp \left(\frac{NL}{P^3}\right)^{1/3} \asymp \frac{NX}{PQ} \asymp D = o(k).
\end{equation*}
Hence, as in \eqref{eq:zero-phase-derivatives}, we have
\begin{equation*}
  |\psi'(\xi)|\asymp\frac{D|m-m'|}{M},\qquad
  |\psi^{(j)}(\xi)|\ll_j\frac{D|m-m'|}{M}\quad(j\ge2).
\end{equation*}
By Lemma~\ref{lem:non-stationary-phase}, we may restrict \(|m-m'|\ll k^\varepsilon M/D\). Since \(m' \equiv m \pmod{q}\) and \(q \asymp P\), this leaves \(O(1 + k^\varepsilon M/(DP))\) choices of \(m'\) for each fixed \(m\) and \(q\).

Using the trivial bound \(\mathcal I_{n_1}(0;m,m',q,q) \ll L/n_1^2\), the inequality \(2|\lambda_f(n_1m_0)\overline{\lambda_f(n_1m_0')}| \le |\lambda_f(n_1m_0)|^2 + |\lambda_f(n_1m_0')|^2\), and \eqref{eq:RankinSelbergGL2} in the form
\begin{equation*}
  \sum_{m_0\asymp M/n_1} |\lambda_f(n_1m_0)|^2
  \le \sum_{m\asymp M} |\lambda_f(m)|^2
  \ll k^\varepsilon M,
\end{equation*}
we obtain from \eqref{eq:Omega-poisson-remaing-range} that
\begin{equation}\label{eq:complement-zero-count}
  \Omega^0_{n_1,\ell}
  \ll \frac{P}{n_1\ell}\cdot P^2\cdot k^\varepsilon M
      \left(1 + k^\varepsilon\frac{M}{DP}\right)\frac{L}{n_1^2}
  \ll k^\varepsilon \frac{P^3LM}{n_1^3\ell}
      \left(1 + \frac{M}{DP}\right).
\end{equation}
Therefore,
\begin{align*}
  \mathcal E_0
  &\ll k^\varepsilon \frac{\sqrt{X}}{P\sqrt{QM}}
  \left(\sum_{n_1} \sum_{\ell \mid n_1^\infty} \frac{P^3LM}{n_1\ell}
       \left(1+\frac M{DP}\right)\right)^{1/2} \\
  &\ll k^\varepsilon \sqrt{\frac{XPL}{Q}} \left(1+\sqrt{\frac M{DP}}\right)
   \ll k^\varepsilon\frac{N}{Q^{3/2}}.
\end{align*}
Here we used \(\sum_{n_1\ell\ll P}(n_1\ell)^{-1} \ll \log^2(2P)\) and \(L = N^2X^3/Q^3\).

\medskip\noindent\textit{The range \(D\ge k^{1-\varepsilon}\)}.
From \(D = NX/(PQ) \ge k^{1-\varepsilon}\), \(X \le k^\varepsilon\), and \eqref{eq:complement-dual-cutoffs}, we have
\begin{equation}\label{eq:independent-M}
  P\ll k^\varepsilon \frac{N}{Qk},
  \qquad
  M\ll k^\varepsilon \left(\frac{P^2k^2}{N}+\frac{NX^2}{Q^2}\right)
   \ll k^\varepsilon \frac{N}{Q^2}.
\end{equation}
By Lemma~\ref{lem:GL2-Kernel-Asymp}(i),
\begin{equation}\label{eq:large-D-transform}
  \mathscr K\!\left(\xi;\frac mM,\frac qP\right)=D^{-1/2}
  \int_{u\tau\asymp D}
  \left(\frac{L\xi}{mq}\right)^{i\tau}
  \widetilde a\!\left(\xi,\frac{u\tau}{D};\frac mM,\frac qP\right)
  w(\tau)\,\mathrm d\tau,
\end{equation}
where
\begin{equation*}
  \widetilde a\!\left(\xi,\frac{u\tau}{D};\frac mM,\frac qP\right)
  \coloneqq
  \frac{P}{\xi q}\left(\frac{M}{m}\right)^{1/2}
    \left(\frac{D}{B_\xi}\right)^{1/2}
    W_1\!\left(\frac{u\tau}{B_\xi};B_\xi\right),
\end{equation*}
and \(W_1\) and \(w(\tau) \coloneqq w^{\pm_2}(\tau) \ll 1\) are as in \eqref{eq:G-Tu-asymp}.
Here we used \(B_\xi = D(P/q)\xi^{1/3}\) and \(B_\xi^3/(Nm/q^2) = L\xi/(mq)\). Since \(W_1(v; B)\) is \(1\)-inert in \((v, B)\), the weight \(\widetilde a\) has uniformly bounded derivatives in \(\xi\) of all orders on its support.

For fixed \(m,q\), write
\(a_\tau(\xi) \coloneqq \widetilde a(\xi,u\tau/D;m/M,q/P)\).
Then
\begin{equation*}
  \int_0^\infty W_0(\xi)
    \left|\mathscr K\!\left(\xi;\frac mM,\frac qP\right)\right|^2\,\mathrm d\xi
  =\frac1D\iint_{u\tau,\,u\tau'\asymp D}
    \left(\frac L{mq}\right)^{i(\tau-\tau')}
    w(\tau)\overline{w(\tau')}\,J(\tau,\tau')\,\mathrm d\tau\,\mathrm d\tau',
\end{equation*}
where
\begin{equation*}
  J(\tau,\tau')
  \coloneqq
  \int_0^\infty W_0(\xi)a_\tau(\xi)\overline{a_{\tau'}(\xi)}\,\xi^{i(\tau-\tau')}\,\mathrm d\xi.
\end{equation*}
Integrating by parts twice in \(\xi\), we get \(J(\tau,\tau') \ll (1+|\tau-\tau'|)^{-2}\).
Since \(w(\tau) \ll 1\), it follows that
\begin{equation}\label{eq:complement-kernel-square}
  \int_0^\infty W_0(\xi)\left|\mathscr K\!\left(\xi;\frac mM,\frac qP\right)\right|^2
       \,\mathrm d\xi
  \ll \frac1D\iint_{u\tau,\,u\tau'\asymp D}
       \frac{\mathrm d\tau'\,\mathrm d\tau}{(1+|\tau-\tau'|)^2}
  \ll \frac1D\int_{u\tau\asymp D}\mathrm d\tau\ll1.
\end{equation}
Hence, by Cauchy's inequality, we obtain
\begin{align*}
  |\mathcal I_{n_1}(0;m,m',q,q)|
  &\le \frac{L}{n_1^2}
    \left(\int_0^\infty W_0(\xi)\left|\mathscr K\!\left(\xi;\frac{m}{M},\frac{q}{P}\right)\right|^2 \mathrm d\xi\right)^{1/2}
    \left(\int_0^\infty W_0(\xi)\left|\mathscr K\!\left(\xi;\frac{m'}{M},\frac{q}{P}\right)\right|^2 \mathrm d\xi\right)^{1/2} \\
  &\ll \frac{L}{n_1^2}.
\end{align*}
Since \(m'\asymp M\) and \(m'\equiv m\pmod q\), there are \(O(1+M/P)\) choices of \(m'\).
Thus,
\begin{equation*}
  \Omega^0_{n_1,\ell}
  \ll
  k^\varepsilon 
  \frac{LP^3M}{n_1^3\ell}\left(1+\frac MP\right),
\end{equation*}
and therefore
\begin{equation*}
  \mathcal E_0\ll k^\varepsilon\frac{NX^2}{Q^2}\sqrt{P+M}
             \ll k^\varepsilon\frac{N}{Q^{3/2}},
\end{equation*}
since \(P \le Q\), \(X \le k^\varepsilon\), and \eqref{eq:independent-M} gives \(M \ll k^\varepsilon N/Q^2 = k^\varepsilon(k^{15/14}/\sqrt N)Q \ll k^\varepsilon Q\) (as \(N > k^{18/7}\)).

\subsection{The nonzero frequencies}
Write \(h=\ell r\) with \(r\ne0\).
Reducing the congruence \(h + \sigma(q_0'\overline{m_0}-q_0\overline{m_0'}) \equiv 0 \pmod{q_0q_0'}\)
in \eqref{eq:Omega-poisson-remaing-range} modulo
\(q_2\) and \(q_2'\) respectively and dividing by \(\ell\), we obtain
\begin{equation*}
  q_2'\equiv-\sigma r m_0\pmod{q_2},\qquad
  \sigma r m_0'\equiv q_2\pmod{q_2'}.
\end{equation*}

We now first count the number of triples \((q_2,q_2',m_0')\) for fixed \(m_0\) and \(r\).
For each \(q_2 \asymp P/(n_1\ell)\), the first congruence \(q_2'\equiv-\sigma r m_0 \pmod{q_2}\) leaves \(O(1)\) choices of \(q_2'\), since \(q_2' \asymp q_2\). Because \((m_0, q_2) = (m_0', q_2') = 1\), the two congruences imply \((r, q_2) = (q_2, q_2') = (r, q_2')\).
Thus
\begin{equation*}
  \sigma\frac{r}{(r,q_2)}\,m_0'\equiv\frac{q_2}{(r,q_2)}
  \left(\bmod{\frac{q_2'}{(r,q_2)}}\right),
\end{equation*}
which determines \(m_0'\) uniquely modulo \(q_2'/(r,q_2)\). Since \(m_0'\asymp M/n_1\), it follows that
\begin{align}\label{eq:complement-nonzero-count}
  \#\{(q_2,q_2',m_0')\}
  &\ll \sum_{q_2\asymp P/(n_1\ell)}
       \left(1+\frac{M/n_1}{q_2'/(r,q_2)}\right) \notag\\
  &\ll \sum_{q_2\asymp P/(n_1\ell)}
       \left(1+\frac{M \ell}{P}(r,q_2)\right)
  \ll \frac P{n_1\ell}+\frac M{n_1}\tau(|r|).
\end{align}
Here we used \(\sum_{q_2\asymp P/(n_1\ell)}(r,q_2)
\ll (P/(n_1\ell))\tau(|r|)\).

\medskip\noindent\textit{The range \(k^\varepsilon<D<k^{1-\varepsilon}\)}.
By \eqref{eq:complement-oscillatory-kernel}, we have
\begin{equation*}
  \mathcal I_{n_1}(h;m,m',q,q')
  =\frac{L}{n_1^2}\int_0^\infty W_0(\xi)\,
    \widetilde a_2\!\left(\xi;\frac mM,\frac qP\right)
    \overline{\widetilde a_2\!\left(\xi;\frac{m'}M,\frac{q'}P\right)}
    e(\psi(\xi))\,\mathrm d\xi,
\end{equation*}
where \(\psi(\xi)=\mathcal H_u(L\xi;m,q)-\mathcal H_u(L\xi;m',q')-hL\xi/(qq')\).
Put \(\lambda \coloneqq \Lambda(L;m,q)\) and \(\lambda' \coloneqq \Lambda(L;m',q')\), so that \(\lambda, \lambda' \asymp D = o(k)\).
By \eqref{eq:action}, \eqref{eq:fw-derivative}, and the identity \(\partial_\xi\bigl(Z/(2\pi\xi)\bigr) = -Z/\bigl(3\pi\xi^2(1 - Z^2/(3k^2))\bigr)\), the mean value theorem gives
\begin{equation*}
  \psi'(\xi)=-\frac{hL}{qq'}+O(|\lambda-\lambda'|),\qquad
  |\psi''(\xi)|\asymp|\lambda-\lambda'|.
\end{equation*}
This implies
\begin{equation}\label{eq:complement-intermediate-integral}
  \mathcal I_{n_1}(h;m,m',q,q')
  \ll \frac L{n_1^2}\min\!\left\{1,\left(\frac{|h|L}{qq'}\right)^{-1/2}\right\}.
\end{equation}
Indeed, the bound \(\mathcal I_{n_1}(h;m,m',q,q') \ll L/n_1^2\) is trivial, so we may assume that \(|h|L/(qq') > 1\).
If \(|h|L/(qq')\ll|\lambda-\lambda'|\), then \(|\psi''(\xi)| \gg |h|L/(qq')\), then \(\mathcal I_{n_1}(h;m,m',q,q') \ll (L/n_1^2) \left(|h|L/qq'\right)^{-1/2}\). 
If \(|h|L/(qq')\gg|\lambda-\lambda'|\), then \(|\psi'(\xi)|\asymp |h|L/(qq')\), which gives \(\mathcal I_{n_1}(h;m,m',q,q') \ll (L/n_1^2) \left(|h|L/qq'\right)^{-1}\). 
In either case, we have \(\mathcal I_{n_1}(h;m,m',q,q') \ll (L/n_1^2) \left(|h|L/qq'\right)^{-1/2}\).

Since \(\lambda,\lambda'\asymp D\), we also may restrict
\(0<|h|\ll k^\varepsilon\mathcal U\) by integration by parts, where \(\mathcal U=DP^2/L\). Summing over \(h = \ell r\), we have
\begin{equation*}
  \sum_{\substack{h\in\ell\mathbb Z\\0<|h|\ll k^\varepsilon\mathcal U}}
       \left(\frac{|h|L}{P^2}\right)^{-1/2}
  \ll \frac{P}{\sqrt{\ell L}}
       \sum_{1\le r\ll k^\varepsilon\mathcal U/\ell}r^{-1/2}
  \ll k^\varepsilon\frac{P^2\sqrt D}{\ell L}.
\end{equation*}
Insert \eqref{eq:complement-nonzero-count} and \eqref{eq:complement-intermediate-integral}
into \eqref{eq:Omega-poisson-remaing-range}, using \(\tau(|r|)\ll k^\varepsilon\),
we obtain
\begin{equation*}
  \Omega^{\ne0}_{n_1,\ell}
  \ll k^\varepsilon \left(\frac P{n_1\ell}+\frac M{n_1}\right) P^2M
       \frac L{n_1^2}\frac{P^2\sqrt D}{\ell L}
  \ll k^\varepsilon\frac{P^4M(P+M)\sqrt D}{n_1^3\ell}.
\end{equation*}
Here we used \(2|\lambda_f(n_1m_0)\overline{\lambda_f(n_1m_0')}| \le |\lambda_f(n_1m_0)|^2+|\lambda_f(n_1m_0')|^2\), and
\begin{equation*}
  \sum_{m_0\asymp M/n_1}|\lambda_f(n_1m_0)|^2
  \le \sum_{m\asymp M}|\lambda_f(m)|^2\ll k^\varepsilon M.
\end{equation*}
Therefore, since \(M\asymp P^2k^2/N\), \(D=NX/(PQ)\) and
\(\sum_{n_1\ell\ll P}(n_1\ell)^{-1}\ll\log^2(2P)\),
\begin{align*}
  \mathcal E_{\ne0}
  &\ll k^\varepsilon\frac{\sqrt X}{P\sqrt{QM}}
    \left(\sum_{n_1}\sum_{\ell\mid n_1^\infty}
      \frac{P^4M(P+M)\sqrt D}{n_1\ell}\right)^{1/2}\\
  &\ll k^\varepsilon P\sqrt{\frac{X(P+M)}{Q}}\,D^{1/4}
   \ll k^\varepsilon\left(\frac{kP^{7/4}X^{3/4}}{N^{1/4}Q^{3/4}}
       +\frac{N^{1/4}P^{5/4}X^{3/4}}{Q^{3/4}}\right).
\end{align*}

\medskip\noindent\textit{The range \(D\ge k^{1-\varepsilon}\)}.
Applying Cauchy's inequality in
\eqref{eq:poisson-integral-remaining-range} together with \eqref{eq:complement-kernel-square}, we have
\begin{equation*}
  \mathcal I_{n_1}(h;m,m',q,q') \ll \frac L{n_1^2}.
\end{equation*}
Substituting \eqref{eq:large-D-transform}
for both kernels in \eqref{eq:poisson-integral-remaining-range}, we have
\begin{align*}
  \mathcal I_{n_1}(h;m,m',q,q')
  &=\frac{L}{Dn_1^2}\iint_{u\tau,\,u\tau'\asymp D}
    \left(\frac{L}{mq}\right)^{i\tau}
    \left(\frac{L}{m'q'}\right)^{-i\tau'}
    w(\tau)\overline{w(\tau')}\\
  &\quad\times\int_0^\infty W_0(\xi)
    \widetilde a\!\left(\xi,\frac{u\tau}{D};\frac mM,\frac qP\right)
    \overline{\widetilde a\!\left(\xi,\frac{u\tau'}{D};\frac{m'}M,\frac{q'}P\right)}\\
  &\qquad\qquad\times
    e\!\left(\frac{\tau-\tau'}{2\pi}\log\xi-\frac{hL\xi}{qq'}\right)
    \,\mathrm d\xi\,\mathrm d\tau'\,\mathrm d\tau.
\end{align*}
Write temporarily
\begin{equation*}
  \phi(\xi) = \frac{\tau-\tau'}{2\pi}\log\xi-\frac{hL\xi}{qq'}.
\end{equation*}
Then
\begin{equation*}
  \phi'(\xi) = \frac{\tau-\tau'}{2\pi\xi}-\frac{hL}{qq'}.
\end{equation*}
Since \(|\tau - \tau'| \ll D\), whenever \(|h|L/(qq') \gg D\) we have \(|\phi'(\xi)| \asymp |h|L/(qq')\) and \(\phi^{(j)}(\xi) \ll_j D\) for \(j \ge 2\). Applying Lemma~\ref{lem:non-stationary-phase} to the \(\xi\)-integral and integrating over \(\tau, \tau'\) yields 
\begin{equation*}
  \mathcal I_{n_1}(h;m,m',q,q')
  \ll_A \frac{LD}{n_1^2}\left(\frac{|h|L}{qq'}\right)^{-A}.
\end{equation*}
Thus we may restrict \(0<|h|\ll k^\varepsilon DP^2/L\).
By \eqref{eq:Omega-poisson-remaing-range} and \eqref{eq:complement-nonzero-count}, we have
\begin{equation*}
  \Omega^{\ne0}_{n_1,\ell}
  \ll k^\varepsilon \left(\frac P{n_1\ell}+\frac M{n_1}\right)P^2M
       \frac L{n_1^2}\frac{DP^2}{\ell L}
  \ll k^\varepsilon\frac{P^4M(P+M)D}{n_1^3\ell}.
\end{equation*}
Therefore,
\begin{align*}
  \mathcal E_{\ne0}
  &\ll k^\varepsilon\frac{\sqrt X}{P\sqrt{QM}}
    \left(\sum_{n_1}\sum_{\ell\mid n_1^\infty}
      \frac{P^4M(P+M)D}{n_1\ell}\right)^{1/2}\\
  &\ll k^\varepsilon P\sqrt{\frac{X(P+M)D}{Q}}
  \ll k^\varepsilon\frac{N}{Q^{3/2}}.
\end{align*}
Here we used \eqref{eq:independent-M}, which gives
\(PM\ll k^\varepsilon N/Q\), and
\(P^2\ll k^\varepsilon N/Q\).

Combining the bounds for \(\mathcal E_0\) and \(\mathcal E_{\ne0}\) and summing over the \(O(\log k)\) dyadic blocks in \(M\) yields \eqref{eq:complement-result}.
This completes the proof of Proposition~\ref{prop:complement-bound}.

\section{Proof of Theorem~\ref{thm:main-theorem}}\label{sec:ProofofmainThm}
By the approximate functional equation (Lemma~\ref{lem:the-approximate-functional-equation}), it suffices to show that
\begin{equation*}
  \frac{S(N)}{\sqrt N} \ll k^{9/7+\varepsilon}
\end{equation*}
uniformly for all dyadic \(N \le k^{3+\varepsilon}\).

\medskip
\noindent\textbf{The range \(N \le k^{18/7}\).}
By the trivial bound \(S(N) \ll k^{\varepsilon} N\) (see \eqref{eq:S-trivial}), we have
\begin{equation*}
  \frac{S(N)}{\sqrt N}
  \ll k^{\varepsilon}\sqrt N
  \le k^{9/7+\varepsilon}.
\end{equation*}

\medskip
\noindent\textbf{The range \(k^{18/7} < N \le k^{3+\varepsilon}\).}
Take \(Q=\sqrt N\,k^{-5/14}\).
Applying Lemma~\ref{lem:remove-eta} and \eqref{eq:S-eta-dyadic-estimate}, we obtain
\begin{equation*}
  \frac{S(N)}{\sqrt N}
  \ll k^\varepsilon \sup_{k^{-H} \le X \le k^\varepsilon}
      \sup_{1/2 < P \le Q} \frac{|\mathcal S_\eta(N;P,X)|}{\sqrt N}
      + k^{5/14+\varepsilon}.
\end{equation*}
It therefore suffices to bound \(|\mathcal S_\eta(N;P,X)|/\sqrt N\) for \(1/2 < P \le Q\) and \(k^{-H} \le X \le k^\varepsilon\), which we do by splitting into two ranges.

\medskip\noindent\textit{The main range.}
Suppose that \(Qk^{-1/14} < P\le Q\) and \(k^{-1/7} < X \le k^{\varepsilon}\).
By Proposition~\ref{prop:main-range-estimate}, we have
\begin{equation}\label{eq:main-result}
  \frac{\mathcal S_\eta(N;P,X)}{\sqrt N}
  \ll k^{\varepsilon}
  \left(\frac{k^2P^2}{N}
        + \frac{N\sqrt P\,X^2}{Q^2}\right)
  \ll k^{9/7+\varepsilon}.
\end{equation}
Here
\begin{align*}
  \frac{k^2P^2}{N}
  &\le \frac{k^2Q^2}{N} = k^{9/7}, \\
  \frac{N\sqrt P\,X^2}{Q^2}
  &\le \frac{NX^2}{Q^{3/2}}
   = k^{15/28} N^{1/4} X^2
   \le k^{9/7+\varepsilon}.
\end{align*}

\medskip\noindent\textit{The complementary range.}
Suppose that \(P\le Qk^{-1/14}\) or \(X\le k^{-1/7}\). By Proposition~\ref{prop:complement-bound}, we have
\begin{equation}\label{eq:S-eta-complement-range}
  \frac{\mathcal S_\eta(N;P,X)}{\sqrt N}
    \ll k^\varepsilon\left(
      \frac{N}{Q^{3/2}}
      +\frac{kP^{7/4}X^{3/4}}{N^{1/4}Q^{3/4}}
      +\frac{N^{1/4}P^{5/4}X^{3/4}}{Q^{3/4}}\right)
    \ll k^{9/7+\varepsilon}.
\end{equation}
Here \(P\le Qk^{-1/14}\) or \(X\le k^{-1/7}\) implies
\((P/Q)^{7/4}X^{3/4}\le k^{-3/28+\varepsilon}\) and \((P/Q)^{5/4}X^{3/4}\le k^{-5/56+\varepsilon}\), whence
\begin{align*}
  \frac{N}{Q^{3/2}}
  &= k^{15/28}N^{1/4}
   \le k^{9/7+\varepsilon}, \\
  \frac{kP^{7/4}X^{3/4}}{N^{1/4}Q^{3/4}}
  &= k^{9/14}N^{1/4}\left(\frac{P}{Q}\right)^{7/4}X^{3/4}
   \le k^{39/28-3/28+\varepsilon}
   = k^{9/7+\varepsilon}, \\
  \frac{N^{1/4}P^{5/4}X^{3/4}}{Q^{3/4}}
  &= k^{-5/28}N^{1/2}\left(\frac{P}{Q}\right)^{5/4}X^{3/4}
   \le k^{37/28-5/56+\varepsilon}
   \le k^{9/7+\varepsilon}.
\end{align*}

Combining \eqref{eq:main-result} and \eqref{eq:S-eta-complement-range} yields \(S(N)/\sqrt N \ll k^{9/7+\varepsilon}\) for all \(k^{18/7} < N \le k^{3+\varepsilon}\), and hence for all \(N \le k^{3+\varepsilon}\). Substituting this into \eqref{eq:approximate-functional-equation} yields
\begin{equation*}
  L(1/2, \pi \otimes f) \ll k^{9/7+\varepsilon}.
\end{equation*}
This completes the proof of Theorem~\ref{thm:main-theorem}.

\medskip
\subsection*{Acknowledgments}
The author thanks Professor Jianya Liu for encouragement and support. 
During the preparation of this manuscript, the author used ChatGPT and Gemini to assist with exposition and to simplify a technical step in the proof of Lemma~\ref{lem:bilinear-bound}. All mathematical ideas, proofs, and calculations were independently verified by the author, who takes full responsibility for the content of this paper.


\begin{thebibliography}{99}
\bibitem{BernsteinReznikov2010}
J.~N. Bernstein and A. Reznikov, Subconvexity bounds for triple $L$-functions and representation theory, Ann. of Math. (2) {\bf 172} (2010), no.~3, 1679--1718; \MR{2726097}

\bibitem{Blomer2012}
V. Blomer, Subconvexity for twisted $L$-functions on ${\rm GL}(3)$, Amer. J. Math. {\bf 134} (2012), no.~5, 1385--1421; \MR{2975240}

\bibitem{BlomerButtcane2020}
V. Blomer and J. Buttcane, On the subconvexity problem for $L$-functions on $\rm GL(3)$, Ann. Sci. \'Ec. Norm. Sup\'er. (4) {\bf 53} (2020), no.~6, 1441--1500; \MR{4203038}

\bibitem{BlomerKhanYoung2013}
V. Blomer, R. Khan and M.~P. Young, Distribution of mass of holomorphic cusp forms, Duke Math. J. {\bf 162} (2013), no.~14, 2609--2644; \MR{3127809}

\bibitem{Burgess1963}
D.~A. Burgess, On character sums and $L$-series. II, Proc. London Math. Soc. (3) {\bf 13} (1963), 524--536; \MR{0148626}

\bibitem{ConreyIwaniec2000}
J.~B. Conrey and H. Iwaniec, The cubic moment of central values of automorphic $L$-functions, Ann. of Math. (2) {\bf 151} (2000), no.~3, 1175--1216; \MR{1779567}

\bibitem{DFI1993}
W.~D. Duke, J.~B. Friedlander and H. Iwaniec, Bounds for automorphic \(L\)-functions, Invent. Math. {\bf 112} (1993), no.~1, 1--8; \MR{1207474}

\bibitem{Goldfeld2006}
D.~M. Goldfeld, {\it Automorphic forms and \(L\)-functions for the group \({\rm GL}(n,\mathbf R)\)}, Cambridge Studies in Advanced Mathematics, 99, Cambridge Univ. Press, Cambridge, 2006; \MR{2254662}

\bibitem{GoldfeldLi2006}
D.~M. Goldfeld and X.-Q. Li, Voronoi formulas on \({\rm GL}(n)\), Int. Math. Res. Not. {\bf 2006}, Art. ID 86295, 25 pp.; \MR{2233713}

\bibitem{Good1982}
A. Good, The square mean of Dirichlet series associated with cusp forms, Mathematika {\bf 29} (1982), no.~2, 278--295 (1983); \MR{0696884}

\bibitem{HarcosMichel2006}
G. Harcos and P.~G. Michel, The subconvexity problem for Rankin-Selberg $L$-functions and equidistribution of Heegner points. II, Invent. Math. {\bf 163} (2006), no.~3, 581--655; \MR{2207235}

\bibitem{HeathBrown1996}
D.~R. Heath-Brown, A new form of the circle method, and its application to quadratic forms, J. Reine Angew. Math. {\bf 481} (1996), 149--206; \MR{1421949}


\bibitem{Huang2024}
B. Huang, Uniform bounds for $\rm GL(3)\times GL(2)$ $L$-functions, J. Inst. Math. Jussieu {\bf 23} (2024), no.~4, 1607--1650; \MR{4803682}

\bibitem{Iwaniec1992}
H. Iwaniec, The spectral growth of automorphic \(L\)-functions, J. Reine Angew. Math. {\bf 428} (1992), 139--159; \MR{1166510}

\bibitem{IwaniecKowalski2004}
H. Iwaniec and E. Kowalski, {\it Analytic number theory}, American Mathematical Society Colloquium Publications, 53, Amer. Math. Soc., Providence, RI, 2004; \MR{2061214}

\bibitem{JutilaMotohashi2005}
M.~I. Jutila and Y. Motohashi, Uniform bound for Hecke $L$-functions, Acta Math. {\bf 195} (2005), 61--115; \MR{2233686}

\bibitem{Kim2003}
H.~H. Kim, Functoriality for the exterior square of ${\rm GL}_4$ and the symmetric fourth of ${\rm GL}_2$, J. Amer. Math. Soc. {\bf 16} (2003), no.~1, 139--183; \MR{1937203}

\bibitem{KiralPetrowYoung2019}
E.~M. K\i ral, I.~N. Petrow and M.~P. Young, Oscillatory integrals with uniformity in parameters, J. Th\'eor. Nombres Bordeaux {\bf 31} (2019), no.~1, 145--159; \MR{3994723}

\bibitem{KowalskiMichelVanderKam2002}
E. Kowalski, P.~G. Michel and J.~M. VanderKam, Rankin-Selberg \(L\)-functions in the level aspect, Duke Math. J. {\bf 114} (2002), no.~1, 123--191; \MR{1915038}

\bibitem{Kumar2025}
S. Kumar, Subconvexity bounds for ${\rm GL(3)}\times {\rm GL(2)}$ $L$-functions in ${\rm GL(2)}$ spectral aspect, J. Eur. Math. Soc. (JEMS) {\bf 27} (2025), no.~2, 543--588; \MR{4859574}

\bibitem{LauLiuYe2006}
Y.-K. Lau, J. Liu and Y. Ye, A new bound $k^{2/3+\epsilon}$ for Rankin-Selberg $L$-functions for Hecke congruence subgroups, IMRP Int. Math. Res. Pap. {\bf 2006}, Art. ID 35090, 78 pp.; \MR{2235495}

\bibitem{LiXiqing2009}
X.-Q. Li, The central value of the Rankin-Selberg \(L\)-functions, Geom. Funct. Anal. {\bf 18} (2009), no.~5, 1660--1695; \MR{2481739}

\bibitem{Li2011}
X.-Q. Li, Bounds for ${\rm GL}(3)\times {\rm GL}(2)$ $L$-functions and ${\rm GL}(3)$ $L$-functions, Ann. of Math. (2) {\bf 173} (2011), no.~1, 301--336; \MR{2753605}

\bibitem{LinNunesQi2023}
Y. Lin, R.~M. Nunes and Z. Qi, Strong subconvexity for self-dual $\rm GL(3)$ $L$-functions, Int. Math. Res. Not. IMRN {\bf 2023}, no.~13, 11453--11470; \MR{4609788}

\bibitem{LinSun2021}
Y. Lin and Q. Sun, Analytic twists of ${\rm GL}_3\times{\rm GL}_2$ automorphic forms, Int. Math. Res. Not. IMRN {\bf 2021}, no.~19, 15143--15208; \MR{4324739}

\bibitem{LiuYe2002}
J. Liu and Y. Ye, Subconvexity for Rankin-Selberg $L$-functions of Maass forms, Geom. Funct. Anal. {\bf 12} (2002), no.~6, 1296--1323; \MR{1952930}

\bibitem{McKeeSunYe2018}
M.~E. McKee, H. Sun and Y. Ye, Improved subconvexity bounds for $GL(2)\times GL(3)$ and $GL(3)$ $L$-functions by weighted stationary phase, Trans. Amer. Math. Soc. {\bf 370} (2018), no.~5, 3745--3769; \MR{3766865}

\bibitem{Michel2004}
P.~G. Michel, The subconvexity problem for Rankin-Selberg $L$-functions and equidistribution of Heegner points, Ann. of Math. (2) {\bf 160} (2004), no.~1, 185--236; \MR{2119720}

\bibitem{MillerSchmid2006}
S. Miller and W. Schmid,
Automorphic distributions, \(L\)-functions, and Voronoi summation
for \(\mathrm{GL}(3)\), Ann. of Math. (2) \textbf{164} (2006),
no.~2, 423--488; \MR{2247965}

\bibitem{Munshi2015JAMS}
R. Munshi, The circle method and bounds for $L$-functions---III: $t$-aspect subconvexity for $GL(3)$ $L$-functions, J. Amer. Math. Soc. {\bf 28} (2015), no.~4, 913--938; \MR{3369905}

\bibitem{Munshi2015Annal}
R. Munshi, The circle method and bounds for $L$-functions---IV: Subconvexity for twists of $\rm GL(3)$ $L$-functions, Ann. of Math. (2) {\bf 182} (2015), no.~2, 617--672; \MR{3418527}

\bibitem{Munshi2022}
R. Munshi, Subconvexity for $\rm GL(3)\times GL(2)$ $L$-functions in $t$-aspect, J. Eur. Math. Soc. (JEMS) {\bf 24} (2022), no.~5, 1543--1566; \MR{4404783}

\bibitem{Nelson2023}
P.~D. Nelson, Spectral aspect subconvex bounds for $U_{n+1} \times U_n$, Invent. Math. {\bf 232} (2023), no.~3, 1273--1438; \MR{4588566}

\bibitem{Nunes2017}
R.~M. Nunes. Subconvexity for $\rm{GL}(3)$ L-functions, preprint (2017), arXiv:1703.04424.

\bibitem{Sarnak2001}
P.~C. Sarnak, Estimates for Rankin-Selberg $L$-functions and quantum unique ergodicity, J. Funct. Anal. {\bf 184} (2001), no.~2, 419--453; \MR{1851004}

\bibitem{Weyl1921}
H. Weyl, Zur {Absch{\"a}tzung} von {{\(\zeta(1+ti)\)}}. Math. Z. {\bf 10} (1921), 88--101; \JFM{48.0346.01}
\end{thebibliography}
\end{document}